\documentclass[11pt,a4paper, twoside]{article}
\usepackage[notref,notcite]{showkeys}

\usepackage{amsmath,amssymb,amsthm,amsfonts,mathrsfs,amscd,environ}
\usepackage{dsfont}
\usepackage{latexsym,enumerate,color,geometry,extarrows}
\usepackage{xcolor}
\usepackage{verbatim,fancyhdr,enumitem}
\usepackage{hyperref}
\usepackage{url}
\hypersetup{
hidelinks,
hypertex=true,
colorlinks=true,
linkcolor=red,
citecolor=blue,
urlcolor=blue
}

 \NewEnviron{ews}{%
\begin{equation}\begin{split}
  \BODY
\end{split}\end{equation}
}

\NewEnviron{ews*}{%
\begin{equation*}\begin{split}
  \BODY
\end{split}\end{equation*}
}

\def\beg{\begin}
\def\bequ{\begin{equation}}
\def\enqu{\end{equation}}
\def\bes{\begin{split}}
\def\ens{\end{split}}
\def\bews{\begin{ews}}
\def\beqn{\begin{eqnarray}}
\def\enqn{\end{eqnarray}}
\def\beq*{\begin{equation*}}
\def\enq*{\end{equation*}}
\def\bqn*{\begin{eqnarray*}}
\def\eqn*{\end{eqnarray*}}
\def\bary{\begin{array}}
\def\eary{\end{array}}
\def\bpma{\begin{pmatrix}}
\def\epma{\end{pmatrix}}
\def\bvma{\begin{Vmatrix}}
\def\evma{\end{Vmatrix}}

 \numberwithin{equation}{section}

\def\be{\beta}
\def\ga{\gamma}
\def\de{\delta}
\def\ep{\epsilon}

\def\th{\theta}

\def\io{\iota}

\def\la{\lambda}
\def\rh{\rho}

\def\si{\sigma}

\def\ph{\phi}

\def\ps{\psi}

\def\Ga{\Gamma}

\def\De{\Delta}
\def\Th{\Theta}
\def\Si{\Sigma}

\def\Om{\Omega}

\def\R{\mathbb R}
\def\P{\mathbb P}
\def\E{\mathbb E}

\def\N{\mathbb N}

\def\WW{\mathbb W}

\def\sE{\mathscr E}
\def\sF{\mathscr F}
\def\sD{\mathscr D}
\def\sC{\mathscr C}
\def\sB{\mathscr B}

\def\sL{\mathscr L}
\def\sG{\mathscr G}
\def\sP{\mathscr P}

\def\cH{\mathcal H}

\def\cB{\mathcal B}
\def\cT{\mathcal T}

\def\e{\operatorname{e}}

\def\d{\mathrm{d}}

\def\ff{\frac}
\def\ra{\rightarrow}
\def\nn{\nabla}
\def\pp{\partial}
\def\<{\langle}
\def\>{\rangle}
\def\sq{\sqrt}
\def\tld{\tilde}
\def\we{\wedge}
\def\1{\mathds{1}}

\allowdisplaybreaks

\title{{\bf Local convergence for McKean-Vlasov SDEs in  negative Sobolev spaces and  $L^{p}$-Wasserstein spaces}
}

\author{
{\bf  Xiliang Fan$^{a)}$, Shao-Qin Zhang$^{b)}$}\\
\footnotesize{$^{a)}$School of Mathematics and Statistics, Anhui Normal University, Wuhu 241002, China}\\
\footnotesize{Email: fanxiliang0515@163.com}\\
\footnotesize{$^{b)}$School of Statistics and Mathematics, Central University of Finance and Economics, Beijing 100081, China}\\
\footnotesize{Email: zhangsq@cufe.edu.cn}
}

\begin{document}

\maketitle

\begin{abstract}
We study local convergence near a stationary distribution of McKean--Vlasov SDEs that may admit multiple stationary distributions. By linearizing the nonlinear Markov semigroup about the stationary distribution, we show that local exponential convergence of nearby solutions in a negative Sobolev norm and in the $L^{p}$-Wasserstein metric $(p>1)$ is governed by exponential decay of the linearized semigroup on some $L^{\ff p {p-1}}$ space. The proof combines an $L^{\ff p {p-1}\we 2}$-Poincar\'e inequality for the stationary distribution with the ultracontractivity of the Markov semigroup associated with the frozen SDE. We illustrate the results for the granular media equation with a double-well potential and quadratic interaction.

\end{abstract}\noindent


\noindent

  


\section{Introduction and main results}

Consider the following McKean-Vlasov stochastic differential equation (SDE)
\begin{equation}\label{main-equ} 
\d X_t=b(X_t,\sL_{X_t})\d t+\si(X_t)\d B_t,
\end{equation}
where the coefficients $b:\R^d\times\sP\ra \R^d$ and $\si:\R^d\ra\R^d\otimes\R^d$ are measurable, $\sP$ is the space of probability measures on $\R^d$, and $B_t$ is a $d$-dimensional Brownian motion on a complete filtered probability space $(\Om,\sF,\{\sF_t\}_{t\ge 0},\mathbb{P})$. Here, $\sL_{X_t}$ denotes the law of $X_t$ on the probability space $(\Om,\sF,\P)$. This equation is also called a distribution dependent SDE or mean-field SDE in the literature, introduced for the first time in \cite{McK}. A measure $\mu\in\sP$ is called a stationary distribution of \eqref{main-equ} if $\sL_{X_{0}}=\mu$ implies $\sL_{X_{t}}= \mu$ for any $t>0$. The seminal work \cite{Daw} revealed that \eqref{main-equ} can have more than one stationary distribution and the number of stationary distributions changes as the diffusion coefficient crosses a critical point, which is referred to as phase transition in the literature. Because these equations can exhibit phase transitions, criteria of non-uniqueness of stationary distributions are investigated, see e.g. \cite{BW,CGPS,FenZ,HT10a,QYZ,Tug14a,ZSQ}. One can also consult \cite{CGPS,CP,DGP,LQYZ,Tam,Tug10,ZSQ23,ZSQ25-ins} and references therein for studies on the continuity of the  transition point, the local bifurcation, the diffusive-mean field limit of McKean-Vlasov equations.

For the long-time behaviour of McKean-Vlasov SDEs  with multiple stationary solutions, the local convergence for the density of the solution under some $L^2$ norm was established in \cite{Tam}, and the weak convergence of the solution  was obtained in \cite{Tug10}.  Let $p\geq 1$ and $\sP_{p}$ be the set of all probability measures on $\R^{d}$ with finite $p$-th moment. For any $\mu,\nu\in\sP_{p}$, let
\[\WW_{p}(\mu,\nu)=\inf_{\pi\in\sC(\mu,\nu)}\left(\int_{\R^{d}\times\R^{d}}|x-y|^{p}\pi(\d x,\d y)\right)^{\ff 1 p}\]
be the $L^{p}$-Wasserstein distance between $\mu$ and $\nu$, where $\sC(\mu,\nu)$ consists of all couplings of $(\mu,\nu)$. The local convergence has been investigated recently in \cite{MR} under the $L^{2}$-Wasserstein distance and the total variation norm, in \cite{Co} under the $L^{1}$-Wasserstein distance, and in \cite{ZSQ25-loc} under the Kantorovich-Rubinstein quasi-metric, which covers the $L^{1}$-Wasserstein distance. Global convergence results were achieved in \cite{QYZ} for one-dimensional granular media equations with attractive quadratic interactions under the $L^{2}$-Wasserstein distance.

In this paper, we aim to investigate  the local convergence result under $L^{p}$-Wasserstein distances with $p>1$. In fact,  the local convergence is established in some suitable negative Sobolev spaces, inspired by transportation  arguments in \cite{AST,Ledo,Wan22b,Wan22a} that Wasserstein distances can be bounded by negative Sobolev norms. Convergence in Wasserstein distances is then established if negative Sobolev norms for the law of the solution of \eqref{main-equ} in finite time can be bounded by Wasserstein distances. Next, let us briefly introduce negative Sobolev spaces used in this paper. Let $q\in (1,+\infty)$. We set $q^{*}=\ff q {q-1}$. For $\mu\in\sP$, let $L^q(\mu)$ be the space of functions for which the $q$-th power of the absolute value is integrable w.r.t. the measure $\mu$, and
\[L_{0}^{q}(\mu)=\{f\in L^{q}(\mu)~|~\mu(f)=0\}.\]
Then  $L^{q}_{0}(\mu)$, $L^{2}_{0}(\mu)$ and $L^{q^{*}}_{0}(\mu)$ can form a Gelfand triple $(L^{q}_{0}(\mu),L^{2}_{0}(\mu),L^{q^{*}}_{0}(\mu))$ if $q\geq 2$ or $(L^{q^{*}}_{0}(\mu),L^{2}_{0}(\mu),L^{q}_{0}(\mu))$ if $1< q\leq 2$. 
Let $W^{1,q}_{\mu}$ be the completion of $C^{1}_{b}$ under the norm 
\[\|f\|_{ W^{1,q}_{\mu}}=\|f\|_{L^{q}(\mu)}+\|\nn f\|_{L^{q}(\mu)},\]
and let $W^{1,q}_{\mu,0}$ be the completion of $C_{b,0}^{1}(\mu):=\{f\in C^{1}_b~|~\mu(f)=0\}$ under the norm \(\|f\|_{ W^{1,q}_{\mu,0}}=\|\nn f\|_{L^{q}(\mu)}\).
In general, $W^{1,q}_{\mu,0}$ need not be a subspace of $W^{1,q}_{\mu}$  or $L^{q}(\mu)$. If the $L^{q}$-Poincar\'e inequality holds for $\mu$, i.e. 
\beg{description}
\item [($L^{q}$-Poinc.)] there is $K(q)>0$ such that 
\beg{align}\label{Lp-Poin}
\|f-\mu (f)\|_{L^{q}(\mu)}\leq K(q)\|\nn f\|_{L^{q}(\mu )},~f\in W^{1,q}_{\mu },
\end{align} 
\end{description}
then $W^{1,q}_{\mu,0}=W^{1,q}_{\mu}\cap L^{q}_{0}(\mu)\subset L^{q}_{0}(\mu)$. In this case, define ${W}^{-1,q^{*}}_{\mu,0}=\left(W^{1,q}_{\mu,0}\right)'$, the dual space of $W^{1,q}_{\mu,0}$ according to the triple $[L^{q}_{0}(\mu),L^{2}_{0}(\mu),L^{q^{*}}_{0}(\mu)]$ (see the Appendix for a more general and precise discussion).  Then  $L^{q^{*}}_{0}(\mu)\subset {W}^{-1,q^{*}}_{\mu,0}$,   and
\beg{align*}
\|f\|_{ {W}^{-1,q^{*}}_{\mu,0}}= \sup_{g\in C_{b,0}^{1}(\mu),~\|\nn g\|_{L^{q}(\mu)}\leq 1}\, \mu(fg),~f\in L^{q^{*}}_{0}(\mu).
\end{align*} 
For probability measures $\nu_{1},\nu_{2}$, we define
\beg{equation}\label{def-W-1}
\|\nu_{1}-\nu_{2}\|_{{W}^{-1,q^{*}}_{\mu,0}}=\sup_{g\in C_{b,0}^{1}(\mu),\|\nn g\|_{L^{q}(\mu)}\leq 1}(\nu_{1}-\nu_{2})(g).
\end{equation}
In particular, 
\[\|\nu-\mu\|_{{W}^{-1,q^{*}}_{\mu,0}}=\sup_{g\in C_{b,0}^{1}(\mu),\|\nn g\|_{L^{q}(\mu)}\leq 1}\nu(g).\]
If $\|\nu_{1}-\nu_{2}\|_{{W}^{-1,q^{*}}_{\mu,0}}<+\infty$, then $\nu_{1}-\nu_{2}$ can be extended to a continuous linear functional on $W^{1,q}_{\mu,0}$ and $\nu_{1}-\nu_{2}\in {W}^{-1,q^{*}}_{\mu,0}$.  We say $\nu\in {W}^{-1,q^{*}}_{\mu}$ if $\nu-\mu \in {W}^{-1,q^{*}}_{\mu,0}$. The way to define  the negative Sobolev norm is different from that in \cite{Ledo}, where the generator of a symmetric semigroup is used. Our dual formulation \eqref{def-W-1} allows us to deduce the negative Sobolev norm for the law of the solution of \eqref{main-equ} from gradient estimates of the semigroup $P^{\mu_{\infty}}_{t}$, which need not be symmetric, see Proposition \ref{lem-W-1p} and \ref{prp-2} in Section 2. We prove in Lemma \ref{lem-eqnorm} that the negative Sobolev norm defined by \eqref{def-W-1} can control $L^{q}$-Wasserstein distance, as in \cite{Ledo,Wan22b,Wan22a}.   
 
Fix $p>1$. We follow the framework of our previous work \cite{ZSQ25-loc}, where a linearized semigroup associated with \eqref{main-equ} is derived via the linear functional derivative on $\sP$, and is subsequently used to establish the local convergence. One can consult \cite{RW} for the definition of the linear functional derivative for a function $u$ on $\sP_{p}$ at $\mu$, and as in \cite{ZSQ25-loc}, we always choose the linear functional derivative $D^F_{\mu}u$ such that  $\mu(D^F_{\mu}u)=0$. Denote by $D^{F}_{\mu}b(x,y)=(D^{F}_{\mu}b(x,\cdot))(y)$ the linear functional derivative of the drift term $b(x,\cdot)$ at $\mu$.  

Let
\beg{align*}
\sG=\Big\{\ph:[0,+\infty)\mapsto &[0,+\infty)~\text{bounded and increasing,}\\
&\ph(0+)=0,~\ph^2(\sq{\cdot})~\text{is concave,}~\int_0^1\ff {\ph(s)} {s}\d s<+\infty\Big\},
\end{align*}
and for $\ph\in\sG$ and $g\in \sB(\R^d)$, let 
\[\|g\|_{\ph,p}=\sup_{x\neq y}\ff {|g(x)-g(y)|} {\ph(|x-y|)((1+|x|^{2})^{\ff p 2}+(1+|y|^{2})^{\ff p 2})}.\]
We assume that
\beg{description}
\item [(A0)] \eqref{main-equ} has a stationary distribution $\mu_\infty$  such that for any $q>0$, $\mu_\infty(|\cdot|^q)<+\infty$.  

\item [(A1)] For any $\mu\in\sP_{p}$, $b(\cdot,\mu)\in C^{2}$. There exist a locally bounded  function $C_{0}:\sP_{p}\ra [0,+\infty)$ and a nonnegative constant $\be_1$  such that
 \beg{align}\label{Inequ-nnb1}
\<\nn b(\cdot,\mu)(x) v,v\>&\leq C_{0}(\mu)|v|^2,\\
|\nn^2 b(\cdot,\mu)(x)|&\leq C_{0}(\mu)(1+|x|)^{\be_1},~x,v\in\R^d,~\mu\in\sP_{p},\label{Inequ-nnb2}
\end{align}
and there are positive constants $K_{1},K_{2}$ such that
\beg{align}
\ff {\<b(x,\mu),x\>} {(1+|x|^{2})^{1-\ff p 2}}\leq K_{1}\left( (1+|x|^{2})^{\ff p 2}+\mu\left((1+|\cdot|^{2})^{\ff p 2}\right)\right),\label{gro}\\
|b(x,\mu)-b(x,\nu)|\leq K_{2}\WW_{p}(\mu,\nu),~x\in\R^{d},~\mu,\nu\in \sP_{p}.\label{|b-b|}
\end{align}

\item [(A2)] The diffusion term $\si\in C^2_b(\R^d,\R^d\otimes\R^d)$, and  there is a positive constant $c_0$ such that 
\beg{equation}\label{non-deg}
\|\si^{-1}\|_{\infty}^{2}\leq c_{0}^{-1}.
\end{equation}

\item [(A3)] There exists  $K_{3}>0$  such that 
\beg{equation}\label{nnb-b}
\|\nn (b(\cdot,\mu)-b(\cdot,\nu))\|_{\infty}\leq K_{3}\WW_{p}(\mu,\nu),~\mu,\nu\in \sP_{p}.
\end{equation}
For any $x\in\R^d$, $b(x,\cdot)$ is linear functional differentiable on $\sP_{p}$, and there exist $\ph_{0}\in\sG$ and $F\in L^{p}(\mu_\infty)$ such that
\beg{align}
\|D^F_{\mu_\infty}b(x,\cdot)\|_{\ph_0,p}\vee \|D^F_{\mu_\infty}b(x,\cdot)\|_{W^{1,p^{*}}_{\mu_{\infty}}}\vee\sup_{y\in\R^{d}}\ff {|D^F_{\mu_\infty}b(x,y)|} {1+|y|^{p}} &\leq F(x),\label{DF-DF}\\
\left\|\nn (D^F_{\mu}b(x,\cdot)-D^F_{\nu}b(x,\cdot))\right\|_{L^{p^{*}}(\mu_{\infty})}\leq F(x)\WW_{p}(\mu,\nu)&,~\mu,\nu\in\sP_{p},~x\in\R^d.\label{DFb-pph}
\end{align}
\end{description}

Freezing \eqref{main-equ} at $\mu_\infty$ yields the following frozen SDE
\beg{equation}\label{equ-mu-inf}
\d X_t^{\mu_\infty}=b(X_t^{\mu_\infty},\mu_\infty)\d t+\si(X_t^{\mu_\infty})\d B_t,
\end{equation}
and $\sL_{X^{\mu_{\infty}}_{t}}=\mu_{\infty}$ if $\sL_{X^{\mu_{\infty}}_{0}}=\mu_{\infty}$.
Let $P_t^{\mu_\infty}$ be the Markov semigroup associated with $X_t^{\mu_\infty}$, and $L_{\mu_\infty}$ be the infinitesimal generator:
\[L_{\mu_\infty}f(x)=\ff 1 2{\rm Tr}(\si \si^* \nn^2f)(x)+b(x,\mu_\infty)\cdot \nn f(x),~f\in C^2.\]
For any $q_{2}\geq q_{1}\geq 1$, let $\|\cdot\|_{q_{1},q_{2}}$ be the operator norm from $L^{q_{1}}(\mu_{\infty})$ to $L^{q_{2}}(\mu_{\infty})$. To compare the Wasserstein distance and the negative Sobolev norm, we assume  that  for some   $t>0$ 
\beg{align}\label{ultrb}
\| P^{\mu_{\infty}}_{t}\|_{2,\infty}:=\sup_{\mu_{\infty}(f^{2})\leq 1}\|P^{\mu_{\infty}}_{t}f\|_{L^{\infty}_{\mu_{\infty}}}<+\infty.
\end{align}
Let  
\beg{equation}\label{def-barA}
\bar Af(z)=\int_{\R^d} D^F_{\mu_\infty}b(x, z)\cdot\nn f(x) \mu_\infty(\d x),~f\in W^{1,p^{*}}_{\mu_\infty}.
\end{equation}
Our main result reads as follows.

\beg{thm}\label{thm0}
(1) Assume $\mu_\infty\in\sP_{p}$ is an invariant  probability measure of \eqref{equ-mu-inf}, $(b(\cdot,\mu_\infty),\si(\cdot))$ satisfies \eqref{Inequ-nnb1}, \eqref{Inequ-nnb2} and {\bf (A2)},  and $\|D^F_{\mu_\infty}b(x,\cdot)\|_{\ph_0,p}$, $\|D^F_{\mu_\infty}b(x,\cdot)\|_{W^{1,p^{*}}_{\mu_{\infty}}}$ satisfy \eqref{DF-DF} for some $\ph_{0}\in\sG$ and $F\in L^{p}(\mu_\infty)$.  Then $L_{\mu_\infty}+\bar A$ generates a $C_0$-semigroup $Q_{t}$ on $L^{p^{*}}(\mu_{\infty})$, and 
\beg{equation}\label{invQtmu}
\mu_\infty(Q_tf)=\mu_\infty(f),~f\in L^{p^{*}}(\mu_\infty).
\end{equation}
(2) Assume  that {\bf (A0)}-{\bf (A3)} hold and $\mu_{\infty}$ satisfies {\bf ($L^{p^{*}\we 2}$-Poinc.)}. Suppose there are $C_Q\geq 1$ and $\la_Q>0$ such that
\beg{equation}\label{Q-exp-dec}
\|Q_tf\|_{L^{p^{*}}(\mu_\infty)}\leq C_Q e^{-\la_Q t}\|f\|_{L^{p^{*}}(\mu_\infty)},~f\in L^{p^{*}}(\mu_\infty),~\mu_\infty(f)=0.
\end{equation}
Then there exist $\de_{1}>0$ and $C\geq 1$ such that for any   $\mu_0\in\sP_{p}$ with 
\beg{equation}\label{add-con-init}
\|\mu_0-\mu_\infty\|_{W^{-1,p}_{\mu_{\infty},0}}<\de_{1},
\end{equation}
the law of the solution for \eqref{main-equ} with  $\sL_{X_0}=\mu_0$ converges to $\mu_\infty$ exponentially: 
\beg{equation}\label{th-loc-cov}
\|\sL_{X_{t}}-\mu_\infty\|_{W^{-1,p}_{\mu_{\infty},0}}\leq  {C e^{- \la_{Q} t}} \|\sL_{X_0}-\mu_\infty\|_{W^{-1,p}_{\mu_{\infty},0}},~t\geq 0.
\end{equation}

\noindent (3) Suppose in addition that $P^{\mu_{\infty}}_{t}$ satisfies \eqref{ultrb}  for some $t_{0}>0$. Then there exist $\de_{2}>0$ and $C\geq 1$ such that for every $\mu_0\in\sP_{p}$ with $\WW_{p}(\mu_0,\mu_\infty)<\de_{2}$, the law of the solution for \eqref{main-equ} with  $\sL_{X_0}=\mu_0$ satisfies 
\beg{equation}\label{th-loc-cov-Wp}
\WW_{p}(\sL_{X_{t}},\mu_\infty)\leq   {Ce^{- \la_{Q} t}} \WW_{p}(\sL_{X_0},\mu_\infty),~t\geq 0.
\end{equation} 
\end{thm}
As in \cite[Theorem 2.3]{RW24}, we obtain the convergence in entropy by exploiting the log-Harnack inequality.
\beg{cor}\label{exp-ent}
Assume that all assumptions of Theorem \ref{thm0} hold for $p=2$. Then there exist $C\geq 1$ and $\de_{3}>0$  such that for every $X_{0}$ with $\WW_{2}(\sL_{X_{0}},\mu_{\infty})<\de_{3}$, it holds
\beg{equation}\label{W-Ent-1}
\max\{\WW_{2}(\sL_{X_{t}},\mu_\infty)^{2},{\rm Ent}(\sL_{X_{t}}|\mu_{\infty})\}\leq \ff {C} {t\we 1}e^{-2 \la_{Q} t}\WW_{2}(\sL_{X_{0}},\mu_{\infty})^{2},~t>0.
\end{equation}
\end{cor}

\beg{rem}\label{Rem0}
The $L^{q}$-Poincar\'e inequality with $q>2$ can be implied by the $L^{2}$-Poincar\'e inequality, see \cite[Theorem 1.5 and (2.3)]{CGR}. Thus, we only assume $L^{p^{*}\we 2}$-Poincar\'e inequality for $\mu_{\infty}$. Let $1\leq q<2$, suppose that $ \mu (\d x)=e^{V(x)}\d x$ with $V\in C^{1}(\R^{d})$, and let $P_{t}$ denote the Markov semigroup of $L:=\De+\nn V\cdot\nn $.  If the $L^{2}$-Poincar\'e inequality holds and  
\beg{equation}\label{nnPgg}
\|\nn P_{t}g\|_{L^{q^{*}}(\mu )}\leq \ff {C_{1}} {\sq {t\we 1}} \|g\|_{L^{q^{*}}(\mu )},~t>0,~g\in C_{c}^{2}(\R^{d}),
\end{equation}
then the $L^{q}$-Poincar\'e inequality  holds. In fact,  for $q=1$, this conclusion has been proven in \cite[Theorem 2.5.3 and Theorem 2.5.4]{WBook}. For $q\in (1,2)$, we give a proof based on the exponential convergence $P_{t}$ in $L^{q}(\mu )$, see Appendix. 
\end{rem}

\beg{rem}\label{rem-ad0}
If inequality \eqref{ultrb} holds for all $t>0$, the semigroup $P_{t}^{\mu_{\infty}}$ is called ultracontractive; this property can be established by following \cite[Corollary 5.7.5]{WBook} or \cite[Corollary 1.3]{Wang-11}. 
\end{rem}

Adopting the criterion of the  ultracontractivity in \cite[Corollary 5.7.5]{WBook}, we obtain the following corollary. 
\beg{cor}\label{exp-W2-ent}
Assume  that {\bf (A0)}-{\bf (A3)} and \eqref{Q-exp-dec} hold for $p=2$. Suppose, in addition, \\
(i) There exist positive functions $C_{1}(\cdot), C_{2}(\cdot)$ that are locally bounded on $\sP_{2}$, and an increasing and strictly positive function $\ga\in C((0,+\infty))$  satisfying $\displaystyle\lim_{r\to +\infty}\ff {\ga(r)} r=+\infty$ and that $r\mapsto r\ga(\la\log r)$ is convex on $[1,+\infty)$ for every $\la>0$, such that 
\beg{equation}\label{ultr-b-ga}
\<b(x,\mu),x\>\leq C_{1}(\mu)-C_{2}(\mu)\ga(|x|^{2}),~x\in\R^{d},~\mu\in\sP_{2}.
\end{equation}
(ii) There is $K_{0}\in\R$ such that
\beg{equation}\label{BEC}
\<\nn_{b(x,\mu_{\infty})}(\si\si^{*})(x)v-(\nn_{(\si\si^{*}(x))v}b(\cdot,\mu_{\infty}))(x),v\>\geq K_{0}|v|^{2},~v\in\R^{d},x\in\R^{d}.
\end{equation}
Then there exist constants $C\geq 1$ and $\de_{4}>0$ such that for any initial value $X_{0}$ with $\WW_{2}(\sL_{X_{0}},\mu_\infty)<\de_{4}$ and $t\geq 1$, it holds
\[\max\{\WW_{2}(\sL_{X_{t}},\mu_\infty)^{2},{\rm Ent}(\sL_{X_{t}}|\mu_{\infty})\}\leq Ce^{-2 \la_{Q}  t}\min\{\WW_{2}(\sL_{X_{0}},\mu_\infty)^{2},{\rm Ent}(\sL_{X_{0}}|\mu_{\infty})\}.\]
\end{cor}

Next, we present a sufficient condition for \eqref{Q-exp-dec}. By \eqref{non-deg}, the inequality {\bf ($L^{2}$-Poinc.)} for $\mu_{\infty}$  implies the following Poincar\'e inequality: 
\beg{align}\label{Poincare}
\mu_\infty(f^2)\leq \ff 1 {\tld\la}\mu_\infty(|\si^*\nn f|^{2})+\mu_\infty(f)^2,~f\in W^{1,2}_{\mu_{\infty}}.
\end{align}
For symmetric $P_{t}^{\mu_{\infty}}$ on $L^{2}(\mu_{\infty})$, we denote by $L_{\mu_{\infty};L^{2}}$ the generator of $P_{t}^{\mu_{\infty}}$. Then  
\[-\mu_{\infty}(fL_{\mu_{\infty};L^{2}}f)=\ff 1 2 \mu_\infty(|\si^*\nn f|^{2}),~f\in\sD(L_{\mu_{\infty};L^{2}}).\]
We have the following criterion of \eqref{Q-exp-dec}.

\beg{prp}\label{lem-2.3}
Assume that  $P_{t}^{\mu_{\infty}}$ is a self-adjoint Markov semigroup on $L^{2}(\mu_{\infty})$ with the generator ${L_{\mu_\infty;L^{2}}}$ satisfying \eqref{Poincare}. Suppose there exists $W\in L^{p\vee 2}(\R^d\times\R^d,\mu_\infty\times\mu_\infty)$ satisfying $\nn^{(1)}W\in L^{2}(\mu_{\infty}\times\mu_{\infty})$, $W(\cdot,y)\in \sD(L_{\mu_{\infty};L^{2}})$ and $\mu_\infty(W(x,\cdot))=0$ for $\mu_{\infty}$-a.s. $x,y\in\R^{d}$, and
\beg{align}
\int_{\R^d} \|L_{\mu_\infty;L^{2}}W(\cdot,y)\|_{L^{p\vee 2}(\mu_{\infty})}^{2\vee p^{*}}\mu_\infty(\d y)&<+\infty,\label{LW-L2}\\
\int_{\R^d\times\R^d} |W(x,y)|^2\mu_\infty(\d x)\mu_\infty(\d y)&<1,\label{WL2}
\end{align}
such that
\beg{equation}\label{DF=si2W}
D^F_{\mu_\infty}b(x,y)=\ff 1 2\si(x)\si(x)^*\nn W(\cdot,y)(x).
\end{equation}
Then \eqref{Q-exp-dec} holds. 
\end{prp}

We give the following example to finish this section.
\beg{exa}\label{exa2}
Consider  Dawson's model in \cite{Daw}: 
\beg{equation}\label{eq-Daw}
\d X_t=-(X_t^3-X_t)\d t-\be\int_{\R}(X_t-y)\sL_{X_t}(\d y)\d t+\si\d B_t.
\end{equation}
By \cite[Theorem 3.3.1 and Theorem 3.3.2]{Daw}, there exists $\si_c>0$ such that for $0<\si<\si_c$, \eqref{eq-Daw} has three stationary distributions, denoted by $\mu_+,\mu_S,\mu_-$, which satisfy
\[\int_{\R^d}x\mu_+(\d x)>0,\qquad \int_{\R^d}x\mu_{S}(\d x)=0,\qquad\int_{\R^d} x\mu_-(\d x)<0.\]
Choose $\mu_{\infty}=\mu_{+}$ or $\mu_{-}$. 
For any $p>1$, there are positive constants $C,\la,\de$ such that for any initial value  $X_{0}$ with $\WW_{p}(\sL_{X_{0}},\mu_{\infty})<\de$, 
\[\WW_{p}(\sL_{X_{t}},\mu_{\infty})\leq Ce^{-\la t}\WW_{p}(\sL_{X_{0}},\mu_{\infty}),~t\geq 0.\]
The conclusion of Corollary \ref{exp-W2-ent} also holds for $\sL_{X_{t}}$.
\end{exa}

\beg{rem}
In \cite[Theorem 3.4]{Tug10}, only the weak convergence of  $\mu_t$ to $\mu_\pm$ was proved, and smooth density w.r.t.  the Lebesgue measure and finite moment of any order were required for $\mu_0$ in addition.
\end{rem}

This paper is structured as follows. In Section 2, we discuss the negative Sobolev regularity for the law of the solution for decoupled SDEs associated with \eqref{main-equ}.  In Section 3, we study the generation and regularity of the semigroup $Q_{t}$. In Section 4, we prove Theorem \ref{thm0}.  Proofs of corollaries, propositions and Example \ref{exa2} are given in Section 5. 

\bigskip  

{\bf Notation:} The following notations are used in the sequel.\\
$\bullet$ We denote by $L^q(\mu)$ the space of functions for which the $q$-th power of the absolute value is integrable w.r.t. the measure $\mu$; $C_0$ (resp.  $C^1_0$) the space of all the continuous (resp. continuously differentiable) functions with compact support on $\R^d$; $C^k$ the space of all continuously differentiable functions up to  $k$-th order on $\R^d$; $C^k_b$ the space of all bounded continuously differentiable functions up to  $k$-th order on $\R^d$. 
$\bullet$ For any $q\in (1,+\infty)$, we denote $q^{*}=\ff q {q-1}$. For a probability measure $\mu$, let $W^{1,q}_{\mu}$ be the completion of $C^{1}_{b}$ under the norm 
\[\|f\|_{ W^{1,q}_{\mu}}=\|f\|_{L^{q}(\mu)}+\|\nn f\|_{L^{q}(\mu)},\]
and let $W^{1,q}_{\mu,0}$ be the completion of $C_{b,0}^{1}(\mu):=\{f\in C^{1}_b~|~\mu(f)=0\}$ under the norm \(\|f\|_{ W^{1,q}_{\mu,0}}=\|\nn f\|_{L^{q}(\mu)}\).
We denote by $\sD(L)$ the domain of the linear operator $L$ and by $\Si(L)$ the spectrum of $L$.\\
$\bullet$ To emphasise the initial distribution, we use $X^{\mu_\infty}_t(\nu)$ and $X^{\mu}_t(\nu)$, i.e. $\sL_{X^{\mu_\infty}_0(\nu)}=\nu$ and $\sL_{X^{\mu}_0(\nu)}=\nu$, respectively. When $\nu=\de_x$ with $x\in\R^d$, we use $X^{\mu_\infty}_t(x)$ and $X^{\mu}_t(x)$.\\

\section{Negative Sobolev regularity for the law of decoupled SDE solutions}

Fix $T>0$. This section consists of two propositions (Proposition \ref{lem-W-1p} and Proposition \ref{prp-2}), which are devoted to the negative Sobolev regularity for the law of solutions for  the following SDE
\beg{equation}\label{freezing}
\d X_t^{\mu}=b(X_t^{\mu},\mu_t)\d t+\si(X_t^{\mu})\d B_t,
\end{equation}
with $\mu_{\cdot}\in C([0,T],\sP_{p})$.  We assume only that $b,\si$ satisfy 
\beg{description}
\item[Assumption (B)] 
For any $\mu\in\sP_{p}$, $b(\cdot,\mu)$ is continuous and satisfies \eqref{gro}, \eqref{|b-b|} and
\beg{align}\label{semi-Lip}
2\<b(x,\mu)-b(y,\mu),x-y\>^{+}&+\|\si(x)-\si(y)\|_{HS}^{2}\leq C_{0}(\mu)|x-y|^{2},~x,y\in\R^{d},
\end{align}
where $C_{0}(\cdot)$ is a locally bounded function on $\sP_{p}$, and there is $c_{0}>0$ such that  \eqref{non-deg} holds. 
\end{description}

Due to \eqref{semi-Lip}, we have that
\[\|\si(x)-\si(y)\|_{HS}^{2}\leq C_{0}(\mu)|x-y|^{2},~\mu\in\sP_{p},~x,y\in\R^{d},\]
which yields that $\si$ is continuous and  
\beg{align}\label{si-gro}
\|\si(x) \|_{HS}^{2}&\leq 2\|\si(x) -\si(0)\|_{HS}^{2}+2\|\si(0)\|_{HS}^{2}\nonumber\\
&\leq 2(\inf_{\mu\in\sP_{p}}C_{0}(\mu))|x|^{2}+2\|\si(0)\|_{HS}^{2}\nonumber\\
&\leq 2[(\inf_{\mu\in\sP_{p}}C_{0}(\mu))\vee \|\si(0)\|_{HS}^{2}](1+|x|^{2}).
\end{align}

\beg{rem}
According to  \cite[Theorem 3.1.1]{LiuRBook}, \eqref{semi-Lip}, \eqref{gro} and \eqref{si-gro} imply that \eqref{freezing} is strongly well-posed for $\mu_{\cdot}\in C([0,T],\sP_{p})$. Choosing $V(x)=(1+|x|^{2})^{\ff p 2}$, arguing as in \cite[Theorem 1.1]{Ren}, we obtain that for any $T>0$ and $X_0$ with $\sL_{X_0}\in \sP_{p}$, \eqref{main-equ} has a unique solution $X_t$ with $\sL_{X_\cdot}\in C([0,T],\sP_{V})$, where $\sP_{V}$ is endowed with the distance 
\[\|\mu-\nu\|_{p}=\sup_{|f|\leq V}|\mu(f)-\nu(f)|.\] 
According to \cite[Theorem 6.15]{Villa},  $t\mapsto\sL_{X_t}$ is continuous in $\sP_{p}$  w.r.t. the distance $\WW_{p}$. 

Using \eqref{semi-Lip} and \eqref{|b-b|}, for any $\mu_{\cdot}\in C([0,T],\sP_{p})$,  there is
\beg{align*}
&2\<b(X^{\mu}_{t},\mu_{t})-b(X^{\mu_{\infty}}_{t},\mu_{\infty}),X^{\mu}_{t}-X^{\mu_{\infty}}_{t}\>+\|\si(X^{\mu}_{t})-\si(X^{\mu_{\infty}}_{t})\|_{HS}^{2}\\
&=2\<b(X^{\mu}_{t},\mu_{t})-b(X^{\mu}_{t},\mu_{\infty}),X^{\mu}_{t}-X^{\mu_{\infty}}_{t}\>\\
&\quad\, +2\<b(X^{\mu}_{t},\mu_{\infty})-b(X^{\mu_{\infty}}_{t},\mu_{\infty}),X^{\mu}_{t}-X^{\mu_{\infty}}_{t}\>+\|\si(X^{\mu}_{t})-\si(X^{\mu_{\infty}}_{t})\|_{HS}^{2}\\
&\leq 2K_{2}\WW_{p}(\mu_{t},\mu_{\infty})|X^{\mu}_{t}-X^{\mu_{\infty}}_{t}|+C_{0}(\mu_{\infty})|X^{\mu}_{t}-X^{\mu_{\infty}}_{t}|^{2}.
\end{align*}
Then, the It\^o formula and the B-D-G inequality imply that there exists $C>0$ depending on $C_{0}(\mu_{\infty}),K_{2},p$ such that
\beg{align*}
\E[\sup_{t\in [0,T]}|X^{\mu}_{t}-X^{\mu_{\infty}}_{t}|^{p}|\sF_{0}]\leq Ce^{CT}\left(|X^{\mu}_{0}-X^{\mu_{\infty}}_{0}|^{p}+\int_{0}^{T}\WW_{p}(\mu_{s},\mu_{\infty})^{p}\d s\right).
\end{align*}
Moreover, let $X_{t}$ and $Y_{t}$ be the solutions of \eqref{main-equ} with $\sL_{(X_{0},Y_{0})}$ an optimal coupling of $(\mu_{0},\mu_{\infty})$ under $\WW_{p}$. Then there exists $C>0$ such that 
\beg{equation}\label{XY-0inf}
\E[\sup_{t\in [0,T]}|X_{t}-Y_{t}|^{p}]\leq Ce^{CT}\WW_{p}(\mu_{0},\mu_{\infty})^{p}.
\end{equation}

\end{rem}

In the first proposition, the Poincar\'e inequality \eqref{Lp-Poin} for $\mu_{\infty}$, \eqref{ultrb} and gradient estimates of $P^{\mu_{\infty}}_{t}$ are  used to derive the negative Sobolev regularity of $\sL_{X^{\mu}_{t}}$.  The second assertion of the following proposition will be used to derive \eqref{th-loc-cov-Wp} from \eqref{th-loc-cov}.
\beg{prp}\label{lem-W-1p}
Assume that Assumption (B) holds. Let $t>0$. If  $\|P^{\mu_{\infty}}_{t}\|_{\ff {2(p^{*}\we 2)} {p^{*}\we 2+1},\infty}<+\infty$ and the $L^{p^{*}\we 2}$-Poincar\'e inequality  holds for $\mu_{\infty}$, then $\sL_{X^{\mu}_{t}}\in W^{-1,p}_{\mu_{\infty}}$ and there are positive constants   $C_{1}, C_{2}$ independent of $t$ such that
\beg{align}\label{ad-Xmu-SN}
\|\sL_{X^{\mu}_{t}}-\mu_{\infty}\|_{W^{-1,p}_{\mu_{\infty},0}}\leq C_{1}e^{C_{1}t}\|P^{\mu_{\infty}}_{t}\|_{\ff {2(p^{*}\we 2)} {p^{*}\we 2+1},\infty}^{\ff 2  {p^{*}\we 2+1}}\left(\De_{t}^{\ff 1 {2}}  e^{C_{2}\De_{t}}+\WW_{p}(\mu_{0},\mu_{\infty})\right),
\end{align}
where
\[\De_t=\int_{0}^{t}\WW_{p}(\mu_{s},\mu_{\infty})^{2}\d s.\] 
In particular, for two further positive constants $C_{1},C_{2}$ independent of $t$, it holds
\beg{equation}\label{lawX-mu-inf}
\|\sL_{X_{t}}-\mu_{\infty}\|_{W^{-1,p}_{\mu_{\infty},0}}\leq  C_{1}e^{C_{1}t}\|P^{\mu_{\infty}}_{t}\|_{\ff {2(p^{*}\we 2)} {p^{*}\we 2+1},\infty}^{\ff 2  {p^{*}\we 2+1}}\WW_{p}(\mu_{0},\mu_{\infty})  \left(e^{e^{C_{2}t}\WW_{p}(\mu_{0},\mu_{\infty})^{2}}+1\right).
\end{equation}
\end{prp}

The second proposition indicates that  $\{\sL_{X^{\mu}_{t}}\}_{t\in [0,T]}$ can be a continuous path in $W^{-1,p}_{\mu_{\infty}}$ when the initial distribution $\sL_{X^{\mu}_{0}}\in W^{-1,p}_{\mu_{\infty}}$.
\beg{prp}\label{prp-2}
Assume Assumption (B) and  \eqref{nnb-b}  hold, and for any $q>1$ and $\mu\in C([0,T],\sP_{p})$, there is $C_{\mu,q}>0$ such that
\beg{align}\label{grad-P^s_mu}
|\nn P^{\mu}_{s} g|(x)\leq \ff {C_{\mu,q}} {\sq{s\we 1}}\left(P^{\mu}_{s}|g|^{q}(x)\right)^{\ff 1 q},~g\in\sB_{b}, x\in\R^{d}.
\end{align}
Assume further that $P^{\mu_{\infty}}_{t}$ is a $C_{0}$-semigroup on $W^{1,p^{*}}_{\mu_{\infty}}$, and for any $f\in C_{b}^{2}$ and $t>0$, $P^{\mu_\infty}_{t}f\in C^{2}$ and there exist constants $\tld K_{1}\in\R$ and $\tld C>0$ which are independent of $f$ and $t$ such that
\beg{align}\label{nnP-CK}
\|\nn P^{\mu_{\infty}}_{t}f\|_{L^{p^{*}}(\mu_{\infty})}&\leq \tld Ce^{\tld K_{1}t}\|\nn f\|_{L^{p^{*}}(\mu_{\infty})},\\
\|\nn^{2} P^{\mu_{\infty}}_{t}f\|_{L^{p^{*}}(\mu_{\infty})}&\leq \ff {\tld C} {\sq{t\we 1}}e^{\tld K_{1}t}\|\nn f\|_{L^{p^{*}}(\mu_{\infty})}. \label{nn2P-CK}
\end{align}
If $\sL_{X^{\mu}_{0}}\in W^{-1,p}_{\mu_{\infty}}$, then $\sL_{X^{\mu}_{\cdot}}\in C([0,T],W^{-1,p}_{\mu_{\infty}})$.

\end{prp}

\beg{rem}\label{rem-2.3}
If \eqref{nnb-b} and \eqref{Inequ-nnb1} hold, then we have 
\beg{align}\label{nnb-ad}
\<\nn b(\cdot,\mu)(x)v,v\>&=\<(\nn b(\cdot,\mu)(x)-\nn b(\cdot,\mu_{\infty})(x))v,v\>+\<\nn b(\cdot,\mu_{\infty})(x)v,v\>\nonumber\\
&\leq \left(K_{3}\WW_{p}(\mu,\mu_{\infty})+C_{0}(\mu_{\infty})\right)|v|^{2},~v,x\in\R^{d}.
\end{align}
As in \cite[Lemma 3.1 and Lemma 3.3]{ZSQ25-loc}, we have the following Bismut formula
\[\nn_vP_t^{\mu}f(y)=\ff 1 t\E\left(f(X_t^{\mu}(y))\int_0^{t}\<\si^{-1}(X_r^{\mu}(y))\nn_v X_{ r}^{\mu}(y),\d B_r\>\right),~f\in\sB_{b},v,y\in\R^{d},\]
where $\nn_{v} X_{t}^{\mu}(y)$ satisfies  
\[\d \nn_{v} X_{t}^{\mu}(y)=(\nn_{\nn_{v} X_{t}^{\mu}(y)} b(\cdot,\mu_{t}))(X^{\mu}_{t})\d t+(\nn_{\nn_{v}X^{\mu}_{t}(y)}\si)(X^{\mu}_{t}(y))\d B_{t}, \nn_{v} X_{0}^{\mu}(y)=v.\]
It follows from the It\^o formula, \eqref{nnb-ad} and the Gronwall inequality that for all $t\geq 0,q>1$
\[\left(\E|\nn_{v} X_{t}^{\mu}(y)|^{q}\right)^{\ff 1 {q}}\leq |v|\exp\left\{t\left(K_{3}\WW_{p,t}(\mu,\mu_{\infty})+C_{0}(\mu_{\infty})+\ff {q\vee 2-1} 2\|\nn\si\|_{\infty}^{2}\right)\right\},\]
where 
\[\WW_{p,t}(\mu,\mu_{\infty}):=\sup_{0\leq s\leq t}\WW_{p}(\mu_{s},\mu_{\infty}).\]
Combining this with the Bismut formula and the H\"older inequality, we have that
\beg{align*}
|\nn_vP_t^{\mu}f(y)|\leq \ff 1 {\sq{c_{0}t}} \left(P_{t}^{\mu}|f|^{q}\right)^{\ff 1 q} |v|\exp\left\{t\left(K_{3}\WW_{p,t}(\mu,\mu_{\infty})+C_{0}(\mu_{\infty})+\ff {q\vee 2-1} 2\|\nn\si\|_{\infty}^{2}\right)\right\}.
\end{align*}
Thus, using the semigroup property, we obtain \eqref{grad-P^s_mu} holds. 
\end{rem}

\subsection{Proofs of Proposition \ref{lem-W-1p}, \ref{prp-2}}

\beg{proof}[Proof of Proposition \ref{lem-W-1p}]
For simplicity, we denote $\nu_{0}=\sL_{X_{0}^{\mu}}$. Let $X_{t}^{\mu_{\infty}}(\nu_{0})$ be the solution of  \eqref{equ-mu-inf} with $\sL_{X_{0}^{\mu_{\infty}}(\nu_{0})}=\nu_{0}$, and let 
\beg{align}\label{RmuTnu}
R_{\nu_{0},t}^{\mu}&=\exp\left\{-\int_{0}^{t}\<\si(X_{s}^{\mu_{\infty}}(\nu_{0}))^{-1}(b(X_{s}^{\mu_{\infty}}(\nu_{0})),\mu_{\infty})-b(X_{s}^{\mu_{\infty}}(\nu_{0}),\mu_{s})),\d B_{s}\>\right.\nonumber\\
&\quad\, \left.-\ff 1 2 \int_{0}^{t}|\si(X_{s}^{\mu_{\infty}}(\nu_{0}))^{-1}(b(X_{s}^{\mu_{\infty}}(\nu_{0}),\mu_{\infty})-b(X_{s}^{\mu_{\infty}}(\nu_{0}),\mu_{s}))|^{2}\d s\right\}.
\end{align}
It follows from \eqref{|b-b|} that 
\beg{align}\label{Vt-Ut}
V_{t}&:=\ff 1 2\int_{0}^{t}|\si(X_{s}^{\mu_{\infty}}(\nu_{0}))^{-1}(b(X_{s}^{\mu_{\infty}}(\nu_{0}),\mu_{\infty})-b(X_{s}^{\mu_{\infty}}(\nu_{0}),\mu_{s}))|^{2}\d s\nonumber\\
& \leq \ff {K_{2}^{2}} {2c_{0}}\De_{t}=: U_{t}<+\infty,~t\in [0,T].
\end{align}
Then the Girsanov theorem implies that 
\beg{equation}\label{tldB}
\tld B_{s}:=B_{s}+\int_{0}^{s}\si(X_{r}^{\mu_{\infty}}(\nu_{0}))^{-1}(b(X_{r}^{\mu_{\infty}}(\nu_{0}),\mu_{\infty})-b(X_{r}^{\mu_{\infty}}(\nu_{0}),\mu_{r}))\d r,~0\leq s\leq T,
\end{equation}
is a Brownian motion under $R_{\nu_{0},T}^{\mu}\P$. We can rewrite \eqref{equ-mu-inf} as follows
\beg{align*}
\d X_{t}^{\mu_{\infty}}(\nu_{0})&= b(X_{t}^{\mu_{\infty}}(\nu_{0}),\mu_{t})\d t+\si(X_{t}^{\mu_{\infty}}(\nu_{0}))\d B_{t}\\
&\quad\,  +\left(b(X_{t}^{\mu_{\infty}}(\nu_{0}),\mu_{\infty})-b(X_{t}^{\mu_{\infty}}(\nu_{0}),\mu_{t})\right)\d t\\
& =b(X_{t}^{\mu_{\infty}}(\nu_{0}),\mu_{t})\d t+\si(X_{t}^{\mu_{\infty}}(\nu_{0}))\d \tld B_{t},~0\leq t\leq T.
\end{align*}
This, together with the strong well-posedness of  \eqref{freezing}, implies that 
\[\sL_{X^{\mu}_{t}}(f)=\E R_{\nu_{0},t}^{\mu}f(X_{t}^{\mu_{\infty}}(\nu_{0})),~f\in\sB_{b}(\R^{d}).\]
Moreover, for any $q>1$, there is 
\beg{equation}\label{ERq}
\E (R_{\nu_{0},t}^{\mu})^{q}\leq \E e^{q(q-1)U_{t}}=\exp\left\{\ff {q(q-1)K_{2}^{2}} {2c_{0}} \De_{t}\right\}.
\end{equation}


Let $q_{1}=\ff {p^{*}\we 2+1} 2$, $q_{1}^{*}=\ff {q_{1}} {q_{1}-1}$ and $q_{2}=\ff {2(p^{*}\we 2)} {p^{*}\we 2+1}$.  For $f\in W^{1,p^{*}}_{\mu_{\infty}}$ with $\mu_{\infty}(f)=0$,
\beg{align*}
(\sL_{X^{\mu}_{t}}-\mu_{\infty})(f)&=\sL_{X^{\mu}_{t}}(f)=\E R_{\nu_{0},t}^{\mu}f(X_{t}^{\mu_{\infty}}(\nu_{0}))\\
&= \E(R_{\nu_{0},t}^{\mu}-1)f(X_{t}^{\mu_{\infty}}(\nu_{0}))+\E f(X_{t}^{\mu_{\infty}}(\nu_{0}))\\
&\leq \left(\E |R_{\nu_{0},t}^{\mu}-1|^{q_{1}^{*}}\right)^{\ff 1 {q_{1}^{*}}} \left(\E |f|^{q_{1}}(X_{t}^{\mu_{\infty}}(\nu_{0}))\right)^{\ff 1 {q_{1}}}+\nu_{0}(P^{\mu_{\infty}}_{t}f)\\
&=\left(\E |R_{\nu_{0},t}^{\mu}-1|^{q_{1}^{*}}\right)^{\ff 1 {q_{1}^{*}}} \left(\E |f|^{q_{1}}(X_{t}^{\mu_{\infty}}(\nu_{0}))\right)^{\ff 1 {q_{1}}}+[\nu_{0}(P^{\mu_{\infty}}_{t}f)-\mu_{\infty}(P^{\mu_{\infty}}_{t}f)].
\end{align*}
Assumption (B) and the It\^o formula imply that there exists $C>0$ such that
\[\E|X_{t}^{\mu_{\infty}}(x)-X_{t}^{\mu_{\infty}}(y)|^{q}\leq e^{C_{q}t}|x-y|^{q},~t\geq 0,~x,y\in\R^{d},~q\geq 1.\]
Then for $f\in C^{1}_{b}$ and $q>1$
\beg{align}\label{nnPxy}
|\nn P^{\mu_{\infty}}_{t}f(x)|^{q}&\leq\varlimsup_{y\to x} \ff {|P^{\mu_{\infty}}_{t}f(y)-P^{\mu_{\infty}}_{t}f(x)|^{q}} {|y-x|^{q}}= \varlimsup_{y\to x} \ff {|\E (f(X_{t}^{\mu_{\infty}}(y))- f(X_{t}^{\mu_{\infty}}(x)))|^{q}} {|y-x|^{q}}\nonumber\\
&\leq \varlimsup_{y\to x}\E\left|\ff { |f(X_{t}^{\mu_{\infty}}(y))-f(X_{t}^{\mu_{\infty}}(x))|} {|X_{t}^{\mu_{\infty}}(y)-X_{t}^{\mu_{\infty}}(x)|} \right|^{q} \left(\E \ff {|X_{t}^{\mu_{\infty}}(y)-X_{t}^{\mu_{\infty}}(x)|^{q^{*}}} {|y-x|^{q^{*}}}\right)^{\ff {q} {q^{*}} }\nonumber\\
&\leq e^{(q-1)Ct}\E|\nn f(X_{t}^{\mu_{\infty}}(x))|^{q}= e^{(q-1)C_{q}t}\left(P^{\mu_{\infty}}_{t}|\nn f|^{q}\right)(x).
\end{align}
Thus there is $C_{q_{1}}>0$ such that
\beg{equation}\label{nnP-inf-nnf}
\|\nn P^{\mu_{\infty}}_{t}f\|_{\infty}\leq e^{C_{q_{1}}t}\|P^{\mu_{\infty}}_{t}|\nn f|^{q_{1}}\|_{\infty}^{\ff 1 {q_{1}}},~t \geq 0.
\end{equation}
Combining this with  $\|P^{\mu_{\infty}}_{t}\|_{q_{2},\infty}<+\infty$, we have
\beg{align*}
\nu_{0}(P^{\mu_{\infty}}_{t}f)-\mu_{\infty}(P^{\mu_{\infty}}_{t}f)&\leq \WW_{1}(\nu_{0},\mu_{\infty})\|\nn P^{\mu_{\infty}}_{t}f\|_{\infty}\\
&\leq e^{C_{q_{1}}t}\WW_{p}(\nu_{0},\mu_{\infty})\| P^{\mu_{\infty}}_{t}|\nn f|^{q_{1}}\|_{\infty}^{\ff 1 {q_{1}}}\\
&\leq e^{C_{q_{1}}t}\WW_{p}(\nu_{0},\mu_{\infty})\|P^{\mu_{\infty}}_{t}\|_{q_{2},\infty}^{\ff 1 {q_{1}}}\||\nn f|^{q_{1}}\|_{L^{q_{2}}(\mu_{\infty})}^{\ff 1 {q_{1}}}\\
&\leq e^{C_{q_{1}}t}\|P^{\mu_{\infty}}_{t}\|_{q_{2},\infty}^{\ff 1 {q_{1}}} \WW_{p}(\nu_{0},\mu_{\infty})\| \nn f \|_{L^{p^{*}\we 2}(\mu_{\infty})}.
\end{align*}
Using $\|P^{\mu_{\infty}}_{t}\|_{q_{2},\infty}<+\infty$ again and the $L^{p^{*}\we 2}$-Poincar\'e inequality, we have
\beg{align*}
\E |f|^{q_{1}}(X_{t}^{\mu_{\infty}}(\nu_{0}))&\leq \|P^{\mu_{\infty}}_{t}|f|^{q_{1} }\|_{\infty}\leq \|P^{\mu_{\infty}}_{t}\|_{q_{2},\infty}\|f\|_{L^{p^{*}\we 2}(\mu_{\infty})}^{q_{1}}\\
&\leq \|P^{\mu_{\infty}}_{t}\|_{q_{2},\infty} K(p^{*}\we 2)^{q_{1}}\|\nn f\|_{L^{p^{*}\we 2}(\mu_{\infty})}^{q_{1}}\\
&\leq \|P^{\mu_{\infty}}_{t}\|_{q_{2},\infty}K(p^{*}\we 2)^{q_{1}}\|\nn f\|_{L^{p^{*} }(\mu_{\infty})}^{q_{1}} .
\end{align*}
Moreover, 
\beg{align*}
\E |R_{\nu_{0},t}^{\mu}-1|^{q_{1}^{*}}&=\E \left|\int_{0}^{1}(R_{\nu_{0},t}^{\mu})^{\th}\log R_{\nu_{0},t}^{\mu}\d\th\right|^{q_{1}^{*}}\\
&\leq \int_{0}^{1}\E (R_{\nu_{0},t}^{\mu})^{q_{1}^{*}\th}|\log R_{\nu_{0},t}^{\mu}|^{q_{1}^{*}}\d\th\\
&\leq \int_{0}^{1}\left(\E (R_{\nu_{0},t}^{\mu})^{2q_{1}^{*}\th-1}\right)^{\ff 1 2}\d\th\left(\E R_{\nu_{0},t}^{\mu} |\log R_{\nu_{0},t}^{\mu}|^{2q_{1}^{*}}\right)^{\ff 1 2}.
\end{align*}
Denote by $\tld \E$ the expectation w.r.t. $R_{\nu_{0},t}^{\mu} \P$ and 
\[M_{t}:=-\int_{0}^{t}\<\si(X_{s}^{\mu_{\infty}}(\nu_{0}))^{-1}(b(X_{s}^{\mu_{\infty}}(\nu_{0}),\mu_{\infty})-b(X_{s}^{\mu_{\infty}}(\nu_{0}),\mu_{s})),\d \tld B_{s}\>.\]
It follows from Jensen inequality and the B-D-G inequality that  
\beg{align*}
\E R_{\nu_{0},t}^{\mu} |\log R_{\nu_{0},t}^{\mu}|^{2q_{1}^{*}}&=\tld\E |\log R_{\nu_{0},t}^{\mu}|^{2q_{1}^{*}}=\tld \E\left| M_{t}+V_{t}\right|^{2q_{1}^{*}}\leq 2^{2q_{1}^{*}-1}\left( \tld\E |M_{t}|^{2q_{1}^{*}}+\tld\E |V_{t}|^{2q_{1}^{*}}\right)\\
&\leq C_{q_{1}^{*}}\left(\tld\E V_{t}^{q_{1}^{*}}+\tld\E V_{t}^{2q_{1}^{*}}\right)\leq C_{q_{1}^{*},K_{2},c_{0}}\left( U_{t}^{q_{1}^{*}}+ U_{t}^{2q_{1}^{*}}\right)\\
&\leq C_{q_{1}^{*},K_{2},c_{0}} \De_{t}^{q_{1}^{*}}\left(1+ \De_{t}^{q_{1}^{*}}\right),
\end{align*}
and 
\beg{align*}
\int_{0}^{1}\left(\E (R_{\nu_{0},t}^{\mu})^{2q_{1}^{*}\th-1}\right)^{\ff 1 2}\d\th&=\left(\int_{0}^{\ff 1 {2q_{1}^{*}}}+\int_{\ff 1 {2q_{1}^{*}}}^{\ff 1 {q_{1}^{*}}}+\int_{\ff 1 {q_{1}^{*}}}^{1}\right)\left(\E (R_{\nu_{0},t}^{\mu})^{2q_{1}^{*}\th-1}\right)^{\ff 1 2}\d\th\\
&\leq \int_{0}^{\ff 1 {2q_{1}^{*}}}e^{\ff 1 2(2q_{1}^{*}\th-1)(q_{1}^{*}\th-1)U_{t}}\d\th+\ff 1 {2q_{1}^{*}}+\int_{\ff 1 {q_{1}^{*}}}^{1}e^{\ff 1 2(2q_{1}^{*}\th-1)(q_{1}^{*}\th-1)U_{t}}\d\th\\
&\leq \left(\ff 1 {2q_{1}^{*}}e^{\ff 1 2U_{t}}+ \ff 1 {2q_{1}^{*}}+ (1-\ff 1 {q_{1}^{*}})e^{\ff 1 2(2q_{1}^{*}-1)(q_{1}^{*}-1)U_{t}} \right)\\
&\leq \exp\left\{\ff {(p^{*}\we 2+3)K_{2}^{2}} {2(p^{*}\we 2-1)^{2}c_{0}}\De_{t}\right\}. 
\end{align*}
Hence, there exist positive constants $C_{1},C_{2}$ such that
\beg{align*}
(\sL_{X^{\mu}_{t}}-\mu_{\infty})(f)&\leq C_{1}\|P^{\mu_{\infty}}_{t}\|_{q_{2},\infty}^{\ff 1 {q_{1}}}\De_{t}^{\ff 1 {2}}  e^{C_{2}\De_{t}}\|\nn f\|_{L^{p^{*}}(\mu_{\infty})}\\
&\quad\, +e^{C_{q_{1}}t}\|P^{\mu_{\infty}}_{t}\|_{q_{2},\infty}^{\ff 1 {q_{1}}} \WW_{p}(\nu_{0},\mu_{\infty})\| \nn f \|_{L^{p^{*}\we 2}(\mu_{\infty})},
\end{align*}
which implies \eqref{ad-Xmu-SN}.  This, together with \eqref{XY-0inf}, implies \eqref{lawX-mu-inf} .

\end{proof}

\beg{proof}[Proof of Proposition \ref{prp-2}]
For $f\in C_{b}^{2}$, since $P^{\mu_{\infty}}_{t}f\in C^{2}$, we have by the It\^o formula that
\beg{align*}
\d P^{\mu_{\infty}}_{t-s}f(X_{s}^{\mu})&=\left( L_{\mu_{s}}P^{\mu_{\infty}}_{t-s}f(X^{\mu}_{s})-L_{\mu_{\infty}}P^{\mu_{\infty}}_{t-s}f(X^{\mu}_{s})\right)\d s\\
&\quad\, +\<\nn (P^{\mu_{\infty}}_{t-s}f)(X_{s}^{\mu}),\si(X^{\mu}_{s})\d B_{s}\>\\
&= \<(b(X^{\mu}_{s},\mu_{s})-b(X^{\mu}_{s},\mu_{\infty})), \nn (P^{\mu_{\infty}}_{t-s}f)(X_{s}^{\mu})\>\d s\\
&\quad\, +\<\nn (P^{\mu_{\infty}}_{t-s}f)(X_{s}^{\mu}),\si(X^{\mu}_{s})\d B_{s}\>.
\end{align*}
Then
\beg{align}\label{Duha-int}
\sL_{X_{t}^{\mu} }(f) -\mu_{\infty}(f)&= (\nu_{0}-\mu_{\infty})(P^{\mu_{\infty}}_{t}f)\nonumber\\
&\quad\,+\int_{0}^{t}\E\left(\<(b(X_{s}^{\mu},\mu_{s})-b(X_{s}^{\mu},\mu_{\infty})), \nn P^{\mu_{\infty}}_{t-s}f(X_{s}^{\mu})\>\right)\d s.
\end{align}

We first prove that 
\[\sup_{t\in [0,T]}\|\sL_{X^{\mu}_{t}}-\mu_{\infty}\|_{W^{-1,p}_{\mu_{\infty},0}}<+\infty.\] 
To this aim, we first estimate $\E|\nn P^{\mu_{\infty}}_{t-s}f(X_{s}^{\mu} )|$.  Since $\nu_{0}:=\sL_{X^{\mu}_{0}}\in W^{-1,p}_{\mu_{\infty}}$, we have that
\beg{align}\label{nnP-ts}
\E|\nn P^{\mu_{\infty}}_{t-s}f(X_{s}^{\mu} )|&=\nu_{0}(P^{\mu}_{s}|\nn P^{\mu_{\infty}}_{t-s}f|)\nonumber\\
&\leq \|\nu_{0}-\mu_{\infty}\|_{W^{-1,p}_{\mu_{\infty},0}}\|\nn P^{\mu}_{s}|\nn P^{\mu_{\infty}}_{t-s}f|\|_{L^{p^{*}}(\mu_{\infty})}+\mu_{\infty}(P^{\mu}_{s}|\nn P^{\mu_{\infty}}_{t-s}f|).
\end{align}
It follows from \eqref{grad-P^s_mu} with $q=\ff {p^{*}+1} 2$ that
\beg{align*}
\|\nn P^{\mu}_{s}|\nn P^{\mu_{\infty}}_{t-s}f|\|_{L^{p^{*}}(\mu_{\infty})}\leq \ff {C_{\mu,(p^{*}+1)/2}} {\sq{s\we 1}} \left\|\left(P^{\mu}_{s}|\nn P^{\mu_{\infty}}_{t-s}f|^{\ff {p^{*}+1} {2}}\right)^{\ff 2 {p^{*}+1}}\right\|_{L^{p^{*}}(\mu_{\infty})}.
\end{align*}
Let $X^{\mu_{\infty}}_{s}(x)$ be the solution of \eqref{equ-mu-inf} with $X^{\mu_{\infty}}_{0}(x)=x$. Then
\beg{align*}
\d X^{\mu_{\infty}}_{s}(x)&= b(X^{\mu_{\infty}}_{s}(x),\mu_{\infty})\d s+\si(X^{\mu_{\infty}}_{s}(x))\d B_{s}\\
&=b(X^{\mu_{\infty}}_{s}(x),\mu_{s})\d s+\si(X^{\mu_{\infty}}_{s}(x))\d \hat B_{s},
\end{align*}
where
\[d\hat B_{s}:=\d B_{s}+ \si(X_{s}^{\mu_{\infty}}(x))^{-1}(b(X_{s}^{\mu_{\infty}}(x),\mu_{\infty})-b(X_{s}^{\mu_{\infty}}(x),\mu_{s}))\d s.\]
Let 
\beg{align*}
R_{s}(x)&=\exp\left\{-\int_{0}^{s}\<\si(X_{t}^{\mu_{\infty}}(x))^{-1}(b(X_{t}^{\mu_{\infty}}(x),\mu_{\infty})-b(X_{t}^{\mu_{\infty}}(x),\mu_{t})),\d B_{t}\>\right.\\
&\quad\, \left.-\ff 1 2 \int_{0}^{s}|\si(X_{t}^{\mu_{\infty}}(x))^{-1}(b(X_{t}^{\mu_{\infty}}(x),\mu_{\infty})-b(X_{t}^{\mu_{\infty}}(x),\mu_{t}))|^{2}\d t\right\}.
\end{align*}
Since 
\beg{align*}
\ff 1 2 \int_{0}^{T}|\si(X_{t}^{\mu_{\infty}}(x))^{-1}(b(X_{t}^{\mu_{\infty}}(x),\mu_{\infty})-b(X_{t}^{\mu_{\infty}}(x),\mu_{t}))|^{2}\d t&\leq \ff {K_{2}^{2}} {2c_{0}} \int_{0}^{T}\WW_{p}(\mu_{s},\mu_{\infty})^{2}\d s,
\end{align*}
we have that $R_{T}(x)\P$ is a probability measure and under $R_{T}(x)\P$, $\{\hat B_{t}\}_{0\leq t\leq T}$ is a Brownian motion. Due to the uniqueness of the solution to \eqref{freezing} and \eqref{ERq}, we have
\beg{align*}
P^{\mu}_{s}|\nn P^{\mu_{\infty}}_{t-s}f|^{\ff {p^{*}+1} 2}(x)&=\E R_{T}(x)|\nn P^{\mu_{\infty}}_{t-s}f|^{\ff {p^{*}+1} {2}}(X^{\mu_{\infty}}_{s}(x))\\
&\leq  \left(\E R_{s}(x)^{\ff {2p^{*}} {p^{*}-1}}\right)^{\ff {p^{*}-1} {2p^{*}}}\left(\E|\nn P^{\mu_{\infty}}_{t-s}f|^{p^{*}}(X^{\mu_{\infty}}_{s}(x))\right)^{\ff {p^{*}+1} {2p^{*}} }\\
&\leq \exp\left\{ \ff {(p^{*}+1)K_{2}^{2}} {2(p^{*}-1)c_{0}} \int_{0}^{s}\WW_{p}(\mu_{r},\mu_{\infty})^{2}\d r\right\}\left(P^{\mu_{\infty}}_{s}|\nn P^{\mu_{\infty}}_{t-s}f|^{p^{*}}(x)\right)^{\ff {p^*+1} {2p^{*}}}.
\end{align*}
Combining this with \eqref{nnP-CK}, we have
\beg{align*}
\|\nn P^{\mu}_{s}|\nn P^{\mu_{\infty}}_{t-s}f|\|_{L^{p^{*}}(\mu_{\infty})}
&\leq \ff {C_{\mu,(p^{*}+1)/2}} {\sq{s\we 1}} \left\|\left(P^{\mu}_{s}|\nn P^{\mu_{\infty}}_{t-s}f|^{\ff {p^{*}+1} 2}\right)^{\ff 2 {p^{*}+1}}\right\|_{L^{p^{*}}(\mu_{\infty})}\\
&\leq \ff {C_{\mu,(p^{*}+1)/2}\exp\{ \ff {\De_{s} K_{2}^{2}} {(p^{*}-1)c_{0}} \}} {\sq{s\we 1}} \|\left(P^{\mu_{\infty}}_{s}|\nn P^{\mu_{\infty}}_{t-s}f|^{p^{*}}\right)^{\ff 1 {p^{*}}}\|_{L^{p^{*}}(\mu_{\infty})}\\
&= \ff {C_{\mu,(p^{*}+1)/2}\exp\{ \ff {(p-1)\De_{s} K_{2}^{2}} {c_{0}} \}} {\sq{s\we 1}}\| P^{\mu_{\infty}}_{s}|\nn P^{\mu_{\infty}}_{t-s}f|^{p^{*}} \|_{L^{1}(\mu_{\infty})}^{\ff 1 {p^{*}}}\\
&=\ff {C_{\mu,(p^{*}+1)/2}\exp\{ \ff {(p-1)\De_{s} K_{2}^{2}} { c_{0}} \}} {\sq{s\we 1}} \|  \nn P^{\mu_{\infty}}_{t-s}f \|_{L^{p^{*}}(\mu_{\infty})} \\
&\leq \ff {C_{\mu,(p^{*}+1)/2}\tld C} {\sq{s\we 1}} \exp\left\{\tld K_{1}(t-s)+ \ff {(p-1)\De_{s} K_{2}^{2}} {c_{0}}  \right\}\|  \nn f \|_{L^{p^{*}}(\mu_{\infty})}.
\end{align*}
Similarly, 
\beg{align*}
\mu_{\infty}\left(P^{\mu}_{s}|\nn P^{\mu_{\infty}}_{t-s}f|\right)&=\int_{\R^{d}}\left(\E R_{T}(x)|\nn P^{\mu_{\infty}}_{t-s}f|(X^{\mu_{\infty}}_{s}(x))\right)\mu_{\infty}(\d x)\\
&\leq  \int_{\R^{d}}\left(\E R_{s}(x)^{p}\right)^{\ff 1 p}\left(\E|\nn P^{\mu_{\infty}}_{t-s}f|^{p^{*}}(X^{\mu_{\infty}}_{s}(x))\right)^{\ff 1 {p^{*}} }\mu_{\infty}(\d x)\\
&\leq \exp\left\{ \ff {(p-1)K_{2}^{2}} {2c_{0}} \De_{s}\right\}\|\nn P^{\mu_{\infty}}_{t-s}f\|_{L^{p^{*}}(\mu_{\infty})}\\
&\leq \tld C\exp\left\{\tld K_{1}(t-s)+ \ff {(p-1)K_{2}^{2}} {2c_{0}} \De_{s}\right\}\|  \nn f \|_{L^{p^{*}}(\mu_{\infty})}.
\end{align*}
Substituting these into \eqref{nnP-ts}, we have 
\beg{align}\label{nnPtsX}
&\E|\nn P^{\mu_{\infty}}_{t-s}f(X_{s}^{\mu} )|\nonumber\\
&\leq \tld C e^{\tld K_{1}^{+}t}\left(\ff {C_{\mu,(p^{*}+1)/2} \|\nu_{0}-\mu_{\infty}\|_{W^{-1,p}_{\mu_{\infty},0}}} {\sq{s\we1}}+1\right)\exp\left\{\ff {(p-1)K_{2}^{2}} {c_{0}} \De_{s}  \right\}\|  \nn f \|_{L^{p^{*}}(\mu_{\infty})}.
\end{align}
Let
\[G_{t}=\int_{0}^{t}\E\<(b(X^{\mu}_{s} ,\mu_{s})-b(X^{\mu}_{s} ,\mu_{\infty})), \nn P^{\mu_{\infty}}_{t-s}f(X_{s}^{\mu} )\>\d s.\]
Noticing that $\De_{t},\WW_{p,t}(\mu,\mu_{\infty})$ are finite and increasing in $t$, there exists a positive constant $\tld C_{t}$ which is increasing in $t$ such that
\beg{align}\label{Gtup}
G_{t}&\leq K_{2} \int_{0}^{t}\WW_{p}(\mu_{s},\mu_{\infty})\E |\nn P^{\mu_{\infty}}_{t-s}f(X_{s}^{\mu} )|\d s\nonumber\\
&\leq \tld C e^{\tld K_{1}^{+}t}\exp\left\{ \ff {(p-1)K_{2}^{2}} {c_{0}}\De_{t}\right\}\|  \nn f \|_{L^{p^{*}}(\mu_{\infty})}\nonumber\\
&\quad\,\times\Big\{ C_{\mu,(p^{*}+1)/2} \|\nu_{0}-\mu_{\infty}\|_{W^{-1,p}_{\mu_{\infty},0}}\WW_{p,t}(\mu,\mu_{\infty})\int_{0}^{t }\ff {\d s} {\sq{s\we 1}}+\int_{0}^{t}\WW_{p}(\mu_{s},\mu_{\infty})\d s\Big\}\nonumber\\
&\leq \tld C_{t}(\sq t\vee t)\|\nn f \|_{L^{p^{*}}(\mu_{\infty})}.
\end{align}
Due to \eqref{nnP-CK}, we have
\[(\nu_{0}-\mu_{\infty})(P^{\mu_{\infty}}_{t}f)\leq \|\nu_{0}-\mu_{\infty}\|_{W^{-1,p}_{\mu_{\infty},0}}\|\nn P^{\mu_{\infty}}_{t}f\|_{L^{p^{*}}(\mu_{\infty})}\leq C\|\nu_{0}-\mu_{\infty}\|_{W^{-1,p}_{\mu_{\infty},0}}e^{\tld K_{1}t}\|\nn f\|_{L^{p^{*}}(\mu_{\infty})}.\]
Combining this with \eqref{Gtup} and \eqref{Duha-int}, we have a positive constant 
\beg{align*}
&\|\sL_{X^{\mu}_{t}}-\mu_{\infty}\|_{W^{-1,p}_{\mu_{\infty},0}}\leq Ce^{\tld K_{1}t}\|\nu_{0}-\mu_{\infty}\|_{W^{-1,p}_{\mu_{\infty},0}}+\tld C_{t}(\sq t\vee t)<+\infty,~t>0.
\end{align*}

Finally, we prove $\sL_{X_{\cdot}^{\mu}}\in C([0,T],W^{-1,p}_{\mu_{\infty}})$. For $t_{1}\in [0,T)$ and $t_{2}>0$ with $t_{1}+t_{2}\leq T$,
\beg{align*}
|G_{t_{1}+t_{2}}-G_{t_{1}}|&\leq \int_{t_{2}}^{t_{1}+t_{2}}|\E\<(b(X^{\mu}_{s} ,\mu_{s})-b(X^{\mu}_{s} ,\mu_{s-t_{2}})),  \nn P^{\mu_{\infty}}_{t_{2}+t_{1}-s}f(X_{s}^{\mu} )\>|\d s\\
&\quad\, +\left|\int_{t_{2}}^{t_{1}+t_{2}} \E\<b(X^{\mu}_{s} ,\mu_{s-t_{2}})-b(X^{\mu}_{s} ,\mu_{\infty}),  \nn P^{\mu_{\infty}}_{t_{2}+t_{1}-s}f(X_{s}^{\mu} )\>\d s\right.\\
&\qquad\qquad \left. -\int_{0}^{t_{1}}\E\<b(X^{\mu}_{s} ,\mu_{s})-b(X^{\mu}_{s} ,\mu_{\infty}),\nn P^{\mu_{\infty}}_{t_{1}-s}f(X^{\mu}_{s} )\>\d s \right|\\
&\quad\, +\int_{0}^{t_{2} }|\E\<(b(X^{\mu}_{s} ,\mu_{s})-b(X^{\mu}_{s} ,\mu_{\infty})),  \nn P^{\mu_{\infty}}_{t_{2}+t_{1}-s}f(X_{s}^{\mu} )\>|\d s\\
& \leq \int_{t_{2}}^{t_{1}+t_{2}}|\E\<(b(X^{\mu}_{s} ,\mu_{s})-b(X^{\mu}_{s} ,\mu_{s-t_{2}})),  \nn P^{\mu_{\infty}}_{t_{2}+t_{1}-s}f(X_{s}^{\mu} )\>|\d s \\
&\quad\, +\int_{0}^{t_{1}}|(\sL_{X_{s+t_{2}}^{\mu} }-\sL_{X_{s}^{\mu} })(\<b(\cdot,\mu_{s})-b(\cdot,\mu_{\infty}),\nn P^{\mu_{\infty}}_{t_{1}-s}f(\cdot)\>)|\d s\\
&\quad\, +\int_{0}^{t_{2} }|\E\<(b(X^{\mu}_{s} ,\mu_{s})-b(X^{\mu}_{s} ,\mu_{\infty})),  \nn P^{\mu_{\infty}}_{t_{2}+t_{1}-s}f(X_{s}^{\mu} )\>|\d s\\
& =: I_{1}+I_{2}+I_{3}.
\end{align*}
For $I_{1}$ and $I_{3}$, it follows from \eqref{|b-b|} and \eqref{nnPtsX} that there exists a positive constant $\hat C_{1}$ depending on $\mu_{\cdot},\mu_{\infty},\nu_{0},T,p,\tld K_{1}^{+}$ such that
\beg{align*}
I_{1}&\leq K_{2}\int_{t_{2}}^{t_{1}+t_{2}}\WW_{p}(\mu_{s},\mu_{s-t_{2}})\E|\nn P^{\mu_{\infty}}_{t_{2}+t_{1}-s}f(X_{s}^{\mu})|\d s\\
& \leq \hat C_{1}\|  \nn f \|_{L^{p^{*}}(\mu_{\infty})}\int_{t_{2}}^{t_{1}+t_{2}} \ff {\WW_{p}(\mu_{s},\mu_{s-t_{2}})} {\sq{s\we 1}}\d s,\\
I_{3}& \leq \hat C_{1}\|  \nn f \|_{L^{p^{*}}(\mu_{\infty})}\int_{0}^{t_{2}} \ff {\WW_{p}(\mu_{s},\mu_{\infty})} {\sq{s\we 1}} \d s\\
&\leq 2\hat C_{1}\|  \nn f \|_{L^{p^{*}}(\mu_{\infty})} \WW_{p,T}(\mu,\mu_{\infty})(\sq t_{2}\vee t_{2}).
\end{align*}
For $I_{2}$, due to \eqref{|b-b|} and \eqref{nnb-b}, we have 
\beg{align*}
&|\nn (\<b(\cdot,\mu_{s})-b(\cdot,\mu_{\infty}),\nn P^{\mu_{\infty}}_{t_{1}-s}f\>)(x)|\\
&\leq \|\nn (b(\cdot,\mu_{s})- b(\cdot,\mu_{\infty}))\|_{\infty}|\nn P^{\mu_{\infty}}_{t_{1}-s}f(x)|+K_{2}\WW_{p}(\mu_{s},\mu_{\infty})|\nn^{2}P^{\mu_{\infty}}_{t_{1}-s}f(x)|\\
&\leq (K_{2}\vee K_{3})\WW_{p,s}(\mu,\mu_{\infty}) \left(|\nn P^{\mu_{\infty}}_{t_{1}-s}f(x)|+|\nn^{2}P^{\mu_{\infty}}_{t_{1}-s}f(x)|\right).
\end{align*}
This, together with \eqref{nnP-CK} and \eqref{nn2P-CK}, yields that
\beg{align*}
&\|\nn (\<b(\cdot,\mu_{s})-b(\cdot,\mu_{\infty}),\nn P^{\mu_{\infty}}_{t_{1}-s}f(\cdot)\>)\|_{L^{p^{*}}(\mu_{\infty})}\\
&\leq (K_{2}\vee K_{3})\WW_{p,s}(\mu,\mu_{\infty})  \left(\|\nn P^{\mu_{\infty}}_{t_{1}-s}f\|_{L^{p^{*}}(\mu_{\infty})}+\|\nn^{2} P^{\mu_{\infty}}_{t_{1}-s}f\|_{L^{p^{*}}(\mu_{\infty})}\right)\\
&\leq 2(K_{2}\vee K_{3})\tld C e^{\tld K_{1}(t_{1}-s)}\WW_{p,s}(\mu,\mu_{\infty})  \ff {\|\nn f\|_{L^{p^{*}}(\mu_{\infty})}} {\sq{(t_{1}-s)\we 1}} .
\end{align*}
Thus there exists $\hat C_{2}>0$ depending on $T,\mu_{\cdot},\mu_{\infty},p$
\beg{align*}
I_{2}&\leq \int_{0}^{t_{1}}\|\sL_{X_{s+t_{2}}^{\mu} }-\sL_{X_{s}^{\mu} }\|_{W^{-1,p}_{\mu_{\infty},0}}\|\nn (\<b(\cdot,\mu_{s})-b(\cdot,\mu_{\infty}),\nn P^{\mu_{\infty}}_{t_{1}-s}f(\cdot)\>)\|_{L^{p^{*}}(\mu_{\infty})}\d s\\
&\leq \hat C_{2}\|\nn f\|_{L^{p^{*}}(\mu_{\infty})} \int_{0}^{t_{1}}  \ff {\|\sL_{X_{s+t_{2}}^{\mu} }-\sL_{X_{s}^{\mu} }\|_{W^{-1,p}_{\mu_{\infty},0}}} {\sq{(t_{1}-s)\we 1}} \d s.
\end{align*}
Hence, combining these with \eqref{Duha-int}, 
we have a positive constant $\hat C_{4}$ depending on  $p$, $\mu$, $\nu_{0}$, $\mu_{\infty}$, $\tld K_{1}^{+}$ and $T$ such that
\beg{align*}
&\|\sL_{X^{\mu}_{t_{2}+t_{1}} }-\sL_{X^{\mu}_{ t_{1}} }\|_{W^{-1,p}_{\mu_{\infty},0}}\leq \|(P^{\mu_{\infty}}_{t_{2}+t_{1}})^{*}\nu_{0}-(P^{\mu_{\infty}}_{t_{1}})^{*}\nu_{0}\|_{W^{-1,p}_{\mu_{\infty},0}}\\
&+ \hat C_{4} \left(\int_{t_{2}}^{t_{1}+t_{2}}\ff {\WW_{p}(\mu_{s},\mu_{s-t_{2}})} {\sq{s\we 1}}\d s+\int_{0}^{t_{1}}  \ff {\|\sL_{X_{s+t_{2} }^{\mu} }-\sL_{X_{s}^{\mu} }\|_{W^{-1,p}_{\mu_{\infty},0}}} {\sq{(t_{1}-s)\we 1}} \d s
+\sq{t_{2}}\vee t_{2}\right).
\end{align*}
It follows from the generalized Gronwall inequality, see e.g. \cite[Lemma 7.1]{ZSQ25-loc}, that 
\beg{align*}
\|\sL_{X^{\mu}_{t_{2}+t_{1}} }-\sL_{X^{\mu}_{ t_{1}} }\|_{W^{-1,p}_{\mu_{\infty},0}}&\leq \ga_{1}(t_{1},t_{2})+ \hat C_{4} \Ga_{1}(t_{1},t_{2})+ \Ga_{3}(t_{1})\Ga_{2}(t_{1},t_{2})\e^{\hat C_{4}^{2}\hat\varphi_{0}(t_{1})},
\end{align*}
where
\beg{align*}
\ga_{1}(t_{1},t_{2})&=\|(P^{\mu_{\infty}}_{t_{2}+t_{1}})^{*}\nu_{0}-(P^{\mu_{\infty}}_{t_{1}})^{*}\nu_{0}\|_{W^{-1,p}_{\mu_{\infty},0}}+\hat C_{4} \left(\int_{t_{2}}^{t_{1}+t_{2}}\ff {\WW_{p}(\mu_{s},\mu_{s-t_{2}})} {\sq{s\we 1}}\d s+\sq{t_{2}}\vee t_{2}\right),\\
\Ga_{1}(t_{1},t_{2})&=\int_{0}^{t_{1}}\ff {\ga_{1}(s,t_{2})} {\sq{(t_{1}-s)\we 1}}\d s,\\
\Ga_{2}(t_{1},t_{2})&=\int_{0}^{t_{1}}\left(\ga_{1}(s,t_{2})+ \hat C_{4}\Ga_{1}(s,t_{2})\right)\d s,\\
\Ga_{3}(t)&=\hat C_{4}^{2}\left(B\left(\ff 1 2,\ff 1 2\right)+2\sq{t-1}\1_{[1\leq t\leq 2]}+t\1_{[t>2]}\right), \\
\hat\varphi_{0}(t)&=B\left(\ff 1 2,\ff 1 2\right)t+\ff 4 3((t\vee 1)\we 2-1)^{\ff 3 2}+\ff {(t\vee 2)^{2}-4} 2.
\end{align*} 
Because $P^{\mu_{\infty}}_{t}$ is strongly continuous on $W^{1,p^{*}}_{\mu_{\infty},0}$, it follows from Remark \ref{rem-App} that $t\mapsto (P^{\mu_{\infty}}_{t})^{*}(\nu_{0}-\mu_{\infty})$ is continuous in $W^{-1,p}_{\mu_{\infty},0}$. This, together with the fact that $(P^{\mu_{\infty}}_{t})^{*}\mu_{\infty}=\mu_{\infty}$ and $\mu_{\cdot}\in C([0,T],\WW_{p})$, yields that \(\displaystyle\lim_{t_{2}\ra 0^{+}}\ga_{1}(t_{1},t_{2})=0\). Then, the Lebesgue convergence theorem yields that
\[\lim_{t_{2}\ra 0^{+}}\left(\Ga_{1}(t_{1},t_{2})+\Ga_{2}(t_{1},t_{2})\right)=0,~t_{1}\geq 0.\]
Thus
\[\lim_{t_{2}\ra 0^{+}}\|\sL_{X^{\mu}_{t_{2}+t_{1}} }-\sL_{X^{\mu}_{ t_{1}} }\|_{W^{-1,p}_{\mu_{\infty},0}}=0,~t_{1}\in [0,T).\]
When $t_{1}>0$, replacing $t_{1}$ by $t_{1}-t_{2}$, we also have that
\beg{align*}
\|\sL_{X^{\mu}_{ t_{1}} }-\sL_{X^{\mu}_{ t_{1}-t_{2}} }\|_{W^{-1,p}_{\mu_{\infty},0}}&\leq \ga_{1}(t_{1}-t_{2},t_{2})+ \hat C_{4}\Ga_{1}(t_{1}-t_{2},t_{2}) + \Ga_{3}(t_{1}-t_{2})\Ga_{2}(t_{1}-t_{2},t_{2})\e^{\hat C_{4}^{2}\hat\varphi_{0}(t_{1})},
\end{align*}
which implies 
\[\lim_{t_{2}\ra 0^{+}}\|\sL_{X^{\mu}_{t_{1}} }-\sL_{X^{\mu}_{ t_{1}-t_{2}} }\|_{W^{-1,p}_{\mu_{\infty},0}}=0,~t_{1}\in (0,T].\]
Therefore, $t\mapsto \sL_{X^{\mu}_{t}}$ is continuous in $W^{-1,p}_{\mu_{\infty}}$.

\end{proof}


\section{Generation and regularity of $Q_{t}$}

This section is devoted to the generation and regularity of the semigroup $Q_{t}$. 

\beg{lem}\label{lem-gen-Q}
Let $q\in [1,+\infty)$,  $\{P_{t}\}_{t\geq 0}$ be a $C_{0}$-semigroup of contractions on $L^{q}(\mu_{\infty})$ and $S$ be a bounded operator from $W^{1,q}_{\mu_{\infty}}$ to $L^{q}(\mu_{\infty})$. Assume that $P_{t}$ and $S$ satisfy  \\
(1) When restricted to $W^{1,q}_{\mu_\infty}$, $\{P_t\}_{t\geq 0}$ is a $C_0$-semigroup on $W^{1,q}_{\mu_\infty}$ and
there is $C_0>0$ such that
\beg{equation}\label{nnP-L2}
\|\nn P_tf\|_{L^q(\mu_\infty)}\leq \ff {C_0} {\sq{t\we 1}}\|f\|_{L^q(\mu_\infty)},~t\geq 0.
\end{equation}
(2) The mapping $[0,+\infty)\ni t\mapsto P_tS$ is continuous w.r.t. the operator norm $\|\cdot\|_{W,q}$ from $W^{1,q}_{\mu_{\infty}}$ to $L^{q}(\mu_{\infty})$. \\
Then there is a unique $C_0$-semigroup $Q_t$ on $L^q(\mu_\infty)$ satisfying 
\beg{equation}\label{Qt-Pt-int}
Q_tf=P_t f+\int_0^t P_{s}SQ_{t-s}f\d s,~t\geq 0,~f\in L^q(\mu_\infty)
\end{equation}
where the integral converges in $W^{1,q}_{\mu_\infty}$, and there is $C_{1}>0$ which depends on $C_0$ in \eqref{nnP-L2} and $\|S\|_{W,q}$ such that for any $f\in L^q(\mu_\infty)$
\beg{align}\label{exp-Qt}
\|Q_tf\|_{L^q(\mu_\infty)}&\leq  \left(1+ 2C_1\|S\|_{W,q}\sq{t} e^{C_1t}\right)\|f\|_{L^q(\mu_\infty)},~t\geq 0,\\
\|Q_tf\|_{W^{1,q}_{\mu_\infty}}&\leq \ff {C_1} {\sq t} e^{C_1t}\|f\|_{L^q(\mu_\infty)},~t>0,~f\in L^q(\mu_\infty).\label{Q-W1p}
\end{align}
The generator of $Q_t$ is $L+S$ and $\sD(L+S)=\sD(L)$, where $L$ is the generator of $P_{t}$ on $L^{q}(\mu_{\infty})$, and 
\begin{align}\label{intQSP}
Q_tf=P_t f+\int_0^t Q_{t-s}SP_{s}f\d s,~t\geq 0,~f\in L^q(\mu_\infty).
\end{align}
Moreover,   $Q_t$ is also a $C_0$-semigroup on  $W^{1,q}_{\mu_\infty}$. Furthermore, if $\mu_{\infty}$ is an invariant probability measure of $P_{t}$ and if $\mu_{\infty}(Sf)=0$ for every $f\in W^{1,q}_{\mu_{\infty}}$, then $\mu_{\infty}$ is invariant for $Q_{t}$, i.e. $\mu_{\infty}(Q_{t}f)=\mu_{\infty}(f)$ for any $f\in L^{q}(\mu_{\infty})$;  if $P_{t}$ is a Markov semigroup and $S\1=0$, then $Q_{t}\1=\1$. 
\end{lem}

For the regularity of $Q_{t}f$, the following lemma follows verbatim from the proof of \cite[Theorem 4.2]{ZSQ25-loc}, with $W^{1,2}_{\mu_{\infty}}$ and $L^{2}(\mu_{\infty})$ replaced by $W^{1,q}_{\mu_{\infty}}$ and $L^{q}(\mu_{\infty})$, respectively. Let $G_{f}(t,z)=Q_{t}f(z)-P_{t}f(z)$, and
\beg{align*}
G_{f}^{(1)}(t,z)=\int_0^t\nn P_sSQ_{t-s}f(z)\d s,\qquad G_{f}^{(2)}(t,z)=\int_0^t\nn^2 P_sSQ_{t-s}f(z)\d s.
\end{align*}

\beg{lem}\label{regul-P-Q}
Let $P_t$ and $S$ satisfy  assumptions (1) and (2) of Lemma \ref{lem-gen-Q}. Suppose that for any $t>0$ and $f\in W^{1,q}_{\mu_\infty}$,  $P_tSf\in C^1$ and there is a locally bounded measurable function $1\leq V_1\in L^q(\mu_\infty)$ such that
\beg{equation}\label{nnPS-p}
|\nn P_tSf|(z)\leq \ff {Ce^{Ct}} {\sq{t}}V_1(z)\|f\|_{W^{1,q}_{\mu_\infty}}.
\end{equation}
Then for any $f\in L^q(\mu_\infty)$, $G_f(\cdot,\cdot)\in C^{0,1}((0,+\infty)\times\R^d)$ and $\nn G_f=G_f^{(1)}$ with
\beg{equation}\label{nnG1}
\left|G_{f}^{(1)}(t,z)\right|\leq Ce^{Ct}V_1(z)\|f\|_{L^q(\mu_\infty)},~t> 0,~z\in\R^d,~f\in L^q(\mu_\infty).
\end{equation}
Moreover,   if $f\in W^{1,q}_{\mu_\infty}$, then 
\beg{equation}\label{ad-G1nn}
\left|G_{f}^{(1)}(t,z)\right|\leq C\sq t e^{Ct}V_1(z)\|f\|_{W^{1,q}_{\mu_\infty}},~t\geq 0,~z\in\R^d,~f\in W^{1,q}_{\mu_\infty},
\end{equation}
and  $G_f(\cdot,\cdot)\in C^{0,1}([0,+\infty)\times\R^d)$. 

Assume in addition that for any $t>0$ and $f\in W^{1,q}_{\mu_\infty}$, $P_tSf\in C^2$ and there exist a locally bounded function $1\leq V_2\in L^q(\mu_\infty)$ and a positive function $\th\in L^1_{loc}([0,+\infty))$ such that  
\beg{align}\label{int-ths}
\Th(t)&:=\int_0^t \ff {\th(s)} {\sq{t-s}}\d s<+\infty,~t>0,\\
|\nn^2 P_tSf|(z)&\leq  Ce^{Ct}\th(t) V_2(z)\|f\|_{W^{1,q}_{\mu_\infty}},~z\in\R^d,t> 0.\label{nn2PS-p}
\end{align}
Then  for any $f\in L^q(\mu_\infty)$, $G_f(\cdot,\cdot)\in C^{0,2}((0,+\infty)\times\R^d)$ and $\nn^2 G_f=G_f^{(2)}$ with
\beg{equation}\label{nnG2}
\left|G_{f}^{(2)}(t,z)\right|\leq C\Th(t)e^{Ct}V_2(z)\|f\|_{L^q(\mu_\infty)},~t> 0,~z\in\R^d,~f\in L^q(\mu_\infty).
\end{equation}
Moreover, if $f\in W^{1,q}_{\mu_\infty}$, then $G_f(\cdot,\cdot)\in C^{0,2}([0,+\infty)\times\R^d)$ and
\beg{align}\label{Gf2W12}
\left|G_{f}^{(2)}(t,z)\right|\leq C\|\th\|_{L^1[0,t]}e^{Ct}V_2(z)\|f\|_{W^{1,q}_{\mu_\infty}},~t\geq 0,~z\in\R^d,~f\in W^{1,q}_{\mu_\infty}.
\end{align}
\end{lem}

Applying Lemma \ref{lem-gen-Q} and Lemma \ref{regul-P-Q} to $P^{\mu_{\infty}}_{t}$ and $\bar A$, we have the following corollary.
\beg{cor}\label{cor-L+A}
Assume {\bf (A0)} and the assumptions of Theorem \ref{thm0} (1) hold. Then there exists $Q_{t}$, generated by $L_{\mu_{\infty}}+\bar A$, satisfying all the assertions of Lemma \ref{lem-gen-Q} with $q=p^{*}$. Moreover,  for any $f\in C^2_b$, $Q_\cdot f(\cdot)\in C^{1,2}([0,+\infty)\times\R^d)$,  \eqref{ad-G1nn} and \eqref{Gf2W12} hold with $V_{1}(x)=V_{2}(x)=(1+|x|^{2})^{\ff p 2}$. 
\end{cor}

Finally, we give explicit gradient estimates of $Q_{t}$. 
 
\beg{lem}\label{lem-reg-PQ}
Let $q\in [1,+\infty)$. Assume that {\bf ($L^{q}$-Poinc.)} holds for $\mu_{\infty}$, and there exist positive constants $C,\la_{Q}$ such that  
\beg{align}\label{exp-grad}
\|\nn P^{\mu_{\infty}}_{t}f\|_{L^{q}(\mu_{\infty})}&\leq C\|\nn f\|_{L^{q}(\mu_{\infty})},~f\in W^{1,q}_{\mu_{\infty}},~t\in [0,1]\\
\|Q_{t}(f-\mu_{\infty}(f))\|_{L^{q}(\mu_{\infty})}&\leq Ce^{-\la_{Q}t}\|f-\mu_{\infty}(f)\|_{L^{q}(\mu_{\infty})},~f\in L^{q}(\mu_{\infty}),~t\geq 0.\label{exp-Qbarf}
\end{align}
Then there exists $C>0$ such that
\beg{equation}\label{equ-nnQ-f}
\| Q_{t}(f-\mu_{\infty}(f))\|_{W^{1,q}_{\mu_{\infty}}} \leq  C e^{-\la_{Q}t}\|\nn f\|_{L^{q}(\mu_{\infty})},~f\in W^{1,q}_{\mu_{\infty}},~t\geq 0.
\end{equation}
Assume in addition that $\bar A$ is bounded on $W^{1,q}_{\mu_{\infty}}$, for all $f\in W^{1,q}_{\mu_{\infty}}$ and $t>0$, we have $P^{\mu_{\infty}}_{t}f\in W^{2,q}_{\mu_{\infty}}$ and  there exists a constant $C>0$ such that
\beg{align}\label{nn2P-fW}
\|\nn^{2}P^{\mu_{\infty}}_{t}f\|_{L^{q}(\mu_{\infty})} \leq \ff C {\sq t}\|f\|_{W^{1,q}_{\mu_{\infty}}},~0<t\leq 1.
\end{align}
Then $Q_{t}f\in W^{2,q}_{\mu_{\infty}}$ and there exists $C>0$ such that
\beg{equation}\label{nn2Q-nnf}
\|\nn^{2}Q_{t}f\|_{L^{q}(\mu_{\infty})}\leq \ff C  {\sq{t\we1}}e^{-\la_{Q}t}\|\nn f\|_{L^{q}(\mu_{\infty})},~t>0,~f\in W^{1,q}_{\mu_{\infty}}.
\end{equation}
\end{lem}

\subsection{Proof of Lemma \ref{lem-gen-Q}, Corollary \ref{cor-L+A} and Lemma \ref{lem-reg-PQ}}

\beg{proof}[Proof of Lemma \ref{lem-gen-Q}]
The main part of the proof of Lemma \ref{lem-gen-Q} follows verbatim from that of \cite[Theorem 4.1]{ZSQ25-loc} with $W^{1,2}_{\mu_{\infty}}$ and $L^{2}(\mu_{\infty})$ replaced by $W^{1,q}_{\mu_{\infty}}$ and $L^{q}(\mu_{\infty})$. We only prove \eqref{intQSP} and the last assertion of Lemma \ref{lem-gen-Q}.

We first prove \eqref{intQSP}. To this aim, we only have to prove that the mapping  $[0,+\infty)\ni t\mapsto Q_{t}S$ is continuous w.r.t. $\|\cdot\|_{W,q}$, then \eqref{intQSP} follows from \eqref{exp-Qt}, \eqref{Q-W1p}, and \eqref{Qt-Pt-int} with swapping $P_{t}$ and $Q_{t}$ and replacing $S$ by $-S$. For any $f\in W^{1,q}_{\mu_{\infty}}$, 
\beg{align*}
\|Q_tSf-Sf\|_{L^{q}(\mu_{\infty})}&\leq \|P_t Sf-Sf\|_{L^{q}(\mu_{\infty})}+\int_0^t \| P_{s}SQ_{t-s}Sf\|_{L^{q}(\mu_{\infty})}\d s\\
&\leq \|P_t Sf-Sf\|_{L^{q}(\mu_{\infty})}+\int_0^t \| P_{s}S\|_{W,q}\|Q_{t-s}Sf\|_{W^{1,q}_{\mu_{\infty}}}\d s\\
&\leq \|P_t Sf-Sf\|_{L^{q}(\mu_{\infty})}+\int_0^t \ff {\| P_{s}S\|_{W,q}e^{C(t-s)}} {\sq{t-s}} \d s\|Sf\|_{L^{q}(\mu_{\infty})},
\end{align*}
where we have used \eqref{exp-Qt} and \eqref{Q-W1p} in the last inequality. This implies that
\beg{align*}
\|Q_{t}S-S\|_{W,q}&\leq \|P_t S-S\|_{W,q}+\int_0^t \ff {\|S\|_{W,q}\| P_{s}S\|_{W,q}} {\sq{t-s}} e^{C(t-s)}\d s\\
&\leq \|P_t S-S\|_{W,q}+2\sq t e^{Ct}\|S\|_{W,q}\sup_{0\leq s\leq t}\| P_{s}S\|_{W,q}.
\end{align*}
Hence
\[\lim_{t\ra 0^{+}}\|Q_{t}S-S\|_{W,q}=0.\]

According to \eqref{Qt-Pt-int}, we have for any $f\in L^{q}(\mu_{\infty})$ that 
\beg{align*}
\mu_{\infty}(Q_{t}f)&=\mu_{\infty}(P_{t}f)+\int_{0}^{t}\mu_{\infty}\left(P_{t-s}SQ_{s}f\right)\d s\\
&=\mu_{\infty}(f)+\int_{0}^{t}\mu_{\infty}\left(SQ_{s}f\right)\d s=\mu_{\infty}(f),
\end{align*}
where we have used that  for any $s>0$, $Q_{s}f\in W^{1,q}_{\mu_{\infty}}$ and $\mu_{\infty}(SQ_{s}f)=0$.

Using \eqref{intQSP} and $S\1=0$, we have that
\[Q_{t}\1=P_{t}\1+\int_0^t Q_{t-s}SP_{s}\1\d s=\1+\int_0^t Q_{t-s}S\1\d s=\1.\]

\end{proof}

\beg{proof}[Proof of Corollary \ref{cor-L+A}]
According to the proof of \cite[Lemma 4.5]{ZSQ25-loc}, we can derive from (A1) and (A2) that $P^{\mu_{\infty}}_{t}$ satisfies the assumption (1) in Lemma \ref{lem-gen-Q}. According to the proof of \cite[Lemma 4.8]{ZSQ25-loc} and (A0)-(A2),  $C^{2}_{b}\subset \sD(L_{\mu_{\infty}})$ and, for every $t\geq 0$, $P^{\mu_{\infty}}_{t}f\in C^{2}$. 
Moreover, according to \cite[Corollary 3.2]{ZSQ25-loc}, $(t,x)\mapsto \nn^{2}P^{\mu_{\infty}}_{t}f(x)$ is continuous for any $f\in C^{2}_{b}$ and 
\[|\nn^{2}P^{\mu_{\infty}}_{t}f(x)|\leq Ce^{Ct}(1+|x|)^{\be_{1}}(\|\nn f\|_{\infty}+\|\nn^{2}f\|_{\infty}).\] 

By \eqref{DF-DF}, we have
\beg{align}\label{bound-A}
\|\bar Af\|_{W^{1,p^{*}}_{\mu_{\infty}}}&\leq \left(\int_{\R^{d}}\|D^{F}_{\mu_{\infty}}b(x,\cdot)\|_{W^{1,p^{*}}_{\mu_{\infty}}}^{p}\mu_{\infty}(\d x)\right)^{\ff 1 {p}}\|\nn f\|_{L^{p^{*}}(\mu_{\infty})}\nonumber\\
&\leq \|F\|_{L^{p}(\mu_{\infty})}\|\nn f\|_{L^{p^{*}}(\mu_{\infty})},~f\in C^{1}_{b}.
\end{align}
Thus $\bar A$ is bounded  on $W^{1,p^{*}}_{\mu_{\infty}}$ with $\|\bar A\|_{W^{1,p^{*}}_{\mu_{\infty}}}\leq \|F\|_{L^{p}(\mu_{\infty})}$. Consequently, $\bar A$ is bounded from $W^{1,p^{*}}_{\mu_{\infty}}$ to $L^{p^{*}}(\mu_{\infty})$.  Moreover, \eqref{DF-DF} implies that $\bar A$ is a compact operator from $W^{1,p^{*}}_{\mu_{\infty}}$ to $L^{p^{*}}(\mu_{\infty})$, and $t\mapsto P^{\mu_{\infty}}_t\bar A$ is continuous w.r.t. the operator norm $\|\cdot\|_{W,p^{*}}$. Indeed, for $f_{n}\in W^{1,p^{*}}_{\mu_{\infty}}$ with $\sup_{n\geq 1}\|f_{n}\|_{W^{1,p^{*}}_{\mu_{\infty}}}<+\infty$, there is a subsequence $\{f_{n_{k}}\}_{k\geq 1}$ and $f\in W^{1,p^{*}}_{\mu_{\infty}}$ such that $\nn f_{n_{k}}$ converges weakly to $\nn f$ in $L^{p^{*}}(\mu_{\infty})$. Since  $D^{F}_{\mu_{\infty}}b(\cdot,y)\in L^{p}(\mu_{\infty})$ for every $y\in\R^{d}$, we have
\[\lim_{k\ra +\infty}(\bar A(f_{n_{k}}-f))(y)=0.\]
We prove that $\{\bar A(f_{n_{k}}-f)\}_{k\geq 1}$ is  uniformly integrable in $L^{p^{*}}(\mu_{\infty})$, then $\bar Af_{n_{k}}\ra \bar Af$ strongly in $L^{p^{*}}(\mu_{\infty})$.  Let $h_{k}=\bar A(f_{n_{k}}-f)$. Then 
\beg{align*}
\|\1_{[|h_{k}|\geq n]} h_{k}\|_{L^{p^{*}}(\mu_{\infty})}\leq \left(\int_{\R^{d}}\|D^{F}_{\mu_{\infty}}b(x,\cdot)\1_{[|h_{k}|\geq n]}(\cdot)\|_{L^{p^{*}}(\mu_{\infty})}^{p}\mu_{\infty}(\d x)\right)^{\ff 1 p}\|\nn f_{n_{k}}-\nn f\|_{L^{p^{*}}(\mu_{\infty})}.
\end{align*}
Since 
\[\sup_{k\geq 1}\mu_{\infty}([|h_{k}|\geq n])\leq n^{-p^{*}}\sup_{k\geq 1}\mu_{\infty}(|h_{k}|^{p^{*}})\leq n^{-p^{*}}\|\bar A\|_{W, p^{*}}^{p^{*}}\sup_{k\geq 1}\|f_{n_{k}}-f\|_{W^{1,p^{*}}_{\mu_{\infty}}}^{p^{*}},\]
we have $\displaystyle\lim_{n\to+\infty}\sup_{k\geq 1}\mu_{\infty}([|h_{k}|\geq n])=0$, and 
\[\lim_{n\to +\infty}\sup_{k\geq 1}\|D^{F}_{\mu_{\infty}}b(x,\cdot)\1_{[|h_{k}|\geq n]}(\cdot)\|_{L^{p^{*}}(\mu_{\infty})}=0,~x\in\R^{d}.\]
Combining this with \(\sup_{k\geq 1}\|D^{F}_{\mu_{\infty}}b(x,\cdot)\1_{[|h_{k}|\geq n]}(\cdot)\|_{L^{p^{*}}(\mu_{\infty})}\leq F(x)\) by \eqref{DF-DF}, we derive by the dominated convergence theorem that 
\beg{align*}
&\lim_{n\to +\infty}\sup_{k\geq 1}\int_{\R^{d}}\|D^{F}_{\mu_{\infty}}b(x,\cdot)\1_{[|h_{k}|\geq n]}(\cdot)\|_{L^{p^{*}}(\mu_{\infty})}^{p}\mu_{\infty}(\d x)\\
&\leq \lim_{n\to +\infty}\int_{\R^{d}}\sup_{k\geq 1}\|D^{F}_{\mu_{\infty}}b(x,\cdot)\1_{[|h_{k}|\geq n]}(\cdot)\|_{L^{p^{*}}(\mu_{\infty})}^{p}\mu_{\infty}(\d x)\\
&=\int_{\R^{d}}\lim_{n\to +\infty}\sup_{k\geq 1}\|D^{F}_{\mu_{\infty}}b(x,\cdot)\1_{[|h_{k}|\geq n]}(\cdot)\|_{L^{p^{*}}(\mu_{\infty})}^{p}\mu_{\infty}(\d x)=0.
\end{align*}
Thus $\{\bar A(f_{n_{k}}-f)\}_{k\geq 1}$ is uniformly integrable in $L^{p^{*}}(\mu_{\infty})$. \\
Hence, we see that $P^{\mu_{\infty}}_{t}$ and $\bar A$ satisfy all  assumptions in Lemma \ref{lem-gen-Q} with $q=p^{*}$.

By \eqref{DF-DF} again, we obtain 
\beg{align*}
|D^{F}_{\mu_{\infty}}b(x,z_{1})-D^{F}_{\mu_{\infty}}b(x,z_{2})|\leq F(x)\ph_{0}(|z_{1}-z_{2}|)((1+|z_{1}|^{2})^{\ff p 2}+(1+|z_{2}|^{2})^{\ff p 2}).
\end{align*}
Hence
\beg{equation}\label{Af-Af}
\beg{split}
\left|\bar Af(z_1)-\bar Af(z_2)\right|&\leq \int_{\R^d} \left| D^F_{\mu_\infty}b(x,z_1)- D^F_{\mu_\infty}b(x,z_2)\right|\cdot|\nn f(x)|\mu_\infty(\d x)\\
&\leq \mu_\infty\left(F|\nn f|\right)\ph_0(|z_1-z_2|)((1+|z_{1}|^{2})^{\ff p 2}+(1+|z_{2}|^{2})^{\ff p 2})\\
&\leq \|F\|_{L^p(\mu_\infty)}\|\nn f\|_{L^{p^{*}}(\mu_\infty)}\ph_0(|z_1-z_2|)((1+|z_{1}|^{2})^{\ff p 2}+(1+|z_{2}|^{2})^{\ff p 2}).
\end{split}
\end{equation}
Then we can prove as in \cite[Lemma 4.7]{ZSQ25-loc} that $P^{\mu_{\infty}}_{t}\bar Af$ satisfies \eqref{nnPS-p}, \eqref{nn2PS-p} with 
\beg{align*}
V_1(z)=V_2(z)=(1+|z|^{2})^{\ff p 2},\qquad\, \th(t)=t^{-1}\ph_{0}\left(t^{\ff 1 2}\right),
\end{align*}
and $\th$ satisfies \eqref{int-ths} due to $\ph_{0}\in \sG$. 

\end{proof}

\beg{proof}[Proof of Lemma \ref{lem-reg-PQ}]
Let $f\in L^{q}(\mu_{\infty})$ with $\mu_{\infty}(f)=0$. It follows from \eqref{exp-Qbarf} and \eqref{Q-W1p} that for $t\geq 1$
\beg{align*}
\|\nn Q_{t}f\|_{L^{q}(\mu_{\infty})}&=\|\nn Q_{1} (Q_{t-1}f)\|_{L^{q}(\mu_{\infty})}\leq C_{1}e^{C_{1}}\|Q_{t-1}f\|_{L^{q}(\mu_{\infty})}\\
&\leq C_{1}e^{C_{1}}Ce^{-\la_{Q}t}\|f\|_{L^{q}(\mu_{\infty})}.
\end{align*}
This, together with the $L^{q}$-Poincar\'e inequality and the semigroup property and \eqref{exp-Qbarf}, implies that there exists $C>0$ such that 
\beg{align}\label{nnQ-sqt}
\|\nn Q_{t}f\|_{L^{q}(\mu_{\infty})}&\leq \ff {C} {\sq{t\we 1}}e^{-\la_{Q}t}\|\nn f\|_{L^{q}(\mu_{\infty})},\\
\|Q_{t}f\|_{W^{1,q}_{\mu_{\infty}}}&\leq \ff C {\sq{t\we 1}}e^{-\la_{Q}t}\|\nn f\|_{L^{q}(\mu_{\infty})},~t>0.\label{W1Q-sqt}
\end{align}
Then, it follows from \eqref{intQSP}, \eqref{exp-grad} and the fact $\mu_{\infty}(\bar A P^{\mu_{\infty}}_{s}f)=0$  that for $t\leq 1$
\beg{align*}
\|\nn Q_{t}f\|_{L^{q}(\mu_{\infty})}&\leq \|\nn P^{\mu_{\infty}}_{t}f\|_{L^{q}(\mu_{\infty})}+\int_{0}^{t}\|\nn Q_{t-s}\bar A P^{\mu_{\infty}}_{s}f\|_{L^{q}(\mu_{\infty})}\d s\\
&\leq C\|\nn f\|_{L^{q}(\mu_{\infty})}+\int_{0}^{t}\ff {Ce^{-\la_{Q}(t-s)}} {\sq{(t-s)\we 1}}\|\bar A P^{\mu_{\infty}}_{s}f\|_{L^{q}(\mu_{\infty})}\d s\\
&\leq C\|\nn f\|_{L^{q}(\mu_{\infty})}+\int_{0}^{t}\ff {Ce^{-\la_{Q}(t-s)}} {\sq{t-s }}\|\bar A\|_{W,q}\| P^{\mu_{\infty}}_{s}f\|_{W^{1,q}_{\mu_{\infty}}}\d s\\
&\leq C\|\nn f\|_{L^{q}(\mu_{\infty})}+C\|\bar A\|_{W,q}\int_{0}^{t}\ff {e^{-\la_{Q}(t-s)}} {\sq{t-s}}\|\nn f\|_{L^{q}(\mu_{\infty})}\d s\\
&\leq C\|\nn f\|_{L^{q}(\mu_{\infty})}+2C\|\bar A\|_{W,q}\|\nn f\|_{L^{q}(\mu_{\infty})}.
\end{align*}
Thus, there exists $C>0$ such that 
\[\|\nn Q_{t}f\|_{L^{q}(\mu_{\infty})}\leq C\|\nn f\|_{L^{q}(\mu_{\infty})},~t\in [0,1].\]
Combining this with \eqref{nnQ-sqt}, \eqref{W1Q-sqt} and the semigroup property, we have \eqref{equ-nnQ-f}.

We can derive from \eqref{nn2P-fW} and \eqref{Lp-Poin} that
\beg{align*}
\|\nn^{2}P^{\mu_{\infty}}_{t}f\|_{L^{q}(\mu_{\infty})}&=\|\nn^{2}P^{\mu_{\infty}}_{t}(f-\mu_{\infty}(f))\|_{L^{q}(\mu_{\infty})}\leq \ff C {\sq t}(C_{q}+1)\|\nn f\|_{L^{q}(\mu_{\infty})},~0<t\leq 1.
\end{align*}
For $Q_{t}f$ with $f\in W^{1,q}_{\mu_{\infty}}$, we see that for $0<s_{1}<s_{2}<t\leq 1$ there is a constant $C>0$ such that
\beg{align*}
&\|\nn^{2}P^{\mu_{\infty}}_{t-s_{1}}\bar A Q_{s_{1}}f-\nn^{2}P^{\mu_{\infty}}_{t-s_{2}}\bar A Q_{s_{2}}f\|_{L^{q}(\mu_{\infty})}\\
&\leq \|\nn^{2}(P^{\mu_{\infty}}_{t-s_{1}}-P^{\mu_{\infty}}_{t-s_{2}})\bar A Q_{s_{1}}f\|_{L^{q}(\mu_{\infty})}+\|\nn^{2}P^{\mu_{\infty}}_{t-s_{2}}\bar A (Q_{s_{1}}-Q_{s_{2}})f\|_{L^{q}(\mu_{\infty})}\\
&\leq C\left(\ff {\|\nn (P^{\mu_{\infty}}_{s_{2}-s_{1}}-I)\bar A Q_{s_{1}}f\|_{L^{q}(\mu_{\infty})}} {\sq{ t-s_{1} }}+\ff {\|\nn\bar A (Q_{s_{1}}-Q_{s_{2}})f\|_{L^{q}(\mu_{\infty})}} {\sq{t-s_{2}}}\right)\\
&\leq C\left(\ff {\|\nn (P^{\mu_{\infty}}_{s_{2}-s_{1}}-I)\bar A Q_{s_{1}}f\|_{L^{q}(\mu_{\infty})}} {\sq{ t-s_{1} }}+\ff {\|\bar A\|_{W^{1,q}_{\mu_{\infty}}}\| (Q_{s_{1}}-Q_{s_{2}})f\|_{W^{1,q}_{\mu_{\infty}}}} {\sq{ t-s_{2} }}\right).
\end{align*}
This implies that $s\mapsto P^{\mu_{\infty}}_{t-s}\bar A Q_{s}$ is right continuous in $W^{2,q}_{\mu_{\infty}}$ on $(0,t)$. The left continuity can be proved similarly. Thus $s\mapsto \nn^{2}P^{\mu_{\infty}}_{t-s}\bar A Q_{s}$ is strongly measurable in $W^{2,q}_{\mu_{\infty}}$ on $(0,t)$. Moreover, for $t\leq 1$, we have
\beg{align*}
\int_{0}^{t}\|\nn^{2}P^{\mu_{\infty}}_{t-s}\bar A Q_{s}f\|_{L^{q}(\mu_{\infty})}\d s&\leq  C\int_{0}^{t}\ff {\|\nn \bar A Q_{s}f\|_{L^{q}(\mu_{\infty})}} {\sq{t-s }}\d s\\
&\leq C\int_{0}^{t}\ff {\|\bar A \|_{W^{1,q}_{\mu_{\infty}}}} {\sq{t-s}}\| Q_{s}f\|_{W^{1,q}_{\mu_{\infty}}}\d s\\
&\leq C\int_{0}^{t}\ff {e^{-\la_{Q}s}\|\bar A \|_{W^{1,q}_{\mu_{\infty}}}} {\sq{ t-s }}\|\nn f\|_{L^{q}(\mu_{\infty})}\d s\\
&\leq 2C\|\bar A \|_{W^{1,q}_{\mu_{\infty}}}\|\nn f\|_{L^{q}(\mu_{\infty})},
\end{align*}
where we have used \eqref{equ-nnQ-f} in the penultimate inequality. 
This implies that $s\mapsto \nn^{2}P^{\mu_{\infty}}_{t-s}\bar A Q_{s}$ is Bochner integrable. Hence,   $Q_{t}f\in W^{2,q}_{\mu_{\infty}}$ by \eqref{Qt-Pt-int} and 
\beg{align*}
\|\nn^{2}Q_{t}f\|_{L^{q}(\mu_{\infty})}&\leq \|\nn^{2}P^{\mu_{\infty}}_{t}f\|_{L^{q}(\mu_{\infty})}+\int_{0}^{t}\|\nn^{2}P^{\mu_{\infty}}_{t-s}\bar A Q_{s}f\|_{L^{q}(\mu_{\infty})}\d s\\
&\leq \ff C {\sq{t}} \|\nn f\|_{L^{q}(\mu_{\infty})},~t\in (0,1]. 
\end{align*}
This, together with \eqref{equ-nnQ-f} and the semigroup property, implies \eqref{nn2Q-nnf}.

\end{proof}

\section{Proofs of main results}

The first assertion of Theorem \ref{thm0} has been proved in Corollary \ref{cor-L+A}.  We focus on proving the second and third assertions of Theorem \ref{thm0} in this section.

By \eqref{Inequ-nnb1} and $\si\in C_{b}^{2}$, we see that $P_{t}^{\mu_{\infty}}$ satisfies \eqref{nnPxy}. Thus, \eqref{exp-grad} holds. By \eqref{bound-A},  $\bar A$ is bounded on $W^{1,p^{*}}_{\mu_{\infty}}$. It follows from \cite[Lemma 3.3]{ZSQ25-loc} that $P^{\mu_{\infty}}_{t}f\in C^{2}$ for all $f\in\sB_{b}$, and \cite[(3.29)]{ZSQ25-loc} implies that for every $q>1$ there exists $C>0$ such that
\[|\nn^{2} P^{\mu_{\infty}}_{t}f|\leq \ff C {\sq t} \left(P^{\mu_{\infty}}_{\ff t 2}|\nn P^{\mu_{\infty}}_{\ff t 2}f|^{q}+P^{\mu_{\infty}}_{\ff t 2}|P^{\mu_{\infty}}_{\ff t 2}f|^{q}\right)^{\ff 1 q},~f\in C^{1}_{b},~0<t\leq 1.\]
This implies that there exist positive constants $C,\tld C$ such that
\beg{align}\label{ad-nn2P-W12}
\|\nn^{2} P^{\mu_{\infty}}_{t}f\|_{L^{p^{*}}(\mu_{\infty})}&\leq \ff C {\sq t}\left(\|\nn P^{\mu_{\infty}}_{\ff t 2}f\|_{L^{p^{*}}(\mu_{\infty})}+\|f\|_{L^{p^{*}}(\mu_{\infty})}\right)\nonumber\\
&\leq \ff {\tld C} {\sq t}\|f\|_{W^{1,p^{*}}_{\mu_{\infty}}},~f\in C^{1}_{b},~0<t\leq 1.
\end{align}
Taking into account \eqref{Q-exp-dec} and Lemma \ref{lem-Lp-L2}, we see that all assumptions in Lemma \ref{lem-reg-PQ} hold for $q=p^{*}$.
\beg{lem}\label{lem-Lp-L2}
Assume {\bf (A0)} holds with $\mu_{\infty}$ satisfying {\bf ($L^{p^{*}\we 2}$-Poinc.)}, $b(\cdot,\mu_{\infty})\in C^{1}$, and $\si\in C^{1}_{b}$ satisfying \eqref{non-deg}. Then {\bf ($L^{q}$-Poinc.)} holds for all $q\geq 2$. Consequently, {\bf ($L^{p^{*}}$-Poinc.)} holds.
\end{lem}
\beg{proof}
It follows from \cite[Theorem 1.5 and (2.3)]{CGR} that {\bf ($L^{q}$-Poinc.)} holds for all $q\geq 2$. Thus, we only need to prove that {\bf ($L^{p^{*}\we 2}$-Poinc.)} implies {\bf ($L^{2}$-Poinc.)}. Assume $p^{*}\in (1,2)$. It follows from {\bf ($L^{p^{*}\we 2}$-Poinc.)},  $p^{*}\in (1,2)$ and H\"older's inequality that 
\beg{align*}
\mu_{\infty}(f^{2})&=\mu_{\infty}((|f|^{\ff 2 {p^{*}}})^{p^{*}})\leq 2^{p^{*}-1}\mu_{\infty}\left(\left| |f|^{\ff 2 {p^{*}}}-\mu_{\infty}(|f|^{\ff 2 {p^{*}}})\right|^{p^{*}}\right)+2^{p^{*}-1}\mu_{\infty}(|f|^{\ff 2 {p^{*}}})^{p^{*}}\\
&\leq 2^{p^{*}-1}K(p^{*})\mu_{\infty}\left(\left|\nn (|f|^{\ff 2 {p^{*}}})\right|^{p^{*}}\right)+2^{p^{*}-1}\mu_{\infty}(|f|^{\ff 2 {p^{*}}})^{p^{*}}\\
&= \ff {2^{2p^{*}-1}K(p^{*})} {(p^{*})^{p^{*}}}\mu_{\infty}(|f|^{2-p^{*}}|\nn f|^{p^{*}})+2^{p^{*}-1}\mu_{\infty}(|f|^{\ff {2(p^{*}-1)} {p^{*}}+\ff {4-2p^{*}} {p^{*}}})^{p^{*}}\\
&\leq \ff {2^{2p^{*}-1}K(p^{*})} {(p^{*})^{p^{*}}}\mu_{\infty}(|f|^{2})^{\ff {2-p^{*}} 2}\mu_{\infty}(|\nn f|^{2})^{\ff {p^{*}} 2}+2^{p^{*}-1}\mu_{\infty}(|f|)^{2(p^{*}-1)}\mu_{\infty}(|f|^{2})^{2-p^{*}}\\
&\leq C_{1,p^{*}}\mu_{\infty}(|f|^{2})+\ff 1 2\mu_{\infty}(f^{2})+C_{2,p^{*}}\mu_{\infty}(|f|)^{2},~f\in C^{1}_{0},\mu_{\infty}(f)=0,
\end{align*}
where $C_{1,p^{*}}$ is a positive constant depending only on $p^{*},K(p^{*})$ and $C_{2,p^{*}}$ is a positive constant depending only on $p^{*}$. Thus, there exist positive constants $C_{1},C_{2}$ such that the defective Poincar\'e inequality holds:
\[\mu_{\infty}(f^{2})\leq C_{1}\mu_{\infty}(|\nn f|^{2})+C_{2}\mu_{\infty}(|f|)^{2},~f\in C^{1}_{0}.\]
According to  {\bf (A0)}, $\si\in C^{1}_{b}$ satisfying \eqref{non-deg} and the fact that $b(\cdot,\mu_{\infty})\in C^{1}$,  the coefficients of $L_{\mu_\infty}$ are locally Lipschitz, $\si$ is invertible and $\mu_\infty$ satisfies 
\[\mu_\infty(L_{\mu_\infty}f)=0,~f\in C_0^2.\]
Then, it follows from \cite[Theorem 1.2.2]{BKR} that $\mu_\infty(\d x)\ll \d x$ and the density $\ff {\d \mu_\infty} {\d x}$ is continuous.  Thus $\ff {\d\mu_\infty} {\d x}$ is locally bounded.  Then, $C_{0}^{1}$ is dense in $W^{1,q}_{\mu_{\infty}}$ for any $q>1$. Thus $\sE(f,f):=\mu_{\infty}(|\nn f|^{2})$ with $\sD(\sE)=W^{1,2}_{\mu_{\infty}}$ is a conservative Dirichlet form.  It follows from $b(\cdot,\mu_{\infty})\in C^{1}$,  $\si\in C^{1}_{b}$ with \eqref{non-deg} and \cite[Theorem 1.9.1]{BKR} that $\ff {\d\mu_\infty} {\d x}>0$. Then $\sE$ is irreducible.  Since $(\sE,\sD(\sE))$ is a conservative, irreducible and symmetric Dirichlet form, it follows from \cite[Corollary 1.2]{Wang14} that {\bf ($L^{2}$-Poinc.)} holds. 

\end{proof}

We have the following lemma for $\mu_{t}$ and $Q_{t}$,  
\beg{lem}\label{Dhr0}
Assume {\bf (A0)}-{\bf (A3)} and \eqref{DF-DF} hold. For any $f\in C^2_b$ and $\mu_0\in\sP_{p}$, there is 
\beg{equation}\label{DuHam}
\beg{aligned}
&(\mu_t-\mu_\infty)(f)=(\mu_0-\mu_\infty)(Q_tf)+ \int_0^t (\mu_s-\mu_\infty)((b(\cdot,\mu_s)-b(\cdot,\mu_\infty))\cdot\nn Q_{t-s}f(\cdot))\d s\\
&+\int_0^t \int_{\R^d} (\mu_s-\mu_\infty)\left( D^F_{\mu_s,\mu_\infty}b(x,\cdot)-D^F_{\mu_\infty}b(x,\cdot)\right)\cdot\nn Q_{t-s}f(x) \mu_\infty(\d x)\d s, 
\end{aligned}
\end{equation}
where 
\[D^F_{\mu_s,\mu_\infty}b(x,\cdot)= \int_{0}^{1}D^{F}_{r \mu_{s}+(1-r)\mu_{\infty}}b(x,\cdot)\d r.\]
\end{lem}

\beg{proof}
Since $\mu_t(f)=\mu_0(P^{\mu}_tf)$, we have that
\beg{align*}
\mu_t(f)-\mu_0(Q_tf)=\mu_0(P^{\mu}_tf)-\mu_0(Q_tf).
\end{align*}
It follows from Corollary \ref{cor-L+A} and $f\in C_b^2$ that $Q_\cdot f(\cdot)\in C^{1,2}([0,+\infty)\times\R^d)$. The It\^o formula then yields  
\beg{align*}
\d Q_{t-s}f(X_s^\mu(x))&=-(L_{\mu_\infty}+\bar A)Q_{t-s}f(X_s^\mu(x))\d s+ L_{\mu_s}Q_{t-s}f(X_s^\mu(x))\d s\\
&\quad\,+\<\nn Q_{t-s}f(X_s^\mu(x)),\si(X_s^{\mu}(x))\d B_s\>\\
&= (b(X_s^\mu(x),\mu_s)-b(X_s^\mu(x),\mu_\infty))\cdot\nn Q_{t-s}f(X_s^\mu(x))\d s-\bar AQ_{t-s}f(X_s^\mu(x))\d s\\
&\quad\,+\<\nn Q_{t-s}f(X_s^\mu(x)),\si(X_s^{\mu}(x))\d B_s\>.
\end{align*}
Using (A2), \eqref{|b-b|}, \eqref{nnPxy}, \eqref{Qt-Pt-int}, \eqref{Q-W1p}, Corollary \ref{cor-L+A}, \eqref{DF-DF} and $f\in C^2_b$, we have that 
\beg{align*}
|(b(x,\mu_s)-b(x,\mu_\infty))\cdot\nn Q_{t-s}f(x)|&\leq Ce^{Ct} (1+|x|)^{p}(\|f\|_{\infty}+\|\nn f\|_\infty)\WW_{p}(\mu_{s},\mu_{\infty}),\\
|\si(x)^*\nn Q_{t-s}f(x)|&\leq  Ce^{Ct} (1+|x|)^{p}(\|f\|_{\infty}+\|\nn f\|_\infty),\\
|\bar AQ_{t-s}f(x)|&\leq \mu_\infty(F|\nn Q_{t-s}f|)(1+|x|^{p})\\
&\leq Ce^{Ct} \|F\|_{L^{p}(\mu_{\infty})}\ff {1+|x|^{p}} {\sq{(t-s)\we 1}}\|f\|_{L^{p^{*}}(\mu_\infty)}.
\end{align*}
Combining these with $\mu_\cdot\in C([0,T],\sP_{p})$ and the Fubini theorem, we have that
\begin{equation*}
\begin{split}
\mu_t(f)-\mu_0(Q_tf)&=\mu_0(P_t^{\mu} f)-\mu_0(Q_tf)\\
&=\int_{\R^d}\E \left(Q_{t-s}f(X_s^{\mu}(x))|_{s=t}- Q_{t-s}f(X_s^{\mu}(x))|_{s=0}\right)\mu_0(\d x)\\
&= \int_0^t \int_{\R^d}(b(x,\mu_s)-b(x,\mu_\infty))\cdot\nn Q_{t-s}f(x)\mu_s(\d x)\d s\\
&\quad\,-\int_0^t\int_{\R^d}(\bar AQ_{t-s}f)(x)\mu_s(\d x)\d s.
\end{split}
\end{equation*}
Combining this with the fact that $\mu_{\infty}$ is invariant for $Q_{t}$, we therefore have \eqref{DuHam} as in \cite[Lemma 5.1]{ZSQ25-loc}. 

\end{proof}

Next, we  estimate $\|\mu_{t}-\mu_{\infty}\|_{W^{-1,p }_{\mu_{\infty},0}}$ by \eqref{DuHam} and Lemma \ref{lem-reg-PQ}. 
\beg{lem}
Under the assumption of Theorem \ref{thm0} (2), there exists $C>0$ such that
\beg{align}
&\|\mu_{t}-\mu_{\infty}\|_{W^{-1,p}_{\mu_{\infty},0}}\leq C\Big\{\|\mu_{0}-\mu_{\infty}\|_{W^{-1,p}_{\mu_{\infty},0}}e^{- \la_{Q} t}\nonumber\\
&\quad\, +\int_{0}^{t}  \ff {\|\mu_{s}-\mu_{\infty}\|_{W^{-1,p}_{\mu_{\infty},0}}\WW_{p}(\mu_{s},\mu_{\infty})} {\sq{(t-s)\we 1}} e^{-\la_{Q}(t-s)}\d s\Big\},~t\geq 0.\label{mu-mu-1p}
\end{align}
\end{lem}
\beg{proof}
For the first term, due to \eqref{equ-nnQ-f}, we have that
\beg{align*}
|(\mu_0-\mu_\infty)(Q_tf)|&\leq \|\mu_{0}-\mu_{\infty}\|_{W^{-1,p}_{\mu_{\infty},0}}\|\nn Q_{t}f\|_{L^{p^{*}}(\mu_{\infty})}\\
&\leq Ce^{-\la_{Q}t}\|\mu_{0}-\mu_{\infty}\|_{W^{-1,p}_{\mu_{\infty},0}}\|\nn f\|_{L^{p^{*}}(\mu_{\infty})}.
\end{align*}
For the second term, we have 
\beg{align*}
\nn \left((b(\cdot,\mu_s)-b(\cdot,\mu_\infty))\cdot\nn Q_{t-s}f(\cdot)\right)&=\sum_{i=1}^{d}\left((\nn_{e_{i}} b(\cdot,\mu_s)-\nn_{e_{i}}  b(\cdot,\mu_\infty))\cdot\nn Q_{t-s}f(\cdot)\right)e_{i}\\
&\quad\, + \sum_{i=1}^{d}\left((b(\cdot,\mu_s)-b(\cdot,\mu_\infty))\cdot \nn_{e_{i}}  \nn Q_{t-s}f(\cdot)\right)e_{i},
\end{align*}
where $\{e_{i}\}_{i=1}^{d}$ is an ONB on $\R^{d}$. Then, by \eqref{nnb-b} and \eqref{equ-nnQ-f}, we have 
\beg{align*}
&\left\|\sum_{i=1}^{d}\left((\nn_{e_{i}} b(\cdot,\mu_s)-\nn_{e_{i}}  b(\cdot,\mu_\infty))\cdot\nn Q_{t-s}f(\cdot)\right)e_{i}\right\|_{L^{p^{*}}(\mu_{\infty})}\\
&\quad\, \leq K_{3}\WW_{p}(\mu_{s},\mu_{\infty})\|\nn Q_{t-s}f\|_{L^{p^{*}}(\mu_{\infty})}\\
&\quad\, \leq  CK_{3}e^{-\la_{Q}(t-s)} \WW_{p}(\mu_{s},\mu_{\infty}) \|\nn f\|_{L^{p^{*}}(\mu_{\infty})}.
\end{align*}

It follows from \eqref{nn2Q-nnf} and \eqref{|b-b|} that  
\beg{align*}
&\left\|\sum_{i=1}^{d}\left((b(\cdot,\mu_s)-b(\cdot,\mu_\infty))\cdot \nn_{e_{i}}  \nn Q_{t-s}f(\cdot)\right)e_{i}\right\|_{L^{p^{*}}(\mu_{\infty})}\\
&\quad\, \leq K_{2}\WW_{p}(\mu_{s},\mu_{\infty})\|\nn^{2} Q_{t-s}f\|_{L^{p^{*}}(\mu_{\infty})}\\
&\quad\, \leq \ff {Ce^{-\la_{Q}(t-s)}} {\sq{(t-s)\we 1}}\WW_{p}(\mu_{s},\mu_{\infty})\|\nn f\|_{L^{p^{*}}(\mu_{\infty})}.
\end{align*}
Hence, 
\beg{align*}
&\int_0^t (\mu_s-\mu_\infty)((b(\cdot,\mu_s)-b(\cdot,\mu_\infty))\cdot\nn Q_{t-s}f(\cdot))\d s\\
&\quad\,\leq C\|\nn f\|_{L^{p^{*}}(\mu_{\infty})}\int_{0}^{t}\ff { e^{-\la_{Q}(t-s)}} {\sq{(t-s)\we 1}}\|\mu_{s}-\mu_{\infty}\|_{W^{-1,p}_{\mu_{\infty},0}}\WW_{p}(\mu_{s},\mu_{\infty}) \d s.
\end{align*}
For the third term, \eqref{DFb-pph} yields
\beg{align*}
&\|\nn (D^F_{\mu_s,\mu_\infty}b(x,\cdot)-D^F_{\mu_\infty}b(x,\cdot))\|_{L^{p^{*}}(\mu_{\infty})}\\
&\quad\, \leq  \int_0^1 \|\nn (D^F_{r\mu_s+(1-r)\mu_\infty}b(x,\cdot)-D^F_{\mu_\infty}b(x,\cdot))\|_{L^{p^{*}}(\mu_{\infty})}\d r\\
&\quad\, \leq F(x)\int_0^1 \WW_{p}(r\mu_s+(1-r)\mu_\infty,\mu_{\infty})\d r\\
&\quad\,  \leq\ff 1 2 F(x)\WW_{p}(\mu_{s},\mu_{\infty}),
\end{align*}
This, together with $F\in L^{p }(\mu_{\infty})$, yields 
\beg{align*} 
&\int_{\R^{d}}\left|(\mu_s-\mu_\infty)\left( D^F_{\mu_s,\mu_\infty}b(x,\cdot)-D^F_{\mu_\infty}b(x,\cdot)\right)\cdot\nn Q_{t-s}f(x)\right|\mu_{\infty}(\d x)\\
&\quad\, \leq C\|\mu_s-\mu_\infty\|_{W^{-1,p}_{\mu_{\infty},0}}\WW_{p}(\mu_{s},\mu_{\infty}) \int_{\R^{d}}|\nn Q_{t-s}f|(x)F(x)\mu_{\infty}(\d x)\\
&\quad\, \leq  C\|\mu_s-\mu_\infty\|_{W^{-1,p}_{\mu_{\infty},0}}\WW_{p}(\mu_{s},\mu_{\infty}) \|\nn Q_{t-s}f\|_{L^{p^{*}}(\mu_{\infty})}\\
&\quad\, \leq  C\|\mu_s-\mu_\infty\|_{W^{-1,p}_{\mu_{\infty},0}}\WW_{p}(\mu_{s},\mu_{\infty}) e^{-\la_{Q}(t-s)} \|\nn f\|_{L^{p^{*}}(\mu_{\infty})}.
\end{align*}
Substituting these into \eqref{DuHam}, we see that \eqref{mu-mu-1p} holds.

\end{proof}

Let $T_{t}$ be the associated semigroup of $(\sE,\sD(\sE))$ and $(L,\sD(L))$ be the generator in $L^{2}(\mu_{\infty})$. Since $\mu_{\infty}$ is an invariant probability measure for $T_{t}$, $T_{t}$ determines a $C_{0}$-semigroup on $L^{p}_{0}(\mu_{\infty})$. Denote by $L_{L^{p}_{0}}$ the generator of $T_{t}$ on $L^{p}_{0}(\mu_{\infty})$.   We have the following lemma on the representation of $\|\cdot\|_{W^{-1,p}_{\mu_{\infty},0}}$. 
\beg{lem}\label{lem-eqnorm}
Assume {\bf (A0)} holds with $\mu_{\infty}$ satisfying {\bf ($L^{p^{*}\we 2}$-Poinc.)}, $b(\cdot,\mu_{\infty})\in C^{1}$ satisfying  \eqref{Inequ-nnb1} and $|\nn b(\cdot,\mu_{\infty})|$ grows polynomially, and $\si\in C^{1}_{b}$ satisfying \eqref{non-deg}.  Then there exists $C(p)>0$ such that
\beg{equation}\label{W-W-1p}
\WW_{p}(\mu,\mu_{\infty})\leq C(p)\|\mu-\mu_{\infty}\|_{W^{-1,p}_{\mu_{\infty},0}},~\mu\in\sP_{p}.
\end{equation}
\end{lem}
\beg{proof}
We first prove that $(-L_{L^{p}_{0}})^{-1}$ is well-defined on $L^{p}_{0}(\mu_{\infty})$.  It follows from Lemma \ref{lem-Lp-L2} that {\bf ($L^{2}$-Poinc.)} and {\bf ($L^{p^{*}}$-Poinc.)} hold. Then, according to \cite[Theorem 1.3]{CGR}, there exist $\la_{p}>0$ and $C_{p}>0$ such that
\[\|T_{t}f\|_{L^{p}(\mu_{\infty})}\leq C_{p}e^{-\la_{p}t}\|f\|_{L^{p}(\mu_{\infty})},~t\geq 0,~f\in L^{p}_{0}(\mu_{\infty}).\]
Thus, $0\notin \Si(L_{L^{p}_{0}})$. Then $(-L_{L^{p}_{0}})^{-1}g$ is well-defined for $g\in L^{p}_{0}(\mu_{\infty})$. 

For $p\in (1,2]$ and $g\in L^{2}_{0}(\mu_{\infty})$, since $\sD(L_{L^{2}_{0}})\subset \sD(L_{L^{p}_{0}})$ and $L_{L^{p}_{0}}\!\restriction_{\sD(L_{L^{2}_{0}})}=L_{L^{2}_{0}}$, we have
\[(-L_{L^{p}_{0}})^{-1}g=(-L_{L^{p}_{0}})^{-1}(-L_{L^{2}_{0}})(-L_{L^{2}_{0}})^{-1}g=(-L_{L^{2}_{0}})^{-1}g\in W^{1,2}_{\mu_{\infty},0},\]
which implies that $\|\nn (-L_{L^{p}_{0}})^{-1}g\|_{L^{p}(\mu_{\infty})}<+\infty$.  
Thus, for any $f\in C_{b,0}^{1}(\mu_{\infty})$, 
\[
\mu_{\infty}(fg)=\mu_{\infty}(f(-L)(-L)^{-1}g)=\sE(f,(-L_{L^{p}_{0}})^{-1}g)=\mu_{\infty}(\<\nn f,\nn(-L_{L^{p}_{0}})^{-1}g\>),
\]
which implies that
\[
\sup_{f\in W^{1,p^{*}}_{\mu_{\infty},0},~\|f\|_{W^{1,p^{*}}_{\mu_{\infty},0}}\leq 1}\left|\mu_{\infty}(\<\nn f,\nn(-L_{L^{p}_{0}})^{-1}g\>)\right|= \sup_{f\in W^{1,p^{*}}_{\mu_{\infty},0},~\|f\|_{W^{1,p^{*}}_{\mu_{\infty},0}}\leq 1}|\mu_{\infty}(fg)|=\|g\|_{W^{-1,p}_{\mu_{\infty},0}}.\]
Moreover,  the {\bf ($L^{p^{*}}$-Poinc.)} implies that 
\beg{align*}
\|g\|_{W^{-1,p}_{\mu_{\infty},0}}&=\sup_{f\in W^{1,p^{*}}_{\mu_{\infty},0},~\|f\|_{W^{1,p^{*}}_{\mu_{\infty},0}}\leq 1}|\mu_{\infty}(fg)|\\
&\leq \sup_{f\in W^{1,p^{*}}_{\mu_{\infty},0},~\|f\|_{W^{1,p^{*}}_{\mu_{\infty},0}}\leq 1}\|f\|_{L^{p^{*}}(\mu_{\infty})}\|g\|_{L^{p}(\mu_{\infty})} \leq K(p^{*})\|g\|_{L^{p}(\mu_{\infty})}.
\end{align*}
Then, the approximation argument yields for every $g\in L^{p}_{0}(\mu_{\infty})$ that  $g$ induces a bounded functional $\mathcal{L}_{g}$ on $W^{1,p^{*}}_{\mu_{\infty},0}$  such that 
\beg{align}\label{ad-mul-nn}
\mathcal{L}_{g}(f)&=\mu_{\infty}(\<\nn f,\nn(-L_{L^{p}_{0}})^{-1}g\>)=\mu_{\infty}(fg),~f\in W^{1,p^{*}}_{\mu_{\infty},0},\\
&\|g\|_{W^{-1,p}_{\mu_{\infty},0}}=\|\mathcal{L}_{g}\|_{\left(W^{1,p^{*}}_{\mu_{\infty},0}\right)^{*}}.\label{g=Lg}
\end{align}
Similarly, for $p>2$ and $g\in L^{p}_{0}(\mu_{\infty})$, since $ \sD(L_{L^{p}_{0}})\subset \sD(L_{L^{2}_{0}})$ and $L_{L^{2}_{0}}\!\restriction_{\sD(L_{L^{p}_{0}})}=L_{L^{p}_{0}}$, we have
\[(-L_{L^{p}_{0}})^{-1}g=(-L_{L^{2}_{0}})^{-1}(-L_{L^{2}_{0}})(-L_{L^{p}_{0}})^{-1}g=(-L_{L^{2}_{0}})^{-1}g\in W^{1,2}_{\mu_{\infty},0}.\]
Then
\[|\mu_{\infty}(\<\nn f,\nn(-L_{L^{p}_{0}})^{-1}g\>)|\leq \|f\|_{W^{1,p^{*}}_{\mu_{\infty},0}}\|g\|_{W^{-1,p}_{\mu_{\infty},0}}= \|f\|_{W^{1,p^{*}}_{\mu_{\infty},0}}\|\mathcal{L}_{g}\|_{(W^{1,p^{*}}_{\mu_{\infty},0})^{*}}.\]
Thus, the approximation argument yields that \eqref{ad-mul-nn} and \eqref{g=Lg} hold for all $f\in W^{1,p^{*}}_{\mu_{\infty},0}$ and $g\in L^{p}_{0}(\mu_{\infty})$.  
According to the definition of $W^{-1,p}_{\mu_{\infty},0}$ and \eqref{g=Lg}, $\mathcal{L}_{g}$ makes sense for every $g\in W^{-1,p}_{\mu_{\infty},0}$ , and for $\mu$ with $\mu-\mu_{\infty}\in W^{-1,p}_{\mu_{\infty},0}$, we have $(\mu-\mu_{\infty})(f)=\mathcal{L}_{\mu-\mu_{\infty}}(f)$ and
\beg{equation}\label{mu-Lmu}
\|\mu-\mu_{\infty}\|_{W^{-1,p}_{\mu_{\infty},0}}=\|\mathcal{L}_{\mu-\mu_{\infty}}\|_{\left(W^{1,p^{*}}_{\mu_{\infty},0}\right)^{*}}.
\end{equation}
Let 
\[\mathcal{T}f=(\pp_{1} f,~\cdots,\pp_{d}f),~f\in W^{1,p^{*}}_{\mu_{\infty},0},\]
where $\pp_{i}f(x_{1},\cdots,x_{d})=\ff {\pp f} {\pp x_{i}}(x_{1},\cdots,x_{d})$ for $i=1,\cdots,d$.  Then ${\rm Ran}(\cT)$ is a closed subspace of $L^{p^{*}}(\mu_{\infty};\R^{d})$ (the space of $\R^{d}$-valued functions for which the $p^{*}$-th power of the absolute value is integrable w.r.t. the measure $\mu_{\infty}$) and $\mathcal{T}$ is an isometric isomorphism between $W^{1,p^{*}}_{\mu_{\infty},0}$ and ${\rm Ran}(\cT)$. By \eqref{mu-Lmu}, $\mathcal{L}_{\mu-\mu_{\infty}}\mathcal{T}^{-1}$ defines a bounded linear functional on ${\rm Ran}(\cT)$ for every $\mu\in W^{-1,p}_{\mu_{\infty}}$. By the Hahn-Banach theorem, $\mathcal{L}_{\mu-\mu_{\infty}}\mathcal{T}^{-1}$ can be extended to a bounded linear functional on $L^{p^{*}}(\mu_{\infty};\R^{d})$. Then, the Riesz representation theorem implies that there exists $G_{\mu-\mu_{\infty}}\in L^{p}(\mu_{\infty};\R^{d})$ such that 
\[
\mathcal{L}_{\mu-\mu_{\infty}}\mathcal{T}^{-1}(f)=\mu_{\infty}\left(\sum_{i=1}^{d}f_{i}G_{\mu-\mu_{\infty},i}\right),~f\in {\rm Ran}(\mathcal{T}),
\]
and, taking into account \eqref{mu-Lmu}, 
\beg{equation}\label{G=Lmumu}
\|G_{\mu-\mu_{\infty}}\|_{L^{p}(\mu_{\infty};\R^{d})}=\|\mathcal{L}_{\mu-\mu_{\infty}}\mathcal{T}^{-1}\|_{(L^{p^{*}}(\mu_{\infty};\R^{d}))^{*}}=\|\mathcal{L}_{\mu-\mu_{\infty}}\|_{(W^{1,p^{*}}_{\mu_{\infty},0})^{*}}=\|\mu-\mu_{\infty}\|_{W^{-1,p}_{\mu_{\infty},0}},
\end{equation}
Hence, for all $f\in W^{1,p^{*}}_{\mu_{\infty},0}$,
\beg{align}\label{Lg-R-G}
(\mu-\mu_{\infty})(f)&=\mathcal{L}_{\mu-\mu_{\infty}}(f)=\mathcal{L}_{\mu-\mu_{\infty}}\mathcal{T}^{-1}(\mathcal{T}f)\nonumber\\
&= \mu_{\infty}\left(\sum_{i=1}^{d}(\pp_{i}f)G_{i}\right)=\mu_{\infty}(\<\nn f,G_{\mu-\mu_{\infty}}\>).
\end{align}

With \eqref{G=Lmumu} and \eqref{Lg-R-G} at hand, we can prove \eqref{W-W-1p}. We only need to consider $\mu\in\sP_{p}\cap W^{-1,p}_{\mu_{\infty}}$. Let $\hat\mu_{\ep}:=(P^{\mu_{\infty}}_{\ep})^{*}\mu$, i.e. 
\[\hat\mu_{\ep}(f)=\mu(P^{\mu_{\infty}}_{\ep}f),~f\in\sB_{b}.\]
Because $b(\cdot,\mu_{\infty})\in C^{1}$ satisfies \eqref{Inequ-nnb1} and $\si\in C^{1}_{b}$, we have that $\hat\mu_{\ep}\in\sP_{p}$ and  
\beg{equation}\label{lim-sP}
\lim_{\ep\to 0^{+}}\WW_{p}(\hat\mu_{\ep},\mu)^{p}\leq \lim_{\ep\to 0^{+}}\E|X_{\ep}^{\mu_{\infty}}(\mu)-X_{0}^{\mu_{\infty}}(\mu)|^{p}=0,
\end{equation}
where $X^{\mu_{\infty}}_{t}(\mu)$ is a solution of \eqref{equ-mu-inf} with  $\sL_{X_{0}^{\mu_{\infty}}(\mu)}=\mu$. 
Since $b(\cdot,\mu_{\infty})\in C^{1}$ satisfying \eqref{Inequ-nnb1} and that $|\nn b(\cdot,\mu_{\infty})|$ grows polynomially, and $\si\in C^{1}_{b}$, we derive from \cite[Lemma 3.1]{ZSQ25-loc} that $P^{\mu_{\infty}}_{t}$ is a $C_{0}$-semigroup on $W^{1,p^{*}}_{\mu_{\infty}}$. Consequently, $P^{\mu_{\infty}}_{t}$ is a $C_{0}$-semigroup on $W^{1,p^{*}}_{\mu_{\infty},0}$ because $\mu_{\infty}$ is an invariant probability measure of $P^{\mu_{\infty}}_{t}$. Since $\mu\in W^{-1,p}_{\mu_{\infty}}$, we have $\mu-\mu_{\infty}\in W^{-1,p}_{\mu_{\infty},0}$. It follows from Remark \ref{rem-App} that $t\mapsto (P^{\mu_{\infty}}_{t})^{*}(\mu-\mu_{\infty})$ is continuous on $W^{-1,p}_{\mu_{\infty},0}$. Thus, 
\beg{equation}\label{lim-W-p}
\lim_{\ep\to 0^{+}}\|\hat\mu_{\ep}-\mu\|_{W^{-1,p}_{\mu_{\infty},0}}=\lim_{\ep\to 0^{+}}\|(P^{\mu_{\infty}}_{\ep})^{*}(\mu-\mu_{\infty})-(\mu-\mu_{\infty})\|_{W^{-1,p}_{\mu_{\infty},0}}=0.
\end{equation}
By \eqref{Inequ-nnb1} and $\si\in C^{1}_{b}$ satisfying \eqref{non-deg}, we can derive from \cite[Theorem 1.1(1)]{Wang-11} that the log-Harnack inequality holds for $P^{\mu_{\infty}}_{\ep}$. Then $P^{\mu_{\infty}}_{\ep}$ has a kernel $p_{\ep}$ w.r.t. $\mu_{\infty}$. Thus
\[\hat\mu_{\ep}(f)=\int_{\R^{d}}\left(\int_{\R^{d}}p_{\ep}(x,y)f(y)\mu_{\infty}(\d y)\right)\mu(\d x)=\int_{\R^{d}}\mu(p_{\ep}(\cdot,y))f(y)\mu_{\infty}(\d y),~f\in \sB_{b}\]
which implies that $\hat\mu_{\ep}$ has a density. According to \eqref{Lg-R-G} and the proof of \cite[Theorem A.1]{Wan22b} or \cite[Theorem 2]{Ledo}, there exists $C(p)>0$ such that   
\[\WW_{p}(\hat\mu_{\ep},\mu_{\infty})\leq C(p)\|G_{\hat\mu_{\ep}-\mu_{\infty}}\|_{_{L^{p}(\mu_{\infty};\R^{d})}}=C(p)\|\hat\mu_{\ep}-\mu_{\infty}\|_{W^{-1,p}_{\mu_{\infty},0}},\]
where we have used \eqref{G=Lmumu} in the last equality. This, together with \eqref{lim-sP} and \eqref{lim-W-p}, implies \eqref{W-W-1p}. 

\end{proof}

\begin{proof}[Proof of Theorem \ref{thm0}]
(1) we prove the local convergence in $W^{-1,p}_{\mu_{\infty},0}$. Notice that we have proven that all assumptions of Lemma \ref{lem-reg-PQ} hold for $q=p^{*}$. It follows from \eqref{exp-grad} and the semigroup property that \eqref{nnP-CK} holds for some $\tld K>0$. This, together with \eqref{nn2P-fW} and the semigroup property, implies that \eqref{nn2P-CK} holds for the same $\tld K$. Combining this with Remark \ref{rem-2.3}, we can derive from Proposition \ref{prp-2} and $\sL_{X_{0}}\in W^{-1,p}_{\mu_{\infty}}$ that $\mu_{\cdot}\in C([0,+\infty),W^{-1,p}_{\mu_{\infty}})$. Moreover, it follows from  \eqref{W-W-1p} and \eqref{mu-mu-1p} that
\beg{align}
&\|\mu_{t}-\mu_{\infty}\|_{W^{-1,p}_{\mu_{\infty},0}}\leq C\|\mu_{0}-\mu_{\infty}\|_{W^{-1,p}_{\mu_{\infty},0}}e^{- \la_{Q} t}\nonumber\\
&\quad\, +C\int_{0}^{t} \ff {\|\mu_{s}-\mu_{\infty}\|_{W^{-1,p}_{\mu_{\infty},0}}^{2}} {\sq{(t-s)\we 1}} e^{-\la_{Q}(t-s)}\d s,~t\geq 0.\label{mu-mu-1pN}
\end{align}
Therefore, arguing as in the proof of \cite[Theorem 2.1]{ZSQ25-loc}, there exist $\de_{1}>0$ and $C\geq 1$ such that \eqref{th-loc-cov} holds for $\sL_{X_{0}}\equiv \mu_{0}$ with $\|\mu_{0}-\mu_{\infty}\|_{W^{-1,p}_{\mu_{\infty},0}}<\de_{1}$.

(2) We prove the local convergence under the $\WW_{p}$ distance. Since $P^{\mu_{\infty}}_{t}$ is a bounded operator on $L^{q}(\mu_{\infty})$ for any $q\in [1,+\infty]$, it follows from \eqref{ultrb}, the Riesz-Thorin interpolation theorem and the semigroup property that there exists $t_{1}\geq t_{0}$ depending only on $\ff {2(p^{*}\we 2)} {p^{*}\we 2+1}$ and $t_{0}$ such that $\|P^{\mu_{\infty}}_{t_{1}}\|_{\ff {2(p^{*}\we 2)} {p^{*}\we 2+1},\infty}<+\infty$. It follows from \eqref{lawX-mu-inf} in Proposition \ref{lem-W-1p} that there exist $C>0$ and $\tld\de>0$ such that for $\mu_{0}\in\sP_{p}$ with $\WW_{p}(\mu_{0},\mu_{\infty})<\tld\de$, it holds
\[\|\mu_{t_{1}}-\mu_{\infty}\|_{W^{-1,p}_{\mu_{\infty},0}}\leq C\WW_{p}(\mu_{\infty},\mu_{0})  \left(e^{C\WW_{p}(\mu_{\infty},\mu_{0})^{2}}+1\right)<\de_{1}.\]
Combining this with the Markov property and \eqref{th-loc-cov}, we have that
\beg{align}\label{exp-c-W-W}
\|\mu_{t+t_{1}}-\mu_{\infty}\|_{W^{-1,p}_{\mu_{\infty},0}}&=\|\sL_{X_{t}(\mu_{t_{1}})}-\mu_{\infty}\|_{W^{-1,p}_{\mu_{\infty},0}}\leq Ce^{-\la_{Q} t}\|\mu_{t_{1}}-\mu_{\infty}\|_{W^{-1,p}_{\mu_{\infty},0}}\nonumber\\
&\leq Ce^{- \la_{Q} t}\WW_{p}(\mu_{\infty},\mu_{0})  \left(e^{C\WW_{p}(\mu_{\infty},\mu_{0})^{2}}+1\right)\nonumber\\
&\leq \tld Ce^{\la_{Q}  t_{1}}(e^{C\tld\de^{2}}+1)e^{- \la_{Q}(t+t_{1})}\WW_{p}(\mu_{\infty},\mu_{0}),~t>0.
\end{align}

Finally, \eqref{th-loc-cov-Wp} follows from \eqref{XY-0inf}, \eqref{exp-c-W-W}, \eqref{W-W-1p} and the fact that $\|\mu_{t+t_{1}}-\mu_{\infty}\|_{W^{-1,p}_{\mu_{\infty},0}}$ is finite.

\end{proof}

\section{Proofs of corollaries, propositions and Example \ref{exa2}}

We prove Corollary \ref{exp-ent}, Corollary \ref{exp-W2-ent}, Proposition \ref{lem-2.3} and Example \ref{exa2} in this section.

\beg{proof}[Proof of Corollary \ref{exp-ent}]
We first prove the log-Harnack inequality. We use an approach different from that of \cite{Wan18}. According to Theorem \ref{thm0}, there exist $C>0$ and $\de_{2}>0$ such that for any initial value $X_{0}$ with $\WW_{2}(\sL_{X_{0}},\mu_{\infty})<\de_{2}$ we have
\beg{equation}\label{sup-W2-C}
\sup_{t\geq 0}\WW_{2}(\sL_{X_{t}},\mu_{\infty})\leq C\de_{2}.
\end{equation}
Let $(\mu_{t})_{t\geq 0}$ satisfy \eqref{sup-W2-C} with $\sL_{X_{t}}$ replaced by $\mu_{t}$, and let $P^{\mu}_{t}f(x)=\E f(X^{\mu}_{t}(x))$. Consider \eqref{freezing}. It follows from \eqref{Inequ-nnb1} that
\[\<b(x,\mu_{t})-b(y,\mu_{t}),x-y\>\leq C_{0}(\mu_{t})|x-y|^{2}\leq \left(\sup_{\nu\in\sP_{2},\WW_{2}(\nu,\mu_{\infty})\leq C\de_{2}}C_{0}(\nu)\right)|x-y|^{2}.\]
Combining this  with \eqref{non-deg} and \cite[Theorem 1.1(1)]{Wang-11}, we have 
\beg{equation}\label{log-H1}
P^{\mu}_{t}\log f(x)\leq \log P^{\mu}_{t}f(y)+\ff {K} {2c_{0}(1-e^{-Kt})}|x-y|^{2},~x,y\in\R^{d},~t>0, f\in\sB_{b}^{+},
\end{equation}
where 
\[K=\|\nn\si\|_{HS,\infty}^{2}+2\left(\sup_{\nu\in\sP_{2},\WW_{2}(\nu,\mu_{\infty})\leq C\de_{2}}C_{0}(\nu)\right).\]
For $\mu,\nu\in\sP_{2}$ with $\WW_{2}(\mu,\mu_{\infty})\vee\WW_{2}(\nu,\mu_{\infty})<\de_{2}$, let $X_{t}(\mu)$ and $X_{t}(\nu)$ be solutions of \eqref{main-equ} with $\sL_{X_{0}(\mu)}=\mu$ and $\sL_{X_{0}(\nu)}=\nu$. We also use the notation $\mu_{t}$ to denote $\sL_{X_{t}(\mu)}$, and let $\nu_{t}=\sL_{X_{t}(\nu)}$. Then $P^{\mu}_{t}$ and $P^{\nu}_{t}$ satisfy \eqref{log-H1}. Integrating both sides of \eqref{log-H1}, we have
\[\mu(P^{\mu}_{t}\log f)\leq \nu(\log P^{\mu}_{t}f)+\ff {K} {2c_{0}(1-e^{-Kt})}\WW_{2}(\mu,\nu)^{2},~t>0,f\in\sB_{b}^{+}.\]
Then
\beg{align}\label{1/2-log}
\sL_{X_{t}(\mu)}(\log f)&=\mu(P_{t}^{\mu}\log f)=2\mu(P_{t}^{\mu}\log \sq{f})\nonumber\\
&\leq 2\nu(\log P^{\mu}_{t}\sq f)+\ff {K} {c_{0}(1-e^{-Kt})}\WW_{2}(\mu,\nu)^{2}\nonumber\\
& \leq 2\log \nu(P^{\mu}_{t}\sq f)+\ff {K} {c_{0}(1-e^{-Kt})}\WW_{2}(\mu,\nu)^{2},~t>0,f\in\sB_{b}^{+}.
\end{align}
Rewrite \eqref{main-equ} for $X_{t}(\nu)$:
\beg{align*}
\d X_{t}(\nu)&= b(X_{t}(\nu),\sL_{X_{t}(\nu)})\d t+\si(X_{t}(\nu))\d B_{t}\\
&= b(X_{t}(\nu),\nu_{t})\d t+\si(X_{t}(\nu))\d B_{t}\\
&=b(X_{t}(\nu),\mu_{t})\d t+\si(X_{t}(\nu))(\d B_{t}+\si(X_{t}(\nu))^{-1}(b(X_{t}(\nu),\nu_{t})-b(X_{t}(\nu),\mu_{t}))\d t)\\
&\equiv b(X_{t}(\nu),\mu_{t})\d t+\si(X_{t}(\nu))\d \tld B_{t}.
\end{align*}
Let 
\beg{align*}
R_{t}^{\mu,\nu}&=\exp\left\{-\int_{0}^{t}\<\si(X_{s}(\nu))^{-1}(b(X_{s}(\nu),\nu_{s})-b(X_{s}(\nu),\mu_{s})),\d B_{s}\> \right.\\
&\qquad \left.-\ff 1 2\int_{0}^{t}|\si(X_{s}(\nu))^{-1}(b(X_{s}(\nu),\nu_{s})-b(X_{s}(\nu),\mu_{s}))|^{2}\d s\right\}. 
\end{align*} 
By \eqref{|b-b|} and \eqref{non-deg}, we have 
\beg{align*}
\E \exp\left\{\ff 1 2\int_{0}^{t}|\si(X_{s}(\nu))^{-1}(b(X_{s}(\nu),\nu_{s})-b(X_{s}(\nu),\mu_{s}))|^{2}\d s\right\}&\leq \exp\left\{\ff {K_{2}^{2}} {2c_{0}}\int_{0}^{t}\WW_{2}(\mu_{s},\nu_{s})^{2}\d s\right\}\\
&<+\infty.
\end{align*}
Then Girsanov's theorem implies that $(\tld B_{s})_{0\leq s\leq t}$ is a Brownian motion under $R^{\mu,\nu}_{t}\P$. 
It follows from the uniqueness of the solution for \eqref{freezing}, $\sL_{X_{0}(\nu)}=\nu$ and H\"older's inequality that
\beg{align*}
\nu(P^{\mu}_{t}\sq f)&=\E[ R_{t}^{\mu,\nu}\sq f(X_{t}(\nu))]\leq \sq{\E \left(R_{t}^{\mu,\nu}\right)^{2}}\sq{\E f(X_{t}(\nu))}.
\end{align*}
Substituting this into \eqref{1/2-log}, we have 
\beg{equation}\label{log-H2}
\sL_{X_{t}(\mu)}(\log f) \leq \log\sL_{X_{t}(\nu)}(f)+\log\E\left(R_{t}^{\mu,\nu}\right)^{2}+ \ff {K} {c_{0}(1-e^{-Kt})} \WW_{2}(\mu,\nu)^{2}.
\end{equation}
Choose $(X_{0}(\mu),X_{0}(\nu))$ such that 
\[\E|X_{0}(\mu)-X_{0}(\nu)|^{2}=\WW_{2}(\mu,\nu)^{2}.\]
It follows from  \eqref{Inequ-nnb1} and \eqref{|b-b|} that
\beg{align*}
&2\<b(X_{t}(\mu),\sL_{X_{t}(\mu)})-b(X_{t}(\nu),\sL_{X_{t}(\nu)}),X_{t}(\mu)-X_{t}(\nu)\>+\|\si(X_{t}(\mu))-\si(X_{t}(\nu))\|_{HS}^{2}\\
&\leq (2C_{0}(\sL_{X_{t}(\mu)})+\|\nn\si\|_{HS,\infty}^{2})|X_{t}(\mu)-X_{t}(\nu)|^{2}+2K_{2}|X_{t}(\mu)-X_{t}(\nu)|\WW_{2}(\sL_{X_{t}(\mu)},\sL_{X_{t}(\nu)})\\
&\leq K|X_{t}(\mu)-X_{t}(\nu)|^{2}+2K_{2}|X_{t}(\mu)-X_{t}(\nu)|\WW_{2}(\sL_{X_{t}(\mu)},\sL_{X_{t}(\nu)}).
\end{align*}
Then the It\^o formula and the Gronwall inequality imply that
\[\E|X_{t}(\mu)-X_{t}(\nu)|^{2}\leq e^{(K+2K_{2})t}\E|X_{0}(\mu)-X_{0}(\nu)|^{2}=e^{(K+2K_{2})t}\WW_{2}(\mu,\nu)^{2}.\]
Thus
\beg{align*}
\E \left(R_{t}^{\mu,\nu}\right)^{2} \leq \exp\left\{\ff {K_{2}^{2}} {c_{0}}\int_{0}^{t}\WW_{2}(\mu_{s},\nu_{s})^{2}\d s\right\}\leq \exp\left\{\ff {K_{2}^{2}e^{(K+2K_{2})t}} {c_{0}(K+2K_{2})}\WW_{2}(\mu,\nu)^{2}\right\}.
\end{align*}
Substituting this into \eqref{log-H2}, we obtain the following log-Harnack inequality
\beg{align*}
\sL_{X_{t}(\mu)}(\log f) \leq \log\sL_{X_{t}(\nu)}(f)+\left(\ff {K_{2}^{2}e^{(K+2K_{2})t}} {c_{0}(K+2K_{2})}+\ff {K} {c_{0}(1-e^{-Kt})}\right)\WW_{2}(\mu,\nu)^{2}.
\end{align*}

By the log-Harnack inequality and \eqref{th-loc-cov-Wp} with $p=2$, \eqref{W-Ent-1} can be proved as in \cite[Theorem 2.3]{RW24}.

\end{proof}

\begin{proof}[Proof of Corollary \ref{exp-W2-ent}]
It follows from \eqref{ultr-b-ga} and {\bf (A2)} that for $\rh(x)\equiv |x|$
\beg{equation}\label{LLL}
L_{\mu_{\infty}}\rh^{2}(x)\leq C_{1}(\mu_{\infty})+\|\si\|_{HS,\infty}^{2}-C_{2}(\mu_{\infty})\ga(\rh^{2}(x)),~x\in\R^{d}.
\end{equation}
By \cite[Corollary 5.7.5]{WBook}, $P_{t}^{\mu_{\infty}}$ is ultracontractive. Thus, \eqref{ultrb} holds for every $t>0$. Moreover, $P_{t}^{\mu_{\infty}}$ is hyperbounded. Since {\bf (A0)}, $\si\in C^{1}_{b}$ satisfying \eqref{non-deg} and  $b(\cdot,\mu_{\infty})\in C^{1}$, we can prove as in Lemma \ref{lem-Lp-L2} that $\sE(f,f):=\mu_{\infty}(|\si^{*}\nn f|^{2})$ with $\sD(\sE)=W^{1,2}_{\mu_{\infty}}$ is a conservative, irreducible and symmetric Dirichlet form. Using \cite[Theorem 2.1]{W-Ch}, together with \eqref{Inequ-nnb1}, $\si\in C^{1}_{b}$ with \eqref{non-deg} and the hyperboundedness of $P^{\mu_{\infty}}_{t}$, we obtain the following Poincar\'e inequality 
\[\mu_\infty(f^2)\leq C\sE(f,f)+\mu_\infty(f)^2,~f\in\sD(\sE).\]
Since $\|\si\|_{\infty}<+\infty$, {\bf ($L^{2}$-Poinc.)} holds for $\mu_{\infty}$. Hence, it follows from Theorem \ref{thm0} that there exist $C>0$ and $\de_{2}>0$ such that \eqref{th-loc-cov-Wp} holds with $p=2$ for any $\sL_{X_{0}}$ satisfying $\WW_{2}(\sL_{X_{0}},\mu_{\infty})<\de_{2}$. We have established the log-Harnack inequality when proving Corollary \ref{exp-ent}. Thus, according to \cite[Theorem 2.1]{RW24}, it remains to prove the Talagrand inequality for $\mu_{\infty}$: there exists $C>0$ such that 
\[\WW_{2}(\mu,\mu_{\infty})^{2}\leq C{\rm Ent}(\mu|\mu_{\infty}),~\mu\in\sP_{2}.\]
This inequality can be established as in \cite[Theorem 2.3]{RW24}. It follows from \cite[Lemma 4.1]{RW24} and \eqref{BEC} that the Bakry-Emery curvature of $L_{\mu_{\infty}}$ is bounded below by a constant $K_{0}$. This, together with the hyperboundedness of $P_{t}^{\mu_{\infty}}$ and $\|\si\|_{\infty}<+\infty$, implies that there exist positive constants $\tld C_{1},\tld C_{2}$ such that the defective log-Sobolev inequality holds: 
\[\mu_{\infty}(f^{2}\log f^{2})\leq \tld C_{1}\mu_{\infty}(|\nn f|^{2})+\tld C_{2},~f\in C^{1}_{b},\mu_{\infty}(f^{2})=1.\]
As in the proof of Theorem \ref{thm0}, the Dirichlet form $\tld\sE(f,f):=\mu_{\infty}(|\nn f|^{2})$ is irreducible and conservative.  Then the defective log-Sobolev inequality yields the log-Sobolev inequality, see \cite[Corollary 1.3]{Wang14}.  Hence, it follows from the log-Sobolev inequality and \cite[Corollary 3.1]{BGL}  that the Talagrand inequality holds. 

\end{proof}

Before proving Proposition \ref{lem-2.3}, we present a general result for verifying \eqref{Q-exp-dec}. Proposition \ref{lem-2.3} then follows from this lemma. For any $q\geq 1$, denote by $L^{q}_{0,\mathbb{C}}(\mu)$ the complexification of $L^{q}_{0}(\mu)$. Since $\mu_{\infty}$ is an invariant measure for $P_{t}^{\mu_{\infty}}$, $P_{t}^{\mu_{\infty}}$ can be extended to a semigroup on $L^{q}(\mu_{\infty})$ and both $L^{q}_{0}(\mu_{\infty})$ and $L^{q}_{0,\mathbb{C}}(\mu_{\infty})$ are invariant subspaces for $P^{\mu_{\infty}}_{t}$. Denote by $L_{\mu_{\infty};L^{q}_{0}}$ the generator of $P^{\mu_{\infty}}_{t}$ on $L^{q}_{0,\mathbb{C}}(\mu_{\infty})$. Noticing that $\mu_{\infty}(D^{F}_{\mu_{\infty}}b(x,\cdot))=0$, $\mu_{\infty}(\bar Af)=0$ for any $f\in C^{1}_{b}$. If $\bar A$ can be extended to a bounded operator on $L^{q}(\mu_{\infty})$, then $\bar A$ can be extended to a bounded operator on $L^{q}_{0,\mathbb{C}}(\mu_{\infty})$. We denote by $\bar A_{L^{q}_{0}}$ the extension of $\bar A$ on $L^{q}_{0,\mathbb{C}}(\mu_{\infty})$.

\beg{lem}\label{prop-22}
Assume that there are positive constants $C,\tld\la$ such that 
\beg{equation}\label{exp-L2-mu}
\|P^{\mu_\infty}_tf\|_{L^{p^{*}}(\mu_\infty)}\leq Ce^{-\tld\la  t}\|f\|_{L^{p^{*}}(\mu_\infty)},~\mu_\infty(f)=0,~t\geq 0,
\end{equation}
and $\bar A$ can be extended to a compact operator on $L^{p^{*}}(\mu_\infty)$.  If for any $z$ with ${\rm Re}z\geq 0$
\beg{equation}\label{KIAL}
{\rm Ker}(I_{L^{p^{*}}_{0}}+\bar A_{L^{p^{*}}_{0}}(L_{\mu_\infty;L^{p^{*}}_{0}}-z)^{-1})=\{0\},
\end{equation}
where $I_{L^{p^{*}}_{0}}$ is the identity on $L^{p^{*}}_{0,\mathbb{C}}(\mu_{\infty})$, then \eqref{Q-exp-dec} holds.   
\end{lem}

\beg{proof}
We first prove that 
\beg{equation}\label{Si_L+AC+}
\Sigma \left(L_{\mu_\infty;L^{p^{*}}_{0}}+\bar A_{L^{p^{*}}_{0}}\right)\cap \{z|~{\rm Re}z\geq 0\}=\emptyset.
\end{equation}
Because $\bar A$ can be extended to a compact operator on $L^{p^{*}}(\mu_\infty)$ and $\mu_{\infty}(D^{F}_{\mu_{\infty}}b(x,\cdot))=0$, we see that $\bar A_{L^{p^{*}}_{0}}$ is a compact operator on $L^{p^{*}}_{0,\mathbb{C}}(\mu_{\infty})$. For simplicity, we also use the notation $I,L_{\mu_\infty},\bar A$ instead of $I_{L^{p^{*}}_{0}}, L_{\mu_\infty;L^{p^{*}}_{0}},\bar A_{L^{p^{*}}_{0}}$ in the following proof. It follows from \eqref{exp-L2-mu} and \cite[Corollary V.4.7]{EN-short} that \(\Sigma\left(L_{\mu_\infty}\right)\subset \{z|~{\rm Re}z\leq -\tld\la\}.\)
Thus for any $z$ with ${\rm Re}z\geq 0$, $(L_{\mu_\infty}-z)^{-1}$ is a bounded operator on $L^{p^{*}}_{0,\mathbb{C}}(\mu_{\infty})$. Then $\bar A(L_{\mu_\infty}-z)^{-1}$ is a compact operator on $L^{p^{*}}_{0,\mathbb{C}}(\mu_\infty)$. This, together with \eqref{KIAL} and the Riesz-Fredholm theorem, implies that $I+\bar A(L_{\mu_\infty}-z)^{-1}$ has a bounded inverse on $L^{p^{*}}_{0,\mathbb{C}}(\mu_{\infty})$.  We set
\beg{align*}
h&=(I+\bar A(L_{\mu_\infty}-z)^{-1})^{-1}\bar A(L_{\mu_\infty}-z)^{-1}g,\\
f&=(L_{\mu_\infty}-z)^{-1}(-h+g),~g\in L^{p^{*}}_{0,\mathbb{C}}(\mu_{\infty}).
\end{align*}
Then 
\beg{align*}
\bar Af 
&=-\bar A(L_{\mu_\infty}-z)^{-1}h+ \bar A(L_{\mu_\infty}-z)^{-1}g\\
& = -\bar A(L_{\mu_\infty}-z)^{-1}g +(I+\bar A(L_{\mu_\infty}-z)^{-1})^{-1}\bar A(L_{\mu_\infty}-z)^{-1}g+\bar A(L_{\mu_\infty}-z)^{-1}g\\
&= h.
\end{align*}
Hence 
\beg{align*}
(L_{\mu_\infty}+\bar A-z)f=(L_{\mu_\infty}-z)f+\bar Af=-h+g+h=g.
\end{align*}
Moreover, if the equation $(L_{\mu_\infty}+\bar A-z)f=0$ has a solution, then
\beg{align}\label{IA-1A}
(I+\bar A(L_{\mu_\infty}-z)^{-1})\bar Af&=\bar A\left( f+(L_{\mu_\infty}-z)^{-1}\bar A f\right)\nonumber\\
&=\bar A  (L_{\mu_\infty}-z)^{-1}\left((L_{\mu_\infty}-z)+\bar A\right)f\nonumber\\
&=0.
\end{align}
This implies that $\bar Af=0$. Consequently, $(L_{\mu_\infty}-z)f=0$, and $f=0$. Hence, $(L_{\mu_\infty}+\bar A-z)^{-1}$ is well-defined. 
Moreover,  
\beg{align*}
&\|(L_{\mu_\infty}+\bar A-z)^{-1}g\|_{L^{p^{*}}(\mu_\infty)}=\|f\|_{L^{p^{*}}(\mu_\infty)}\\
&\leq \|(L_{\mu_\infty}-z)^{-1}h\|_{L^{p^{*}}(\mu_\infty)}+\|(L_{\mu_\infty}-z)^{-1}g\|_{L^{p^{*}}(\mu_\infty)}\\
& \leq \|(L_{\mu_\infty}-z)^{-1}\|_{L^{p^{*}}(\mu_\infty)}\|(I+\bar A(L_{\mu_\infty}-z)^{-1})^{-1}\|_{L^{p^{*}}(\mu_\infty)}\\
&\quad\,\times\|\bar A (L_{\mu_\infty}-z)^{-1}\|_{L^{p^{*}}(\mu_\infty)}\|g\|_{L^{p^{*}}(\mu_\infty)}+\|(L_{\mu_\infty}-z)^{-1}\|_{L^{p^{*}}(\mu_\infty)}\|g\|_{L^{p^{*}}(\mu_\infty)}.
\end{align*}
Therefore, $(L_{\mu_\infty}+\bar A-z)^{-1}$ is a bounded operator on $L^{p^{*}}_{0,\mathbb{C}}(\mu_\infty)$.

Finally, we prove \eqref{Q-exp-dec}.  It follows from \eqref{exp-L2-mu} and \cite[Proposition V.4.5]{EN-short} that $P^{\mu_\infty}_t$ is a quasi-compact strongly continuous semigroup. Combining this with the fact that $\bar A_{L^{p^{*}}_{0}}$ is a compact operator and \cite[Proposition V.4.9]{EN-short}, we have that $Q_t$ is also a quasi-compact strongly continuous semigroup. According to \cite[Theorem V.4.6]{EN-short} and \eqref{Si_L+AC+}, there exist positive constants $C_{Q},\la_{Q}$ such that  \eqref{Q-exp-dec} holds.

\end{proof}

\beg{proof}[Proof of Proposition \ref{lem-2.3}]
Since $W(\cdot,y)\in W^{1,2}_{\mu_{\infty}}\cap \sD(L_{\mu_{\infty};L^{2}})$, we have 
\beg{align*}
\bar Af(y)&=\ff 1 2 \int_{\R^d}\left\<\si^*(x)\nn W(\cdot,y)(x),\si^*(x)\nn f(x)\right\>\mu_\infty(\d x)\\
&=-\int_{\R^d}f(x)L_{\mu_\infty;L^{2}}W(\cdot,y)(x)\mu_\infty(\d x),~y\in\R^{d},~f\in W^{1,2}_{\mu_\infty}.
\end{align*} 
By \eqref{LW-L2}, $L_{\mu_\infty;L^{2}}W(\cdot,y)\in L^{p\vee 2}(\mu_{\infty})$. Then, for every sequence $g_{k},g$ in $L^{p^{*}\we 2}(\mu_{\infty})$ with $g_{k}$ converging weakly to $g$ in $L^{p^{*}\we 2}(\mu_{\infty})$, it holds 
\beg{align*}
\lim_{k\ra+\infty} \mu_{\infty}\left((g-g_{k})(\cdot)L_{\mu_\infty;L^{2}}W(\cdot,y)\right)=0.
\end{align*}
Since $\sup_{k\geq 1}\|g_{k}-g\|_{L^{p^{*}\we 2}(\mu_{\infty})}<+\infty$ and 
\beg{align*}
\left|\mu_{\infty}\left((g-g_{k})(\cdot)L_{\mu_\infty;L^{2}}W(\cdot,y)\right)\right|\leq \left(\sup_{k\geq 1}\|g_{k}-g\|_{L^{p^{*}\we 2}(\mu_{\infty})}\right)\|L_{\mu_\infty;L^{2}}W(\cdot,y)\|_{L^{p\vee 2}(\mu_{\infty})},
\end{align*}
it follows from \eqref{LW-L2} and the dominated convergence theorem that 
\beg{equation}\label{int-comp}
\lim_{k\ra+\infty}\left\| \int_{\R^d}(g-g_{k})(x)(L_{\mu_\infty;L^{2}}W)(x,\cdot)\mu_\infty(\d x)\right\|_{L^{p^{*}\vee 2}(\mu_{\infty})}=0.
\end{equation}
Hence, $\bar A$ can be extended to a bounded operator on $L^{p^{*}\we 2}$ and the extension $\bar A_{L^{p^{*}\we 2}}$ is a compact operator from $L^{p^{*}\we 2}(\mu_{\infty})$ to $L^{2\vee p^{*}}(\mu_\infty)$. As a consequence, $\bar A$ can be extended to a compact operator from $L^{p^{*}}(\mu_{\infty})$ to $L^{2\vee p^{*}}(\mu_\infty)$, which is automatically compact on $L^{p^{*}}(\mu_{\infty})$, and we denote by $\bar A_{L^{p^{*}}}$ the extension.

We first discuss the case that $1<p^{*}\leq 2$. Then $p\in [2,+\infty)$, and $W\in L^{p\vee 2}(\mu_{\infty}\times\mu_{\infty})\subset L^{2}(\mu_{\infty}\times\mu_{\infty})$. Thus, the integral operator induced by the kernel $W(x,y)$  is a Hilbert--Schmidt operator on $L^{2}(\mu_{\infty})$. According to \cite[Theorem 1.4]{Simon}, there are orthonormal sets $\{u_{i}\}_{i=1}^{N}$, $\{v_{i}\}_{i=1}^{N}$ in $L^{2}(\mu_{\infty})$ and positive constants $\{r_{i}\}_{i=1}^{N}$ such that 
\[A_{W}f:=\int_{\R^{d}}W(x,y)f(x)\mu_{\infty}(\d x)=\sum_{i=1}^{N}r_{i}\mu_{\infty}(u_{i}f)v_{i}(y),~f\in L^{2}(\mu_{\infty}),\]
where $N\in \N\cup\{+\infty\}$,  $r_{i}$ is the eigenvalue of $\sq{A_{W}^{*}A_{W}}$ with $r_{1}\geq r_{2}\geq \cdots>0$. We denote $A_{W}=\sum_{i=1}^{N}r_{i}v_{i}\otimes u_{i}$, where the series converges in the Hilbert--Schmidt norm with $\|A_{W}\|_{HS}^{2}=\sum_{i=1}^{N}r_{i}^{2}<+\infty$, and hence also in the operator norm on $L^{2}(\mu_{\infty})$ . Since $W\in L^{p}(\mu_{\infty}\times\mu_{\infty})$, 
\[\|A_{W}u_{i}\|_{L^{p}(\mu_{\infty})}\leq \int_{\R^{d}}\|W(\cdot,y)\|_{L^{p}(\mu_{\infty})}|u_{i}(y)|\mu_{\infty}(\d y)\leq \|W\|_{L^{p}(\mu_{\infty}\times\mu_{\infty})}\|u_{i}\|_{L^{p^{*}}(\mu_{\infty})}<+\infty.\]
We see that
$v_{i}\in L^{p}(\mu_{\infty})$.  Setting $f = u_{i}$ for some $i$, and due to $\mu_\infty(W(x,\cdot))=0$, we see that $\mu_{\infty}(v_{i})=0$, which yields $v_{i}\in L^{p}_{0}(\mu_{\infty})$.

For $f\in\sD(L_{\mu_{\infty};L^{2}}), g\in L^{2}(\mu_{\infty})$, it follows from $W(\cdot,y)\in W_{\mu_\infty}^{1,2}\cap \sD(L_{\mu_{\infty};L^{2}})$ that
\beg{align}
\left|\sum_{i=1}^{N}r_{i}\mu_{\infty}(u_{i}L_{\mu_{\infty};L^{2}}f) \mu_{\infty}(v_{i}g)\right|&=|\mu_{\infty}(gA_{W}L_{\mu_{\infty};L^{2}}f)|\nonumber\\
&= \left|\int_{\R^{d}}g(y)\mu_{\infty}(\d y)\int_{\R^{d}}(L_{\mu_{\infty};L^{2}}W(\cdot,y))(x)f(x)\mu_{\infty}(\d x)\right|.\label{muLnu}
\end{align}
By choosing $g= v_{i}$ for some $i$ in \eqref{muLnu},  
\beg{align*}
r_{i}\left|\mu_{\infty}(u_{i}L_{\mu_{\infty};L^{2}}f)\right|&\leq \|L_{\mu_{\infty};L^{2}}W\|_{L^{2}(\mu_{\infty}\times\mu_{\infty})} \|f\|_{L^{2}(\mu_{\infty})},
\end{align*}
where $(L_{\mu_{\infty};L^{2}}W)(x,y):=(L_{\mu_{\infty};L^{2}}W(\cdot,y))(x)$. Combining this with \eqref{LW-L2}, we have $u_{i}\in\sD(L_{\mu_{\infty};L^{2}})$.  Since \(\sD(L_{\mu_{\infty};L^{2}})\subset \sD(L_{\mu_{\infty};L^{p^{*}}})\), where $L_{\mu_{\infty};L^{p^{*}}}$ is the generator of $P^{\mu_{\infty}}_{t}$ on $L^{p^{*}}(\mu_{\infty})$, we have
\beg{align*}
r_{i}\left|\mu_{\infty}(fL_{\mu_{\infty};L^{2}}u_{i})\right|&=r_{i}\left|\mu_{\infty}(u_{i}L_{\mu_{\infty};L^{2}}f)\right|\leq \|L_{\mu_{\infty}}W\|_{L^{p,2}(\mu_{\infty}\times\mu_{\infty})} \|f\|_{L^{p^{*}}(\mu_{\infty})}
\end{align*}
where
\[\|L_{\mu_{\infty};L^{2}}W\|_{L^{p,q}}:=\left(\int_{\R^{d}}\|(L_{\mu_{\infty};L^{2}}W)(\cdot,y)\|_{L^{p}(\mu_{\infty})}^{q}\mu_{\infty}(\d y)\right)^{\ff 1 {q}}.\]
This implies that $L_{\mu_{\infty};L^{2}}u_{i}\in L^{p}(\mu_{\infty})$ for any $i\geq 1$. Since 
\[\|L_{\mu_{\infty};L^{2}}W\|_{L^{2,2}}\leq \|L_{\mu_{\infty};L^{2}}W\|_{L^{p,2}(\mu_{\infty}\times\mu_{\infty})},\]
it follows from \eqref{muLnu} and \eqref{LW-L2} that $A_{W}L_{\mu_{\infty};L^{2}}$ is a Hilbert-Schmidt operator on $L^{2}(\mu_{\infty})$ with 
\beg{align*}
A_{W}L_{\mu_{\infty};L^{2}}f&=\sum_{i=1}^{N}r_{i}\mu_{\infty}(fL_{\mu_{\infty};L^{2}}u_{i}) v_{i}=\int_{\R^{d}}(L_{\mu_{\infty};L^{2}}W)(x,\cdot)f(x)\mu_{\infty}(\d x)\\
\|A_{W}L_{\mu_{\infty};L^{2}}\|_{HS}^{2}&=\|L_{\mu_{\infty};L^{2}}W\|_{L^{2}(\mu_{\infty}\times\mu_{\infty})}^{2}<+\infty.
\end{align*}
Taking into account that $\{v_{i}\}_{i=1}^{N}$ is an orthonormal set, we also have
\beg{align*}
\|A_{W}L_{\mu_{\infty};L^{2}}\|_{HS}^{2}&=\|(A_{W}L_{\mu_{\infty};L^{2}})^{*}\|_{HS}^{2}=\sum_{i=1}^{N}\|(A_{W}L_{\mu_{\infty};L^{2}})^{*}v_{i}\|_{L^{2}(\mu_{\infty})}^{2}\\
&=\sum_{i=1}^{N}r_{i}^{2}\left\| L_{\mu_{\infty};L^{2}}u_{i}\right\|_{L^{2}(\mu_{\infty})}^{2}<+\infty.
\end{align*}
Then we can denote $A_{W}L_{\mu_{\infty};L^{2}}=\sum_{i=1}^{N}r_{i}v_{i}\otimes (L_{\mu_{\infty}}u_{i})$ and the sum converges in the operator norm on $L^{2}(\mu_{\infty})$.  Furthermore,
\beg{align}
\sum_{i=1}^{N}\left|r_{i}\mu_{\infty}(fL_{\mu_{\infty};L^{2}}u_{i}) \right|^{2}&=\|A_{W}L_{\mu_{\infty};L^{2}}f\|_{L^{2}(\mu_{\infty})}^{2}\nonumber\\
&\leq \|L_{\mu_{\infty};L^{2}}W\|_{L^{p,2}}^{2} \|f\|_{L^{p^{*}}(\mu_{\infty})}^{2}.\label{muLnupp*}
\end{align}
This implies that $A_{W}L_{\mu_{\infty};L^{2}}$ can be extended to a bounded operator from $L^{p^{*}}(\mu_{\infty})$ to $L^{2}(\mu_{\infty})$, and the sum $A_{W}L_{\mu_{\infty};L^{2}}=\sum_{i=1}^{N}r_{i}v_{i}\otimes (L_{\mu_{\infty};L^{2}}u_{i})$ converges in the strong operator topology from $L^{p^{*}}(\mu_{\infty})$ to $L^{2}(\mu_{\infty})$. Moreover, for any $f\in L^{p^{*}}(\mu_{\infty})$, $\{r_{i}\mu_{\infty}(fL_{\mu_{\infty};L^{2}}u_{i})\}_{i=1}^{N}\in l^{2}(N)$.   We see from \eqref{int-comp} that $A_{W}L_{\mu_{\infty};L^{2}}$ is a compact operator from $L^{p^{*}}(\mu_{\infty})$ to $L^{2\vee p^{*}}(\mu_{\infty})=L^{2}(\mu_{\infty})$.   Moreover, 
\beg{align*}
\bar A_{L^{p^{*}}}f(y)&=- \int_{\R^d}f(x)(L_{\mu_{\infty};L^{2}}W(\cdot,y))(x)\mu_\infty(\d x)\\
&=- \sum_{i=1}^{N}r_{i}\mu_{\infty}(f(L_{\mu_\infty;L^{2}}u_{i}))v_{i}(y)\\
&=- (A_{W}L_{\mu_{\infty};L^{2}})f(y),~f\in L^{p^{*}}(\mu_{\infty}).
\end{align*} 
Thus $\bar A_{L^{p^{*}}}=-A_{W}L_{\mu_{\infty};L^{2}}$.

It follows from \cite[Theorem 1.6]{CGR} that \eqref{exp-L2-mu} holds. According to Lemma \ref{prop-22}, we only need to prove 
\beg{equation}\label{ker=0}
{\rm Ker}(I_{L^{p^{*}}_{0}}+\bar A_{L^{p^{*}}_{0}}(L_{\mu_{\infty};{L^{p^{*}}_{0}}}-z)^{-1})=\{0\}.
\end{equation}
It is clear that if $ f\in {\rm Ker}(I_{L^{p^{*}}_{0}}+\bar A_{L^{p^{*}}_{0}}(L_{\mu_{\infty};{L^{p^{*}}_{0}}}-z)^{-1})$, then $f\in {\rm Ran}\bar A_{L^{p^{*}}_{0}}$. We can take $f=\bar A_{L^{p^{*}}_{0}} g$ for some $g\in L_{0,\mathbb{C}}^{p^{*}}(\mu_{\infty})$, and consider the following equation
\beg{equation}\label{ALAg}
\bar A_{L^{p^{*}}_{0}}g+\bar A_{L^{p^{*}}_{0}}(L_{\mu_{\infty};{L^{p^{*}}_{0}}}-z)^{-1}\bar A_{L^{p^{*}}_{0}}g=0.
\end{equation}
Note that $A_{W}L_{\mu_{\infty};L^{2}}$ is a bounded operator from $L_{\mathbb{C}}^{p^{*}}(\mu_{\infty})$ to $L_{\mathbb{C}}^{2}(\mu_{\infty})$. Since $v_{i}\in L^{p}_{0}(\mu_{\infty})\subset L^{p^{*}}_{0}(\mu_{\infty})$, $(L_{\mu_{\infty};L^{p^{*}}_{0}}-z)^{-1}v_{i}$ is well-defined. Thus \eqref{ALAg} reads as follows
\beg{align*}
0&=\bar A_{L^{p^{*}}_{0}}g +\bar A_{L^{p^{*}}_{0}}(L_{\mu_{\infty};L^{p^{*}}_{0}}-z)^{-1}\bar A_{L^{p^{*}}_{0}}g \\
&=- \sum_{i=1}^{N}r_{i}v_{i}\otimes (L_{\mu_{\infty};L^{2}}u_{i}) g + \sum_{j=1}^{N}r_{j}v_{j}\otimes (L_{\mu_{\infty};L^{2}}u_{j})(L_{\mu_{\infty};{L^{p^{*}}_{0}}}-z)^{-1}\sum_{i=1}^{N}r_{i}v_{i}\otimes (L_{\mu_{\infty};L^{2}}u_{i})g\\
&= \sum_{j=1}^{N} \left(\sum_{i=1}^{N}\left(\de_{ji}+ r_{j} \<(L_{\mu_{\infty};{L^{p^{*}}_{0}}}-z)^{-1}v_{i},L_{\mu_{\infty};L^{2}}u_{j} \>_{L^{2}_{\mathbb{C}}(\mu_{\infty})}\right) r_{i}\mu_{\infty}(gL_{\mu_{\infty};L^{2}}u_{i})\right)v_{j}.
\end{align*}
Moreover,
\[(L_{\mu_{\infty};L^{p^{*}}_{0}}-z)(L_{\mu_{\infty};L^{2}_{0}}-z)^{-1}v_{i}=(L_{\mu_{\infty};L^{2}_{0}}-z)(L_{\mu_{\infty};L^{2}_{0}}-z)^{-1}v_{i}=v_{i},\]
Thus 
\[(L_{\mu_{\infty};L^{p^{*}}_{0}}-z)^{-1}v_{i}=(L_{\mu_{\infty};L^{2}_{0}}-z)^{-1}v_{i}.\]
Then \eqref{ALAg} holds if and only if
\beg{equation}\label{IrLL}
\sum_{i=1}^{N}\left(\de_{ji}+ r_{j} \<(L_{\mu_{\infty};L^{2}_{0}}-z)^{-1}v_{i},L_{\mu_{\infty};L^{2}}u_{j} \>_{L^{2}_{\mathbb{C}}(\mu_{\infty})}\right) r_{i}\mu_{\infty}(gL_{\mu_{\infty};L^{2}}u_{i})=0,~j\geq 1.
\end{equation}
Note that $\{r_{i}\mu_{\infty}(gL_{\mu_{\infty}}u_{i})\}_{i=1}^{N}\in l^{2}(N)$. We investigate \eqref{IrLL} in $l^{2}(N)$. Since  $\{v_{i}\}_{i=1}^{N}\subset L_{0,\mathbb{C}}^{2}(\mu_{\infty})$ and $\{u_{j}\}_{j=1}^{N}\subset \sD(L_{\mu_{\infty};L^{2}})$ are orthonormal sets, and
\beg{align*}
\|(L_{\mu_{\infty};L^{2}_{0}}-\bar z)^{-1}L_{\mu_{\infty};L^{2}}u_{j}\|_{L^{2}_{\mathbb{C}}(\mu_{\infty})}^{2}&=\|(L_{\mu_{\infty};L^{2}_{0}}-\bar z)^{-1}L_{\mu_{\infty};L^{2}}(u_{j}-\mu_{\infty}(u_{j}))\|_{L_{\mathbb{C}}^{2}(\mu_{\infty})}^{2}\\
&=\int_{\tld\la}^{+\infty}\left|\ff {\la} {\la+\bar z}\right|^{2}\d \|E_{\la}(u_{j}-\mu_{\infty}(u_{j}))\|_{L_{\mathbb{C}}^{2}(\mu_{\infty})}^{2}\\
&\leq \|u_{j}\|_{L^{2}(\mu_{\infty})}^{2}\leq 1,
\end{align*}
where $\{E_{\la}\}_{\la\geq 0}$ is the resolution of the identity for $-L_{\mu_\infty;L^{2}}$,
we have that
\beg{align*}
\|( r_{j} \mu_{\infty}(((L_{\mu_{\infty};L^{2}}-z)^{-1}v_{i})(L_{\mu_{\infty};L^{2}}u_{j})))_{j,i}\|_{l^{2} }^{2} &\leq \sum_{j=1}^{N}\sum_{i=1}^{N} r_{j}^{2} \left|\<(L_{\mu_{\infty};L^{2}_{0}}-z)^{-1}v_{i},L_{\mu_{\infty};L^{2}}u_{j} \>_{L^{2}_{\mathbb{C}}(\mu_{\infty})}\right|^{2}\\
&\leq \sum_{j=1}^{N}\left(r_{j}^{2}\|(L_{\mu_{\infty};L^{2}_{0}}-\bar z)^{-1}L_{\mu_{\infty};L^{2}}u_{j}\|_{L^{2}_{\mathbb{C}}(\mu_{\infty})}^{2}\right)\\
&\leq \sum_{j=1}^{N}r_{j}^{2}= \|A_{W}\|_{HS}^{2}=\|W\|_{L^{2}(\mu_{\infty}\times\mu_{\infty})}^{2}<1,
\end{align*}
where we have used \eqref{WL2} in the last inequality. Thus the matrix
\[\left(\de_{ji}+r_{j}\<(L_{\mu_{\infty};L^{2}_{0}}-z)^{-1}v_{i},L_{\mu_{\infty};L^{2}}u_{j} \>_{L^{2}_{\mathbb{C}}(\mu_{\infty})}\right)_{j,i}\]
has a bounded inverse on $l^{2}(N)$. This, together with \eqref{IrLL}, implies that $\mu_{\infty}(gL_{\mu_{\infty};L^{2}}u_{i})=0$ for any $i\geq 1$. Hence, $\bar A_{L^{p^{*}}_{0}}g=0$, and \eqref{ker=0} holds.

For the case $p^{*}>2$, we have \(\sD(L_{\mu_{\infty};L^{p^{*}}})\subset \sD(L_{\mu_{\infty};L^{2}})\). Moreover, \eqref{LW-L2} implies 
\[\int_{\R^d} \|L_{\mu_\infty;L^{2}}W(\cdot,y)\|_{L^{2}(\mu_{\infty})}^{2}\mu_\infty(\d y)\leq \left(\int_{\R^d} \|L_{\mu_\infty;L^{2}}W(\cdot,y)\|_{L^{p\vee 2}(\mu_{\infty})}^{2\vee p^{*}}\mu_\infty(\d y)\right)^{\ff {2} {2\vee p^{*}}}<+\infty.\]
Thus, applying the preceding argument with $p=p^{*}=2$, \eqref{ker=0} holds for $p^{*}=2$. Since $\bar A_{L^{p^{*}}_{0}}$ is a bounded operator on $L^{p^{*}}(\mu_{\infty})$,  
\beg{align*}
{\rm Ker}(I_{L^{p^{*}}_{0}}+\bar A_{L^{p^{*}}_{0}}(L_{\mu_{\infty};L^{p^{*}}_{0}}-z)^{-1})\subset {\rm Ker}(I_{L^{2}_{0}}+\bar A_{L^{2}_{0}}(L_{\mu_{\infty};L^{2}_{0}}-z)^{-1})=\{0\}.
\end{align*}
This, together with that $\bar A_{L^{p^{*}}_{0}}$ is compact on $L^{p^{*}}_{0}$, implies \eqref{Q-exp-dec}.

\end{proof}


\beg{proof}[Proof of Example \ref{exa2}]

Stationary distributions of \eqref{eq-Daw} satisfy 
\beg{align}\label{imp-mu}
\mu(\d x)=\ff { \exp\left\{-\ff 2 {\si^2}\left(\ff {x^4} 4-\ff {x^2} 2+\ff {\be} 2(x-m)^2\right)\right\}\d x } {\int_{\R}\exp\left\{-\ff 2 {\si^2}\left(\ff {x^4} 4-\ff {x^2} 2+\ff {\be} 2(x-m)^2\right)\right\}\d x },
\end{align}
where $m=\int_{\R}y\mu(\d y)$. \eqref{imp-mu} can be solved by solving the following equation
\beg{align}\label{ps=0}
\ps(m):=\ff {\int_{\R} (x-m) \exp\left\{-\ff 2 {\si^2}\left(\ff {x^4} 4-\ff {x^2} 2+\ff {\be} 2(x-m)^2\right)\right\}\d x } {\int_{\R}\exp\left\{-\ff 2 {\si^2}\left(\ff {x^4} 4-\ff {x^2} 2+\ff {\be} 2(x-m)^2\right)\right\}\d x }=0.
\end{align}
It is clear that $\ps(0)=0$. It follows from \cite[Theorem 3.3.1 and Theorem 3.3.2]{Daw} or \cite[Theorem 4.6]{HT10a} that there are $m_+>0$ and $m_-<0$ such that $\ps(m_{\pm})=0$, and $\ps(\cdot)$ is concave on $[0,+\infty)$ with $\ps'(0)>0$ for every $\si\in (0,\si_c)$. Thus, we have $\ps'(m_{\pm})<0$. Combining this with $\ps'(m_{\pm})=-1+\ff {2\be} {\si^2}\mu_{\pm}((\cdot-m_{\pm})^2)$, we have
\beg{equation}\label{mu+-2}
\ff {2\be} {\si^2}\mu_{ +}((\cdot-m_{+})^2)<1,\quad \ff {2\be} {\si^2}\mu_{-}((\cdot-m_{-})^2)<1,
\end{equation}
where $\mu_{\pm}$ are  solutions of \eqref{imp-mu} associated with $m_{\pm}$.

We consider $m_+$, and it is similar for $m_-$. Set $\mu_\infty=\mu_+$, $L_{\mu_\infty}= L_{\mu_+}$ defined as follows 
\[L_{\mu_{+}} f(x)=\ff {\si^2} 2\ff {\d^2 f} {\d x^2}(x)-(x^3-x)\ff {\d f} {\d x}(x)-\be(x-m_+)\ff {\d f} {\d x}(x),~f\in C^2_b.\]
Since $b(x,\mu)=-x^3+x-\be(x-\int_{\R}y\mu(\d y))$, we have
\beg{align}\label{DFb-exa1}
D^F_{\mu_{+}}b(x,y)&=\be(y-m_+),\\
\bar Af(x)&=\be(x-m_+)\int_{\R} f'(y)\mu_+(\d y)\nonumber\\
&=-\be(x-m_+)\int_{\R}f(y)\left(\ff {\d } {\d y}\log\ff {\d\mu_+}{\d y}\right)(y)\mu_+(\d y).\nonumber
\end{align}
Thus, $\bar A$ can be extended to be a compact operator  on $L^q(\mu_+)$ for all $q>1$.

We prove that \eqref{Q-exp-dec} is satisfied by Proposition \ref{lem-2.3}. According to \cite[Proposition 3.21]{CGWW},   the super Poincar\'e inequality holds for  the Dirichlet form associated with  $L_{\mu_+}$. Thus, \eqref{Poincare} holds.  It follows from \eqref{DFb-exa1} and the definition of $\bar A$ that
\[\bar Af(y)=\ff 1 2 \si^{2} \int_{\R} \left(\ff {\d } {\d x}W(\cdot, y)\right)(x)f'(x)\mu_{+}(\d x),\]
where  $W(x,y):=\ff {2\be} {\si^2}(x-m_+)(y-m_+)$  satisfies \eqref{LW-L2} and \eqref{DF=si2W}. Moreover, \eqref{mu+-2} yields 
\beg{align*}
\int_{\R^d\times\R^d}W(x,y)^2\mu_+(\d x)\mu_+(\d y)=\left(\ff {2\be} {\si^2}\mu_+((\cdot-m_+)^2)\right)^2<1.
\end{align*}
Hence, \eqref{Q-exp-dec} holds according to  Proposition \ref{lem-2.3}.

Let $\rh(x)=|x|$. Then there are positive constants $C_{1},C_{2}$ such that
\[L_{\mu_{+}}\rh^{2}(x)\leq C_{1}-C_{2}\rh^{4}(x),~x\in\R.\]
By \cite[Corollary 5.7.5]{WBook}, $P_{t}^{\mu_{+}}$ is ultracontractive. Hence, \eqref{ultrb} holds for every $t>0$.

The Poincar\'e inequality \eqref{Poincare} is equivalent to \eqref{Lp-Poin} with $q=2$. The Bismut formula holds for $P^{\mu_{+}}_{t}$, which implies \eqref{nnPgg} holds for any $q>1$. Thus, Remark \ref{Rem0} and Lemma \ref{gel-Rem0} imply that \eqref{Lp-Poin} holds for any $q>1$. 

Therefore, the first conclusion follows from  Theorem \ref{thm0}. It is clear that \eqref{BEC} holds with $K_{0}=(\be-1)\si^{2}$. Then, the second conclusion follows from Corollary \ref{exp-W2-ent} directly.

\end{proof}

\section{Appendix}

\subsection{Dual space according to a triple}

Let $\cH$ be a Hilbert space with the inner product $\<\cdot,\cdot\>_{\cH}$ and its dual $\cH^{*}$. Let $\cB$ be a reflexive Banach space such that $\cB\subset \cH$ or $\cH\subset \cB$  continuously and densely.  Identify $\cH^{*}$ with $\cH$ by the Riesz isomorphism  $R_{\cH}$ from $\cH^{*}$ to $\cH$.  If $\cB\subset \cH$  continuously and densely, then we set that $\cB'$ is the completion of $\cH$ under the  norm $\|f\|_{\cB'}=\sup_{\|b\|_{\cB}\leq 1}\<b,f\>_{\cH}$, and $\cB\subset\cH\subset \cB'$.  If $\cH\subset \cB$ continuously and densely, then we set
\beg{align*}
&\cB'  =\{f\in\cH~|~\|f\|_{\cB'}:=\sup_{b\in\cH,\|b\|_{\cB}\leq 1}\<f,b\>_{\cH}<+\infty\},\\
&{_{\cB'}}\<f,b\>_{\cB} =\<b,f\>_{\cH},~f\in\cB',~b\in\cH.
\end{align*}
Since $\cH\subset \cB$ continuously, there exists $C>0$ such that $\|\cdot\|_{\cB}\leq C\|\cdot\|_{\cH}$. Then 
\[\|f\|_{\cB'}\geq \sup_{b\in\cH,C\|b\|_{\cH}\leq 1}\<b,f\>_{\cH}=\ff 1 C\|f\|_{\cH}.\]
This yields that $\|\cdot\|_{\cB'}$ is a norm. Moreover, since $\cH\subset \cB$ densely, ${_{\cB'}}\<f,\cdot\>_{\cB}$ can be uniquely extended to a bounded linear functional on $\cB$. For every Cauchy sequence $\{f_{n}\}_{n\geq 1}$ in $\cB'$, it is also a Cauchy sequence in $\cH$. Then there is $f\in\cH$ such that $f_{n}\ra f$ in $\cH$. Moreover, 
\[\sup_{b\in\cH,\|b\|_{\cB}\leq 1}\<b,f\>_{\cH}=\sup_{b\in\cH,\|b\|_{\cB}\leq 1}\lim_{n\ra +\infty}\<b,f_{n}\>_{\cH}\leq \sup_{n\geq 1}\|f_{n}\|_{\cB'}<+\infty. \]
This implies that $f\in\cB'$. Moreover, 
\beg{align*}
\|f_{n}-f\|_{\cB'}&=\sup_{b\in\cH,\|b\|_{\cB}\leq 1}\<f_{n}-f,b\>_{\cH}=\sup_{b\in\cH,\|b\|_{\cB}\leq 1}\lim_{m\to+\infty}\<f_{n}-f_{m},b\>_{\cH}\\
&\leq \varliminf_{m\to+\infty}\sup_{b\in\cH,\|b\|_{\cB}\leq 1}\<f_{n}-f_{m},b\>_{\cH}=\varliminf_{m\to+\infty}\|f_{n}-f_{m}\|_{\cB'}.
\end{align*}
Since $\{f_{n}\}_{n\geq 1}$ is a Cauchy sequence in $\cB'$,  it follows that $\|f_{n}-f\|_{\cB'}\to 0$. Hence $\cB'$ is a complete space under $\|\cdot\|_{\cB'}$. $\cB'$ is called the dual space of $\cB$ according to $\cH$. We call $(\cB,\cH,\cB')$  when $\cB\subset \cH\subset \cB'$ or $(\cB',\cH,\cB)$ when $\cB'\subset \cH\subset \cB$ a Gelfand triple. 

Let $\io$ be the inclusion mapping from $\cB$ to $\cH$ when $\cB\subset \cH$ or from $\cH$ to $\cB$ when $\cH\subset \cB$.    Denote by $_{\cH^{*}}\<\cdot,\cdot\>_{\cH}$ the action of  $\cH^{*}$  on $\cH$ and by $_{\cB^{*}}\<\cdot,\cdot\>_{\cB}$ the action of  $\cB^{*}$  on $\cB$.  For $\cB^{*}$ and $\cB'$, we have the following lemma. 
\beg{lem}\label{lem-Appd1}
When $\cB\subset \cH$  continuously and densely, there is an isomorphism $\bar J$ from $\cB'$ to $\cB^{*}$, which is the closure of $J:=\io^{*}R_{\cH}^{-1}$, so that
\beg{equation}\label{Appd1}
{_{\cB'}}\<b',b\>_{\cB}={_{\cB^{*}}}\<\bar Jb',b\>_{\cB},~b'\in\cB',b\in\cB.
\end{equation}
When $\cH\subset\cB$  continuously and densely, there are $\cB^{*}\subset \cH^{*}$ and $\cB'\subset\cH$ continuously and densely, and the restriction $R_{\cH}\!\!\restriction_{\cB^{*}}$ is an isomorphism from $\cB^{*}$ to $\cB'$ such that
\beg{equation}\label{Appd2}
  {_{\cB'}}\<b',b\>_{\cB}={_{\cB^{*}}}\<(R_{\cH}\!\!\restriction_{\cB^{*}})^{-1}b', b\>_{\cB}.
\end{equation}
\end{lem} 
\beg{proof}
We first investigate the case $\cB\subset \cH$  continuously and densely. Since $\io$ is continuous, the dual $\io^{*}$: $\cH^{*}\mapsto \cB^{*}$ is continuous. Moreover, $\io^{*}(\cH^{*})$ is dense in $\cB^{*}$.  For any $h\in\cH$ and $b\in\cB$, there is 
\beg{align*}
{_{\cB'}}\<h,b\>_{\cB}&=\<b,h\>_{\cH}=\<\io b,h\>_{\cH}={_{\cH^{*}}}\<R_{\cH}^{-1}h,\io b\>_{\cH}={_{\cB^{*}}}\<\io^{*}R_{\cH}^{-1}h,b\>_{\cB}={_{\cB^{*}}}\<Jh,b\>_{\cB}.
\end{align*}
Thus $\|Jh\|_{\cB^{*}}=\|h\|_{\cB'}$. Since ${\rm Ran}(J)=\io^{*}(\cH^{*})$ is dense in $\cB^{*}$, we have that $\bar J$ is an isomorphism from $\cB'$ to $\cB^{*}$, and \eqref{Appd1} holds. 

When $\cH\subset \cB$ continuously and densely, there is $\cB^{*}\subset\cH^{*}$ continuously and densely. Then $R_{\cH}(\cB^{*})\subset \cH$ and  
\beg{align*}
\sup_{b\in\cH,\|b\|_{\cB}\leq 1}\<b,f\>_{\cH}&=\sup_{b\in\cH,\|b\|_{\cB}\leq 1}\!_{\cH^{*}}\<\io^{*}R_{\cH}^{-1}f,b\>_{\cH}=\sup_{b\in\cH,\|b\|_{\cB}\leq 1}{_{\cB^{*}}}\<R_{\cH}^{-1}f,\io b\>_{\cB}\\
&=\sup_{b\in\cH,\|b\|_{\cB}\leq 1}{_{\cB^{*}}}\<R_{\cH}^{-1}f, b\>_{\cB}= \|R_{\cH}^{-1}f\|_{\cB^{*}}<+\infty,~f\in R_{\cH}(\cB^{*}),
\end{align*}
where $\io$ is the inclusion mapping from $\cH$ to $\cB$ and its dual $\io^{*}$.  Thus $R_{\cH}(\cB^{*})\subset\cB'$ and $\|R_{\cH}^{-1}\cdot\|_{\cB^{*}}=\|\cdot\|_{\cB'}$. For any $f\in\cB'$, it is clear that $f$ induces a continuous linear functional on $\cB$ and
\[{_{\cH^{*}}}\<R_{\cH}^{-1}f, b\>_{\cH} = \<b,f\>_{\cH}= {_{\cB'}}\<f,b\>_{\cB} \leq \|f\|_{\cB'}\|b\|_{\cB},~b\in\cH.\]
This implies that $R_{\cH}^{-1}f\in \cB^{*}$ and \[{_{\cB^{*}}}\<R_{\cH}^{-1}f, b\>_{\cB}  =   {_{\cB'}}\<f,b\>_{\cB},~f\in\cB',~b\in\cB.\]
Hence, $R_{\cH}(\cB^{*})=\cB'$ and $R_{\cH}\!\!\restriction_{\cB^{*}}$ is an isomorphism from $\cB^{*}$ to $\cB'$ such that \eqref{Appd2} holds.
Since $\cH\subset\cB$ densely and  $\cB$ is reflexive, $\cB^{*}$ is dense in $\cH^{*}$. Thus $\cB'$ is dense in $\cH$. 

\end{proof}

Let $\cB_{1} $ be a reflexive Banach space such that  $\cB_{1}\subset\cB$ continuously and densely. We  define  $\cB_{1}'$, called the dual space according to the triple $[\cB,\cH,\cB']$,  in the following way. Let $\cB_{1}^{*}$ be the dual of $\cB_{1}$. Denote by  $_{\cB_{1}^{*}}\<\cdot,\cdot\>_{\cB_{1}}$ the action of  $\cB_{1}^{*}$  on $\cB_{1}$.    Since $\cB_{1}\subset\cB$ continuously, there exists $C>0$ such that for any $b\in\cB_{1}$, $\|b\|_{\cB}\leq C\|b\|_{\cB_{1}}$. Then for any $b'\in\cB'$
\[ \|b'\|_{\cB_{1}'}:=\sup_{b\in\cB_{1},\|b\|_{\cB_{1}}\leq 1}\, _{\cB'}\<b',b\>_{\cB}\leq \sup_{b\in\cB_{1},\|b\|_{\cB_{1}}\leq 1}\|b'\|_{\cB'}\|b\|_{\cB}\leq C\|b'\|_{\cB'}.\]
Then we set that $\cB_{1}'$ is the completion of $\cB'$ under the  norm $\|\cdot\|_{\cB_{1}'}$. Since $\cB_{1}\subset\cB$ densely, for $b'\in\cB'$ with $\|b'\|_{\cB_{1}'}=0$, we have $b'=0$. Thus $\cB'\subset \cB_{1}'$ densely. Moreover, 
\[{_{\cB_{1}'}}\<b',b\>_{\cB_{1}}={_{\cB'}}\<b',b\>_{\cB}=\<b',b\>_{\cH},~b'\in \cB_{1}'\cap\cH,b\in \cB_{1}\cap\cH.\]
If $\cB\subset\cH$ continuously and densely, then  $\cB_{1}'$ is the dual space of $\cB_{1}$ according to $\cH$,   and the chain of the Gelfand triple $\cB\subset \cH\subset \cB'$ is extended to 
\[\cB_{1}\subset \cB\subset\cH\subset \cB'\subset\cB_{1}'.\] 
Then, in this case, $\cB_{1}'$ and $\cB_{1}^{*}$ are isomorphic according to Lemma \ref{lem-Appd1}.  The following lemma indicates $\cB_{1}'$ and $\cB_{1}^{*}$ are  isomorphic either $\cB\subset\cH$ or $\cH\subset \cB$ continuously and densely. Let $\tld\io$ be the inclusion mapping from $\cB_{1}$ to $\cB$, and let $\tld J$ be the isomorphism from $\cB^{*}$ to $\cB'$ obtained in Lemma \ref{lem-Appd1}. 
\beg{lem}\label{lem-C0-dual}
Assume $\cB\subset\cH$ or $\cH\subset \cB$ continuously and densely. Then there is an isomorphism $\hat J$ from $\cB_{1}'$ to $\cB^{*}_{1}$,  which is an extension of $\tld\io^{*} \tld J^{-1}$ such that
\beg{equation}\label{Appd3}
{_{\cB_{1}'}}\< b', b\>_{\cB_{1}}={_{\cB_{1}^{*}}}\<\hat J b', b\>_{\cB_{1}},~b'\in\cB_{1}',~b\in\cB_{1}.
\end{equation}
Consequently, for any bounded operator $T$ on $\cB_{1}$, there is $T'=\hat J^{-1}T^{*}\hat J$, where $T'$ is the dual operator of $T$ on $\cB_{1}'$ and $T^{*}$ is the dual operator of $T$ on $\cB^{*}_{1}$. 
\end{lem} 
\beg{proof}
Since $\cB_{1}\subset\cB$ densely, we have that ${\rm Ran}(\tld\io^{*} \tld J^{-1})=\tld\io^{*}(\cB^{*})$ is dense in $\cB_{1}^{*}$. For any $b\in\cB_{1}$ and $b'\in\cB'$, according to Lemma \ref{lem-Appd1}, 
\beg{align*}
{_{\cB'_{1}}}\< b',   b\>_{\cB_{1}}={_{\cB'}}\< b',\tld\io  b\>_{\cB}={_{\cB^{*}}}\<\tld J^{-1} b',\tld\io b\>_{\cB}={_{\cB_{1}^{*}}}\<\tld\io^{*} \tld J^{-1} b', b\>_{\cB_{1}}. 
\end{align*}
This implies that $\|b'\|_{\cB'_{1}}= \|\tld\io^{*} \tld J^{-1} b'\|_{\cB_{1}^{*}}$.  Combining this with $\cB'\subset \cB_{1}'$ densely and ${\rm Ran}(\tld\io^{*} \tld J^{-1})\subset \cB_{1}^{*}$ densely, we have that the extension $\hat J$ of $\tld\io^{*} \tld J^{-1} $ is an isomorphism $\hat J$ from $\cB_{1}'$ to $\cB_{1}^{*}$ such that \eqref{Appd3} holds.

For any bounded operator $T$ on $\cB_{1}$, $b'\in\cB'_{1}$ and $b\in\cB_{1}$,  
\beg{align*}
{_{\cB_{1}'}}\<T'b',b\>_{\cB_{1}}&={_{\cB_{1}'}}\<b',T b\>_{\cB_{1}}={_{\cB_{1}^{*}}}\<\hat Jb',Tb\>_{\cB_{1}}={_{\cB_{1}^{*}}}\<T^{*}\hat Jb',b\>_{\cB_{1}}= {_{\cB_{1}'}}\<\hat J^{-1}T^{*}\hat Jb',b\>_{\cB_{1}}.
\end{align*}
Therefore, $T'=\hat J^{-1}T^{*}\hat J$.

\end{proof}

\beg{rem}\label{rem-App}
Let $T_{t}$ be a $C_{0}$-semigroup on $\cB_{1}$ and $T_{t}^{*}$ be the dual semigroup of $T_{t}$ on $\cB_{1}^{*}$. Since $\cB_{1}$ is reflexive, $T^{*}_{t}$ is also a $C_{0}$-semigroup on $\cB_{1}^{*}$, see \cite[Theorem I.10.6]{Pazy}. Let $T_{t}'$ be the dual semigroup of $T_{t}$ on $\cB_{1}'$. Then $T_{t}'=\hat J^{-1}T^{*}_{t}\hat J$ by Lemma \ref{lem-C0-dual}. Consequently, $T_{t}'$ is a $C_{0}$-semigroup on $\cB_{1}'$.
\end{rem}

\subsection{Proof of Remark \ref{Rem0}}
We prove the assertion in a slightly general situation. 
\beg{lem}\label{gel-Rem0}
Let $P_{t}$ be a symmetric Markov semigroup on $L^{2}(\mu)$ with generator $L$ and unique invariant  probability measure $\mu$ such that \eqref{Poincare} holds with $\mu$ replacing $\mu_{\infty}$ and $\sE(f,g)=-\mu(fLg)$ for any $f,g\in \sD(L)$, where $\sD(L)$ denotes the domain of the generator of $P_{t}$ on $L^{2}(\mu)$. Let $q\in (1,2)$.  Assume that $P_{t}$ satisfies \eqref{nnPgg},  $C^{2}_{c} \subset \sD(L)$ and is dense in $ W^{1,q}_{\mu}$, and 
\[|\sE(f,g)|\leq C\|\nn f\|_{L^{q}(\mu)}\|\nn g\|_{L^{q^{*}}(\mu)},~f,g\in C_{c}^{2}.\]
Then \eqref{Lp-Poin} holds. 
\end{lem}
\beg{proof}
Let $f\in C^{2}_{c}, g\in C_{c}^{2}$. Then   $LP_{s}g=P_{s}Lg$  for any $s\geq 0$ since $C^{2}_{c} \subset \sD(L)$, and 
\beg{align*}
\mu ((f-P_{t}f)g)&=\mu (f(g-P_{t}g))=-\int_{0}^{t}\mu (f LP_{s}g)\d s\\
&=\int_{0}^{t}\sE ( f,P_{s}g)\d s\leq C\| \nn f\|_{L^{q}(\mu )}\int_{0}^{t}\|\nn P_{s}g\|_{L^{q^{*}}(\mu )}\d s\\
&\leq 2CC_{1}(t\vee \sq t)\| \nn f\|_{L^{q}(\mu )}\|g\|_{L^{q^{*}}(\mu )},
\end{align*}
where \eqref{nnPgg} is used in the last inequality. 
Thus
\[\|f-P_{t}f\|_{L^{q}(\mu )}\leq 2CC_{1}(t\vee \sq t)\| \nn f\|_{L^{q}(\mu )},~t\geq 0.\]
Due to the $L^{2}$-Poincar\'e  inequality and \cite[Theorem 1.6]{CGR}, there exists a constant $\la_{q}>0$ such that
\[\|P_{t}f-\mu (f)\|_{L^{q}(\mu )}\leq 6e^{-\la_{q}t}\|f-\mu (f)\|_{L^{q}(\mu )}.\]
Then
\beg{align*}
\|f-P_{t}f\|_{L^{q}(\mu )}&\geq \|f-\mu (f)\|_{L^{q}(\mu )}-\|P_{t}f-\mu (f)\|_{L^{q}(\mu )}\\
&\geq \|f-\mu (f)\|_{L^{q}(\mu )}-6e^{-\la_{q}t}\| f-\mu (f)\|_{L^{q}(\mu )}.
\end{align*} 
Hence, 
\beg{align*}
\|f-\mu (f)\|_{L^{q}(\mu )}&\leq \left(\inf_{t>\ff 1 {\la_{q}} \log {6}}\ff {2CC_{1}(t\vee \sq t)} {1-6e^{-\la_{q}t}}\right)\| \nn f\|_{L^{q}(\mu )}\\
&\leq \left(\ff {2CC_{1}(t\vee \sq t)} {1-6e^{-\la_{q}t}}\right)\Big|_{t=\ff 2 {\la_{q}}}\| \nn f\|_{L^{q}(\mu )}\\
&\leq \ff {4CC_{1}} {(1-6e^{-2})(\la_{q}\we\sq{\la_{q}})}\| \nn f\|_{L^{q}(\mu )}.
\end{align*}
Due to the $L^{2}$-Poincar\'e  inequality and \cite[Theorem 1.5]{CGR}, there exists  $\la_{q^{*}}>0$ such that
\beg{align*}
\| P_{s}(g-\mu (g))\|_{L^{q^{*}}(\mu )} \leq e^{-\la_{q^{*}}s}\|g-\mu (g)\|_{L^{q^{*}}(\mu )}.
\end{align*}
Combining this with the semigroup property and \eqref{nnPgg}, we have that
\beg{align*}
\int_{0}^{t}\|\nn P_{s}g\|_{L^{q^{*}}(\mu )}\d s&\leq \int_{0}^{t}\ff {C_{1}} {\sq{s\we 1}} e^{-\la_{q^{*}}(s-1)^{+}}\d s\|g-\mu (g)\|_{L^{q^{*}}(\mu )}\\
&\leq C_{1}(2+\la_{q^{*}}^{-1})\|g-\mu (g)\|_{L^{q^{*}}(\mu )}\leq 2C_{1}(2+\la_{q^{*}}^{-1})\|g\|_{L^{q^{*}}(\mu )}.
\end{align*}
Thus 
\beg{align*}
\mu ((f-\mu (f))g)&=\mu (f(g-\mu (g)))=\lim_{t\ra +\infty}\mu (f(g-P_{t} g))\\
&=- \lim_{t\ra +\infty}\int_{0}^{t}\mu (fLP_{s}g)\d s= \lim_{t\ra +\infty}\int_{0}^{t}\sE (f,P_{s}g)\d s\\
&\leq C\|\nn f\|_{L^{q}(\mu )}\varlimsup_{t\ra +\infty}\int_{0}^{t}\|\nn P_{s}g\|_{L^{q^{*}}(\mu )}\d s\\
&\leq 2CC_{1}(2+\la_{q^{*}}^{-1})\|\nn f\|_{L^{q}(\mu )}\|g\|_{L^{q^{*}}(\mu )}.
\end{align*}
Hence there exists $\tld C>0$ such that
\beg{align*}
\|f-\mu (f)\|_{L^{q}(\mu )}\leq \tld C\left((2+\la_{q^{*}}^{-1})\we\ff {1} {(1-6e^{-2})(\la_{q}\we\sq{\la_{q}})}\right)\| \nn f\|_{L^{q}(\mu )}.
\end{align*}
Taking into account that $C^{2}_{c}$ is dense in $W^{1,q}_{\mu}$, this completes the proof. 

\end{proof}

\bigskip

\noindent\textbf{Acknowledgements}

\medskip

X. Fan was supported by the National Natural Science Foundation of China (Grant No. 12371145) and the Natural Science Foundation of Anhui Province (Grant No. 2008085MA10).
S.-Q. Zhang was supported by the National Natural Science Foundation of China (Grant No. 12371153) and the program for innovation research in Central University of Finance and Economics.


\end{document}